\documentclass[11pt,reqno]{amsart}
\usepackage[margin=1.1in]{geometry}
\usepackage[T1]{fontenc}
\usepackage{lmodern}
\usepackage{amsmath,amssymb,amsthm,mathtools}
\usepackage[shortlabels]{enumitem}
\usepackage{microtype}
\usepackage{float}
\usepackage{tikz}
\usetikzlibrary{arrows.meta,decorations.markings,calc}
\usepackage{xcolor}
\usepackage{dirtytalk}
\usepackage[colorlinks=true,linkcolor=blue!60!black,citecolor=green!40!black,urlcolor=blue!60!black]{hyperref}
\hypersetup{pdftitle={Exotic torsion-free hyperbolic groups from a new model of random groups II: non-sofic and non-residually finite hyperbolic groups with expanding Cayley graphs, property (T), property (FA) and Menger curve boundaries},pdfauthor={Winston Lee and Alexei Miasnikov},hypertexnames=false}
\makeatletter
\def\l@subsection{\@tocline{2}{0pt}{2.5pc}{5pc}{}}
\makeatother

\newtheorem{theorem}{Theorem}[section]
\newtheorem{proposition}[theorem]{Proposition}
\newtheorem{lemma}[theorem]{Lemma}
\newtheorem{corollary}[theorem]{Corollary}
\newtheorem*{mainrestated}{Theorem~\ref*{thm:main}}
\newtheorem*{mengerrestated}{Theorem~\ref*{thm:menger}}
\newtheorem*{oddrestated}{Corollary~\ref*{cor:oddT}}
\newtheorem*{primerestated}{Corollary~\ref*{thm:everyprime}}
\newtheorem*{decomprestated}{Theorem~\ref*{thm:decomp}}
\newtheorem*{freerestated}{Corollary~\ref*{cor:freeproduct}}
\theoremstyle{definition}
\newtheorem{definition}[theorem]{Definition}
\numberwithin{equation}{section}

\DeclareMathOperator{\vol}{vol}
\DeclareMathOperator{\girth}{girth}
\newcommand{\gap}{\lambda_{\mathrm{gap}}}
\newcommand{\inv}[1]{\overline{#1}}
\newcommand{\one}{\mathbf 1}
\newcommand{\eu}{\mathrm e}
\newcommand{\Hil}{\mathcal H}
\newcommand{\dmin}{d_{\min}}
\newcommand{\dmax}{d_{\max}}
\newcommand{\pmin}{p_{\min}}
\newcommand{\Menger}{\mathfrak M}
\newcommand{\Mod}{\mathcal M}
\newcommand{\bpi}{\boldsymbol\pi}

\tikzset{
  vtx/.style={circle,fill=black,inner sep=0pt,minimum size=4.2pt},
  ltr/.style={rectangle,draw=black,fill=white,inner sep=0pt,minimum size=5.5pt},
  midarrow/.style={postaction={decorate},decoration={markings,mark=at position 0.56 with {\arrow{Stealth[length=5.5pt]}}}},
}

\title[Exotic torsion-free hyperbolic groups II]{Exotic torsion-free hyperbolic groups from a new model of random groups~II: non-sofic and non-residually finite hyperbolic groups with expanding Cayley graphs, property~(T), property~(FA) and Menger curve boundaries}
\author{Winston Lee}
\address{Department of Mathematical Sciences, Stevens Institute of Technology, Hoboken, NJ 07030}
\email{wlee10@stevens.edu}
\author{Alexei Miasnikov}
\address{Department of Mathematical Sciences, Stevens Institute of Technology, Hoboken, NJ 07030}
\email{amiasnik@stevens.edu}
\date{December 16, 2026}
\subjclass[2020]{Primary 20F67, 22D55; Secondary 20P05, 20F65, 05C48, 20E06, 20E08, 16S34, 20E26}
\keywords{random groups, configuration model, hyperbolic groups, Kazhdan's property (T), expander graphs, property (FA), Menger curve, sofic groups, direct finiteness}

\begin{document}

\begin{abstract}
We continue studying the labeled configuration model of random groups, in which a group is presented by the labels of closed paths in a random labeled graph with prescribed vertex links. Paralleling results in Gromov's density model, we give a spectral condition on the link distributions under which, with overwhelming probability, the Cayley graph of the random group has a spectral gap in every unitary representation, bounded below independently of the graph size, so the group has property~(T); and a condition on the turns of the links under which the group has property~(FA), and thus is one-ended and has Menger curve boundary. Consequently, for every prime~$p$, the non-sofic, non-residually finite torsion-free hyperbolic groups of Part~I, whose group algebras in characteristic~$p$ are not directly finite, have property~(FA), and for odd~$p$ also property~(T). Decomposable link distributions give free products, which fail both properties.
\end{abstract}

\maketitle

\setcounter{tocdepth}{2}
\tableofcontents

\section{Introduction}\label{sec:statement}

In the previous paper~\cite{LM}, the authors proposed a new model, the \textit{labeled configuration model}, for constructing random groups based off of the random models used in the OpenAI counterexamples to Kaplansky's zero divisors and direct finiteness conjectures~\cite{OAI1,OAI2}. The labeled configuration model allows us to construct groups from random labeled graphs with \textit{links} (neighborhoods of vertices) fixed in advance. Under some mild conditions on the links chosen, with overwhelming probability, these groups are hyperbolic and have aspherical presentation complexes, hence torsion-free~\cite[Theorem~A]{LM}. Further conditions on the chosen links also give zero divisors and/or failure of direct finiteness in the group rings over fields of positive characteristic; in the latter case, these groups are non-sofic and not residually finite~\cite[Theorem~C]{LM}.

One can immediately draw a comparison to the analogous standard result of Gromov that \say{almost every group is hyperbolic} in the Gromov density model for density $d<\frac{1}{2}$~\cite[Chapter~9]{Gro93}, \cite[Theorem~1]{Oll04}, and in fact, these groups have aspherical presentations and are torsion-free~\cite[\S I.3.b]{Oll05}. Of course, after Gromov's seminal work on hyperbolic groups and random groups, many subsequent papers followed proving various properties hold at different densities in the Gromov density model. We highlight two properties:
\begin{itemize}
    \item \textit{Kazhdan's property (T)}, which was shown to generically fail below density $d<\frac{1}{4}$ by Ashcroft~\cite[Theorem~A]{Ash22} and to generically hold for density $d>\frac13$ by \.Zuk~\cite{Zuk03} in the triangular model and by Kotowski and Kotowski~\cite{KoKo13} in the Gromov density model, and recently for density $d>\frac14$ by Oppenheim~\cite[Theorem~1.1]{Opp26}.
    \item \textit{Serre's property (FA)}, which was shown to generically hold for densities $0<d<\frac12$ by Dahmani, Guirardel and Przytycki~\cite[Theorem~1.5]{DGP11}. Property (FA) in this case implies that a random group at this density is one-ended and has Gromov boundary homeomorphic to a Menger curve~\cite[Theorem~1.4]{DGP11}.
\end{itemize}

The goal of the present paper is to prove two more results in the labeled configuration model further enriching this comparison with the Gromov density model. In particular, we provide conditions on link distributions which give, with overwhelming probability, hyperbolic torsion-free groups with property (T) (condition~\hyperref[def:D]{(E)} and Theorem~\ref{thm:main}) and separate conditions which give, with overwhelming probability, hyperbolic torsion-free groups with property (FA) (implying said groups are one-ended with Menger curve boundary; condition~\hyperref[def:W]{(F)} and Theorem~\ref{thm:menger}). We also show that the groups that fail direct finiteness in positive characteristic~\cite[Theorem~C(2)]{LM} also have property (FA) (Corollary~\ref{thm:everyprime}), and in odd characteristic also property (T), with expanding Cayley graphs (Corollary~\ref{cor:oddT}).

We also give a dual result using \textit{decomposable models} which force the resulting groups to be free products of generically infinite groups; hence these groups fail both property (T) and property (FA) (Theorem~\ref{thm:decomp} and Corollary~\ref{cor:freeproduct}).

\subsection*{The model}
We use the notation of~\cite{LM}. Fix a finite set $S$ with $m\coloneqq|S|\ge2$, put $T\coloneqq S\sqcup S^{-1}$, and let $a\mapsto\inv a$ be the involution of $T$ that exchanges $s$ and $s^{-1}$. A \emph{link} is a subset of~$T$; the link of a vertex of the graph $\Gamma_\Phi$ below is the set of labels of the edges leaving it. A \emph{link distribution} is a probability distribution $\pi$ on the subsets of~$T$; it prescribes how often each subset of $T$ occurs as the link of a vertex, in the sense of~\ref{cond:P2} below. For $a\in T$, let $p_a$ be the $\pi$-probability that a link contains~$a$. Let $\pi$ be a link distribution that satisfies the hypotheses (H1)--(H3) of~\cite[\S1.2]{LM}; by~(H1), $p_a=p_{\inv a}>0$ for every $a\in T$.

A \emph{link assignment} is a map $\tau_n$ from the vertex set $V_n\coloneqq\{1,\dots,n\}$ to the subsets of~$T$; put $V_a\coloneqq\{x\in V_n:a\in\tau_n(x)\}$. We fix a bounded perturbation of $\pi$ with a single ordinary part and tolerance~$C$~\cite[Definition~9.10]{LM}; this means that, for all~$n$:
\begin{enumerate}[(P1)]
\item\label{cond:P1} $|V_s|=|V_{s^{-1}}|$ for every $s\in S$;
\item\label{cond:P2} for every link $\tau\subseteq T$, the number of $x\in V_n$ with $\tau_n(x)=\tau$ differs from $n\pi(\tau)$ by at most~$C$;
\item\label{cond:P3} $|\tau_n(x)|\ge3$ for all $x\in V_n$.
\end{enumerate}

A \emph{configuration} $\Phi=(\phi_s)_{s\in S}$ consists of bijections $\phi_s\colon V_s\to V_{s^{-1}}$. The graph $\Gamma_\Phi$ has, for each $s\in S$ and $x\in V_s$, an edge from $x$ to $\phi_s(x)$ with label~$s$, which read backwards has label~$s^{-1}$. Each vertex $x$ has exactly one edge leaving it with label~$a$ for each $a\in\tau_n(x)$, and these are all the edges at~$x$~\cite[\S2.3]{LM}; so $x$ has degree $|\tau_n(x)|$.

For a path $\gamma$ in $\Gamma_\Phi$, let $\ell(\gamma)$ be its label. The group defined by $\Gamma_\Phi$ is
\[
G_\Phi\coloneqq\langle S\mid\ell(\gamma):\gamma\text{ a closed path in }\Gamma_\Phi\rangle .
\]

Put $\dmin\coloneqq\min_{n,x}|\tau_n(x)|$, $\dmax\coloneqq\max_{n,x}|\tau_n(x)|$ and $\pmin\coloneqq\min_ap_a$, the least proportion $|V_a|/n$ in the model. Let $c$, $L_n$ and $\nu^c_n$ be as in~\cite[Proposition~9.11]{LM}: the $L_n$ are integers with $c\log n-C_0\le L_n\le c\log n$ for a constant $C_0$, and $\nu^c_n$ is the uniform probability measure on the configurations $\Phi$ with $\girth(\Gamma_\Phi)\ge L_n$. An event holds \emph{with overwhelming probability} (w.o.p.) if its $\nu^c_n$-probability tends to~$1$ as $n\to\infty$~\cite[\S1.1]{LM}.

The model also has a version with several parts~\cite[Definition~9.10]{LM}: the vertex set is partitioned into parts $V^{(1)},\dots,V^{(N)}$, with link distributions $\pi_1,\dots,\pi_N$ and proportions $\chi_1,\dots,\chi_N$, and each bijection $\phi_s$ maps every part into itself; a part may also be bipartite, with each $\phi_s$ exchanging its two halves. It is a simple generalization of the model above, and most proofs carry over with small changes. We describe it in Section~\ref{sec:several}. As in~\cite[\S1.1]{LM}, we write $\Mod(\bpi,c)$ for this model, where $\bpi\coloneqq(\pi_i,\chi_i)_{1\le i\le N}$ and $c$ is the constant of the girth thresholds~$L_n$; unlike~\cite{LM}, we include in $\Mod(\bpi,c)$ a fixed bounded perturbation and allow bipartite parts. For $N=1$, $\Mod(\bpi,c)$ is the model above.

\subsection*{The letter walk and condition \texorpdfstring{(E)}{(E)}}
For a link distribution $\pi$ with $p_a>0$ for all $a\in T$, the \emph{letter walk} is the $T\times T$ matrix
\[
K_\pi(a,b)\coloneqq\frac1{p_a}\sum_{\tau\ni a,b}\frac{\pi(\tau)}{|\tau|}\qquad(a,b\in T),
\]
the transition matrix of the walk that moves from a letter~$a$ to a $\pi$-random link containing~$a$, and then to a uniformly chosen letter of that link. Its eigenvalues are real and lie in $[0,1]$ (Lemma~\ref{lem:letterwalk}), and $\lambda_2(\pi)$ denotes the second largest of them, counted with multiplicity.

Condition~(E) is defined below modulo two functions $\varepsilon$ and $\psi$, which have very technical definitions given in Sections~\ref{sec:parts} and~\ref{sec:proof}, respectively.

\begin{definition}[Condition (E)]\label{def:D}
The link distribution $\pi$ and the link assignments $\tau_n$ satisfy \emph{condition~(E)} if
\begin{enumerate}[(i)]
\item $\dmin\ge8$;
\item $\lambda_2(\pi)<1$;
\item $\psi(\lambda_2(\pi))>\varepsilon(\pmin)$.
\end{enumerate}
\end{definition}

\subsection*{Spectral gaps and Kazhdan constants}
Let $Y$ be a finite directed graph, possibly with loops and multiple edges, whose edges $e$ go from an initial vertex $e^-$ to a terminal vertex $e^+$ and carry weights $w(e)>0$; an unweighted graph has all weights equal to~$1$, and the edges of an undirected graph are directed arbitrarily. The degree $\deg(y)$ of a vertex $y$ is the total weight of the edges at~$y$, a loop counted twice, and we assume that every degree is positive. The random walk on $Y$ moves from a vertex along an edge at it, in either direction, chosen with probability proportional to its weight. Its operator $P$ is self-adjoint on $\ell^2(V(Y),\deg)$, with real eigenvalues in $[-1,1]$, and the constant functions are eigenvectors for~$1$. The \emph{spectral gap} of $Y$, written $\gap(Y)$, is $1$ minus the largest eigenvalue of $P$ on the orthogonal complement of the constants. Equivalently, $\gap(Y)$ is the largest $\lambda$ such that
\begin{equation}\label{eq:gap}
\sum_{e\in E(Y)}w(e)\,\|f(e^+)-f(e^-)\|^2\ \ge\ \lambda\sum_{y\in V(Y)}\deg(y)\,\|f(y)\|^2
\end{equation}
for every Hilbert space $\Hil$ and every $f\colon V(Y)\to\Hil$ with $\sum_y\deg(y)f(y)=0$. Indeed, for scalar $f$ the left side of~\eqref{eq:gap} is $\langle(I-P)f,f\rangle$, and the general case follows by expanding $f$ in an orthonormal basis of the span of its values. The degrees, the random walk and $\gap(Y)$ do not depend on the directions of the edges.

We recall the definition of Kazhdan constants and property~(T)~\cite{Kaz67}.

\begin{definition}[Kazhdan constants and property~(T)]\label{def:kazhdan}
Let $G$ be a group and $\Sigma\subseteq G$. A real number $\kappa>0$ is a \emph{Kazhdan constant} of $G$ with respect to $\Sigma$ if, for every unitary representation $\rho$ of $G$ on a Hilbert space $\Hil$ without nonzero invariant vectors and every nonzero $\xi\in\Hil$, some $s\in\Sigma$ satisfies $\|\rho(s)\xi-\xi\|\ge\kappa\|\xi\|$. The group $G$ has \emph{property~(T)} if it has a Kazhdan constant with respect to some finite generating set.
\end{definition}

\begin{definition}[Spectral gap of a Cayley graph in a representation]\label{def:cayleygap}
Let $G$ be a group, $\Sigma\subseteq G$ a finite set and $w\colon\Sigma\to(0,\infty)$. Let $\rho$ be a unitary representation of $G$ on a Hilbert space $\Hil$, and $\lambda\ge0$. The Cayley graph of $G$ with respect to $\Sigma$ and $w$ has \emph{spectral gap at least $\lambda$ in $\rho$} if
\[
\sum_{s\in\Sigma}w(s)\,\|\rho(s)\xi-\xi\|^2\ \ge\ 2\lambda\sum_{s\in\Sigma}w(s)\,\|\xi\|^2
\]
for every $\xi\in\Hil$ orthogonal to the $\rho$-invariant vectors.
\end{definition}

For a normal subgroup $\Lambda$ of finite index in $G$, the \emph{Cayley graph of $G/\Lambda$ with respect to $\Sigma$ and $w$} is the weighted graph with vertex set $G/\Lambda$ and, for each $u\in G/\Lambda$ and $s\in\Sigma$, an edge from $u$ to $u\,(s\Lambda)$ of weight $w(s)$. Let $R_\Lambda$ be the unitary representation of $G$ on $\ell^2(G/\Lambda)$ given by $(R_\Lambda(g)f)(u)\coloneqq f(u\,(g\Lambda))$. Every vertex of this Cayley graph has degree $2\sum_{s\in\Sigma}w(s)$, and the $R_\Lambda$-invariant vectors are the constant functions. So for $f\in\ell^2(G/\Lambda)$ the two sides of the inequality of Definition~\ref{def:cayleygap} in $R_\Lambda$ are the two sides of~\eqref{eq:gap}, and the Cayley graph of $G/\Lambda$ has spectral gap at least $\lambda$ if and only if the Cayley graph of $G$ has spectral gap at least $\lambda$ in~$R_\Lambda$.

\subsection*{The main theorem}
\begin{theorem}\label{thm:main}
Suppose the link distribution $\pi$ and the link assignments $\tau_n$ satisfy condition~\textup{\hyperref[def:D]{(E)}}, let the configuration $\Phi$ have the distribution $\nu^c_n$, the uniform probability measure on the configurations with $\girth(\Gamma_\Phi)\ge L_n$, and put $w(s)\coloneqq|V_s|$ for $s\in S$. There is a constant $\lambda_0>0$, not depending on~$n$ and defined in \hyperref[par:lambda0]{Section~\ref*{sec:proof}}, such that w.o.p.\ the Cayley graph of $G_\Phi$ with respect to $S$ and $w$ has spectral gap at least $\lambda_0$ in every unitary representation of~$G_\Phi$. Consequently, w.o.p.:
\begin{enumerate}[(1)]
\item $\sqrt{2\lambda_0}$ is a Kazhdan constant of $G_\Phi$ with respect to~$S$;
\item for every normal subgroup $\Lambda$ of finite index in $G_\Phi$, the Cayley graph of $G_\Phi/\Lambda$ with respect to $S$ and $w$ has spectral gap at least~$\lambda_0$.
\end{enumerate}
In particular, w.o.p.\ $G_\Phi$ has property~\textup{(T)}.
\end{theorem}

For an odd prime $p$, the link distributions and configurations of~\cite[Example~9.15]{LM} form a model $\Mod(\bpi,c)$ with $\bpi=(\pi_i,\chi_i)_{1\le i\le2}$, two parts, one of them bipartite, and $\pi_1=\pi_2$. W.o.p.\ the group algebra of its random group $G_\Phi$ over every field of characteristic $p$ is not directly finite, $G_\Phi$ is torsion-free and non-elementary hyperbolic but neither sofic nor residually finite, and the cone complex $X_\Phi$ of~\cite[Definition~2.8]{LM} is a finite two-dimensional $K(G_\Phi,1)$~\cite[Corollary~9.13]{LM}. This model satisfies condition~\hyperref[def:Dseveral]{(E)} of Definition~\ref{def:Dseveral}, the version of condition~(E) for several parts (Lemma~\ref{lem:DFoddE}). So Theorem~\ref{thm:several}, the extension of Theorem~\ref{thm:main} to several parts, applies to it and gives the following corollary.

\begin{corollary}\label{cor:oddT}
For every odd prime $p$, there exist $\bpi=(\pi_i,\chi_i)_{1\le i\le2}$ and $c>0$ such that, for a suitable bounded perturbation, w.o.p.\ the random group $G_\Phi$ of $\Mod(\bpi,c)$ has the following properties: the group algebra of $G_\Phi$ over every field of characteristic $p$ is not directly finite, $G_\Phi$ has property~\textup{(T)}, with a Kazhdan constant with respect to $S$ that does not depend on~$n$, $G_\Phi$ is torsion-free and non-elementary hyperbolic but neither sofic nor residually finite, and $X_\Phi$ is a finite two-dimensional $K(G_\Phi,1)$.
\end{corollary}

Theorem~\ref{thm:main} is proved only for the uniform measures $\nu^c_n$ of~\cite[Theorem~A]{LM}, with the bounded perturbations of~\cite[Proposition~9.11]{LM}. Theorem~\ref{thm:several} extends it to the uniform measures on the configurations that respect the blocks of several parts, which include the bipartite configurations of~\cite[Example~8.5]{LM}, and Corollary~\ref{cor:oddT} above and Theorems~\ref{thm:menger} and~\ref{thm:decomp} and Corollaries~\ref{thm:everyprime} and~\ref{cor:freeproduct} below concern the same uniform measures. Our proofs do not cover the non-uniform measures of~\cite[Theorem~B]{LM}, which are only assumed to satisfy the upper bounds (M1) and (M2) of~\cite[\S8.1]{LM} on the probabilities of prescriptions. Besides such upper bounds, the proofs use that, before conditioning on the girth, the bijections $\phi_s$ are independent and uniformly random (\ref{fact:F1} of Section~\ref{sec:parts}), that this conditioning costs at most a factor $\eu^{o(n)}$ (\ref{fact:F2}), and, for property~(FA), the lower bound of Lemma~\ref{lem:insert}.

We follow the description of property~(T) through expanders in Lubotzky's survey~\cite{Lub12}, and prove directly that the Cayley graph of $G_\Phi$ expands in every unitary representation. This gives the spectral gap and the Kazhdan constant of Theorem~\ref{thm:main}, which do not depend on~$n$. Section~\ref{sec:several} extends Theorem~\ref{thm:main} to several parts, ordinary or bipartite (Theorem~\ref{thm:several}), and proves Corollary~\ref{cor:oddT}.

Section~\ref{sec:expanders} recalls Cheeger constants and the expander viewpoint on property~(T), states Ozawa's criterion, and explains the strategy. Section~\ref{sec:rose} proves the facts about letter walks that we need and shows that the vertex--letter graph is an expander. Section~\ref{sec:parts} shows that w.o.p.\ $\Gamma_\Phi$ is an expander. Section~\ref{sec:cayley} turns expansion of these two graphs into a sum of squares in the group algebra of $G_\Phi$, which gives the Cayley graph of $G_\Phi$ a spectral gap in every unitary representation, Section~\ref{sec:proof} proves Theorem~\ref{thm:main}, Section~\ref{sec:several} treats several parts and proves Corollary~\ref{cor:oddT}, Section~\ref{sec:menger} proves Theorem~\ref{thm:menger} and Corollary~\ref{thm:everyprime}, and Section~\ref{sec:free} proves Theorem~\ref{thm:decomp} and Corollary~\ref{cor:freeproduct}.

\subsection*{Property (FA) and Menger curve boundaries}
A group has Serre's \emph{property~(FA)} if every action of it on a simplicial tree without inversions has a fixed vertex. Property~(T) implies property~(FA)~\cite{Wat82}. Under (H1)--(H3), w.o.p.\ $G_\Phi$ is torsion-free and non-elementary hyperbolic, and the cone complex $X_\Phi$ of~\cite[Definition~2.8]{LM} is a finite two-dimensional $K(G_\Phi,1)$~\cite[Theorem~A(3) and Proposition~9.11]{LM}. For such a group, property~(FA) forces the Gromov boundary $\partial G_\Phi$ to be a Menger curve (Proposition~\ref{prop:FA-Menger}). Theorem~\ref{thm:menger} gives property~(FA) under condition~(E), through Theorem~\ref{thm:main}, and under the following condition~\hyperref[def:W]{(F)}, which asks that each row and each column of the turn matrix of one link distribution have few small entries.

For a link distribution $\pi$ that satisfies~(H1) and letters $a,b\in T$ with $b\ne\inv a$, the \emph{turn probability} is $w_\pi(a,b)\coloneqq\pi\bigl(b\in\tau\bigm|\inv a\in\tau\bigr)$, the $\pi$-probability that a link $\tau$ contains $b$ given that it contains~$\inv a$; the \emph{turn matrix} of~\cite[Definition~2.3]{LM} is $W_\pi\coloneqq(w_\pi(a,b))_{a,b\in T}$, with $w_\pi(a,\inv a)\coloneqq0$.

\begin{definition}[Condition (F)]\label{def:W}
A link distribution $\pi$ that satisfies~(H1) satisfies \emph{condition~(F)} if, for some real number $0<w_0\le1$ and some integer $z\ge0$, every row and every column of $W_\pi$ has at most $z$ entries $w_\pi(a,b)<w_0$ with $b\ne\inv a$, and
\[
\lceil|T|/3\rceil>\max\Bigl\{2(z+1),\ z+1+\frac1{w_0}\Bigr\}.
\]
\end{definition}

\begin{theorem}\label{thm:menger}
Consider the model $\Mod(\bpi,c)$ with several parts of Section~\ref{sec:several}, where $\bpi=(\pi_i,\chi_i)_{1\le i\le N}$, and assume that either
\begin{enumerate}[(1)]
\item condition~\textup{\hyperref[def:Dseveral]{(E)}} of Definition~\ref{def:Dseveral} holds; or
\item there exists $i$ such that $\pi_i$ satisfies condition~\textup{\hyperref[def:W]{(F)}} of Definition~\ref{def:W}.
\end{enumerate}
Then w.o.p.\ $G_\Phi$ has property~\textup{(FA)}, so it has no nontrivial splitting as an amalgamated product or an HNN extension; it is one-ended; and $\partial G_\Phi$ is homeomorphic to the Menger curve~$\Menger$. Under~\textup{(1)}, w.o.p.\ $G_\Phi$ also has property~\textup{(T)}.
\end{theorem}

For a prime $p$, consider the link distributions and configurations of~\cite[Example~9.14]{LM} if $p=2$, and of~\cite[Example~9.15]{LM} if $p$ is odd. They form a model $\Mod(\bpi,c)$ with $\bpi=(\pi_i,\chi_i)_{1\le i\le2}$, and w.o.p.\ the group algebra of its random group $G_\Phi$ over every field of characteristic $p$ is not directly finite~\cite[Corollary~9.13]{LM}. The link distributions $\pi_1=\pi_2$ satisfy condition~\hyperref[def:W]{(F)} (Lemma~\ref{lem:Wfamilies}), so Theorem~\ref{thm:menger} applies to $\Mod(\bpi,c)$ and gives the following corollary.

\begin{corollary}\label{thm:everyprime}
For every prime $p$, there exist $\bpi=(\pi_i,\chi_i)_{1\le i\le2}$ and $c>0$ such that, for a suitable bounded perturbation, w.o.p.\ the random group $G_\Phi$ of $\Mod(\bpi,c)$ has the following properties: the group algebra of $G_\Phi$ over every field of characteristic $p$ is not directly finite, $G_\Phi$ has property~\textup{(FA)}, $G_\Phi$ is torsion-free and non-elementary hyperbolic but neither sofic nor residually finite, $X_\Phi$ is a finite two-dimensional $K(G_\Phi,1)$, and $\partial G_\Phi$ is homeomorphic to~$\Menger$.
\end{corollary}

\subsection*{Free products}
Free products give random groups without property~(FA). Let $S=S'\sqcup S''$ with $S'$ and $S''$ nonempty, and put $T'\coloneqq S'\sqcup S'^{-1}$ and $T''\coloneqq S''\sqcup S''^{-1}$. The model $\Mod(\bpi,c)$ is \emph{decomposable along $(S',S'')$} if every link in the support of every $\pi_i$, and every link $\tau_n(x)$, is a subset of $T'$ or a subset of~$T''$.

\begin{theorem}\label{thm:decomp}
Suppose that the labeled configuration model $\Mod(\bpi,c)$ of several parts defined in Section~\ref{sec:several} is decomposable along $(S',S'')$. Then w.o.p.\ $G_\Phi$ is torsion-free and non-elementary hyperbolic, and it is a free product of two infinite groups. So w.o.p.\ $G_\Phi$ has neither property~\textup{(FA)} nor property~\textup{(T)}, it has infinitely many ends, and $\partial G_\Phi$ is disconnected.
\end{theorem}

For a prime $p$, adding an independent alphabet $S_0$ to the link distributions and configurations of~\cite[Example~9.14]{LM} if $p=2$, and of~\cite[Example~9.15]{LM} if $p$ is odd, as in Definition~\ref{def:augment}, gives a model $\Mod(\hat\bpi,c)$ that is decomposable along $(S,S_0)$ (Lemma~\ref{lem:augment}). Its random group is the free product of the random group of Corollary~\ref{thm:everyprime} with a random group on~$S_0$, so it keeps the failure of direct finiteness, and Theorem~\ref{thm:decomp} gives the following corollary.

\begin{corollary}\label{cor:freeproduct}
For every prime $p$, there exist $\bpi=(\pi_i,\chi_i)_{1\le i\le2}$ and $c>0$ such that, for a suitable bounded perturbation, w.o.p.\ the random group $G_\Phi$ of $\Mod(\bpi,c)$ has the following properties: the group algebra of $G_\Phi$ over every field of characteristic $p$ is not directly finite, $G_\Phi$ is torsion-free and non-elementary hyperbolic but neither sofic nor residually finite, $X_\Phi$ is a finite two-dimensional $K(G_\Phi,1)$, and $G_\Phi$ is a free product of two infinite groups; so $G_\Phi$ has neither property~\textup{(FA)} nor property~\textup{(T)}, it has infinitely many ends, and $\partial G_\Phi$ is disconnected.
\end{corollary}

\section{Expanders and property (T)}\label{sec:expanders}

We recall Cheeger constants and Lubotzky's description of property~(T) through expanders, following~\cite{Lub12}, state Ozawa's criterion (Theorem~\ref{thm:ozawa}), and explain how the proof of Theorem~\ref{thm:main} uses it to obtain a spectral gap in every unitary representation.

\subsection*{Cheeger constants}
For an unweighted graph $Y$ and $U\subseteq V(Y)$, put $\vol(U)\coloneqq\sum_{y\in U}\deg(y)$, and let the \emph{edge boundary} $\partial U$ of $U$ be the set of edges joining $U$ to $V(Y)-U$. The \emph{Cheeger constant} of $Y$ is
\[
h(Y)\coloneqq\min\Bigl\{\frac{|\partial U|}{\vol(U)}:\emptyset\ne U\subseteq V(Y),\ \vol(U)\le\tfrac12\vol(V(Y))\Bigr\},
\]
Recall from Section~\ref{sec:statement} that the spectral gap of $Y$, written $\gap(Y)$, is $1$ minus the largest eigenvalue of the random walk operator $P$ of $Y$ on the orthogonal complement of the constants in $\ell^2(V(Y),\deg)$. \emph{Cheeger's inequality}~\cite[Theorem~1]{Chu96} says that $\gap(Y)\ge h(Y)^2/2$.

A family of finite graphs is a \emph{family of expanders} if their spectral gaps are bounded below by a positive constant. By Cheeger's inequality, a family of finite graphs whose Cheeger constants are bounded below by a positive constant $h_0$ is a family of expanders, with spectral gaps at least $h_0^2/2$. For $k$-regular unweighted graphs with $k$ fixed, families of expanders are the usual ones. There expansion is measured by the second largest eigenvalue of the adjacency matrix of~$Y$, which is $k(1-\gap(Y))$ in our notation, and our Cheeger constant is $1/k$ times the usual one; Cheeger's inequality above is the usual upper bound, with $k$ plus that eigenvalue, $k(2-\gap(Y))$, replaced by~$2k$.

\subsection*{Kazhdan constants measure expansion}
Lubotzky views a Kazhdan constant as an expansion constant for Cayley graphs. Let $\Sigma\subseteq G$ be finite and $w\colon\Sigma\to(0,\infty)$. Recall from Definition~\ref{def:kazhdan} that $\kappa>0$ is a Kazhdan constant of $G$ with respect to $\Sigma$ if, for every unitary representation $\rho$ of $G$ on a Hilbert space $\Hil$ without nonzero invariant vectors and every nonzero $\xi\in\Hil$, some $s\in\Sigma$ satisfies $\|\rho(s)\xi-\xi\|\ge\kappa\|\xi\|$, and that $G$ has property~(T) if it has a Kazhdan constant with respect to some finite generating set. Definition~\ref{def:cayleygap} measures this expansion in all unitary representations at once: the Cayley graph of $G$ with respect to $\Sigma$ and $w$ has spectral gap at least $\lambda$ in $\rho$ if
\begin{equation}\label{eq:cayleygap}
\sum_{s\in\Sigma}w(s)\,\|\rho(s)\xi-\xi\|^2\ \ge\ 2\lambda\sum_{s\in\Sigma}w(s)\,\|\xi\|^2
\end{equation}
for every $\xi\in\Hil$ orthogonal to the $\rho$-invariant vectors. If the Cayley graph of $G$ with respect to $\Sigma$ and $w$ has spectral gap at least $\lambda>0$ in every unitary representation, then $\sqrt{2\lambda}$ is a Kazhdan constant of $G$ with respect to $\Sigma$, since the left side of this inequality is at most
\[
\max_{s\in\Sigma}\|\rho(s)\xi-\xi\|^2\sum_{s\in\Sigma}w(s).
\]
Conversely, if $\kappa$ is a Kazhdan constant of $G$ with respect to $\Sigma$, then the Cayley graph has spectral gap at least $\kappa^2\min_sw(s)/(2\sum_sw(s))$ in every unitary representation~$\rho$: apply Definition~\ref{def:kazhdan} to the restriction of $\rho$ to the orthogonal complement of the invariant vectors, a representation without nonzero invariant vectors. So $G$ has property~(T) if and only if, for some finite generating set~$\Sigma$, its Cayley graph has a spectral gap bounded below by a positive constant in all unitary representations at once; and a group with a Kazhdan constant with respect to one finite generating set has one with respect to every finite generating set.

\subsection*{The strategy}
Recall from Section~\ref{sec:statement} that the link assignment $\tau_n$ gives each vertex $x\in V_n=\{1,\dots,n\}$ a link $\tau_n(x)\subseteq T=S\sqcup S^{-1}$, that $V_a=\{x\in V_n:a\in\tau_n(x)\}$ for $a\in T$, that a configuration $\Phi$ defines a graph $\Gamma_\Phi$ on $V_n$ in which each vertex $x$ has exactly one edge with label $a$ for each $a\in\tau_n(x)$, and that $G_\Phi$ is the group generated by $S$ with the labels of the closed paths in $\Gamma_\Phi$ as relators. Put $\vol(V_n)\coloneqq\sum_{x\in V_n}|\tau_n(x)|$, the volume of $V_n$ in $\Gamma_\Phi$ in the sense above.

Theorem~\ref{thm:main} asks for a spectral gap of the Cayley graph of $G_\Phi$ with respect to $S$ and $w(s)=|V_s|$ in every unitary representation at once, bounded below independently of~$n$. We obtain it from Ozawa's criterion, which expresses such a gap as an identity in the real group algebra.

For a group $\Gamma$, the real group algebra $\mathbb R[\Gamma]$ has the involution $\bigl(\sum_gc_gg\bigr)^*\coloneqq\sum_gc_gg^{-1}$; let $\Sigma^2\mathbb R[\Gamma]$ be the set of finite sums $u_1^*u_1+\dots+u_k^*u_k$ with $u_1,\dots,u_k\in\mathbb R[\Gamma]$. A finitely supported symmetric probability measure $\beta$ on $\Gamma$ has the \emph{Laplacian}
\[
\Delta_\beta\coloneqq\frac12\sum_{g\in\Gamma}\beta(g)\,(1-g)^*(1-g)=1-\sum_{g\in\Gamma}\beta(g)\,g\ \in\mathbb R[\Gamma].
\]

\begin{theorem}[Ozawa's criterion~{\cite[Main Theorem]{Oza16}}]\label{thm:ozawa}
Let $\Gamma$ be a group, and let $\beta$ be a finitely supported symmetric probability measure on $\Gamma$ whose support generates~$\Gamma$. Then $\Gamma$ has property~\textup{(T)} if and only if $\Delta_\beta^2-\lambda\Delta_\beta\in\Sigma^2\mathbb R[\Gamma]$ for some $\lambda>0$.
\end{theorem}

We use only the direction from the sum of squares to spectral gaps. If $\Delta_\beta^2-\lambda\Delta_\beta\in\Sigma^2\mathbb R[\Gamma]$, then in every unitary representation $\rho$ the spectrum of $\rho(\Delta_\beta)$ lies in $\{0\}\cup[\lambda,\infty)$. So, this says that the Cayley graph of $\Gamma$ with respect to the support of $\beta$ and the weights $\beta$ has spectral gap at least $\lambda$ in every unitary representation. For $G_\Phi$ we take $\Delta\coloneqq E+F$, where $E\coloneqq\sum_{s\in S}|V_s|(1-s)^*(1-s)$ is the Laplacian of the Cayley graph of $G_\Phi$ with respect to $S$ and $w(s)=|V_s|$, and $F$ measures how far the images of the vertices under an immersion of $\Gamma_\Phi$ into this Cayley graph are from their degree-weighted mean; such immersions exist because the labels of closed paths in $\Gamma_\Phi$ are relators of $G_\Phi$ (Lemma~\ref{lem:copies}). Then $\Delta=2\vol(V_n)\Delta_\beta$ for a suitable $\beta$, and Proposition~\ref{prop:sos} shows that $\Delta^2-\mu_0\Delta$ and $E-c\Delta$ lie in $\Sigma^2\mathbb R[G_\Phi]$ for explicit $\mu_0>0$ and $c\in(0,1)$. The first is the condition of Theorem~\ref{thm:ozawa}, and the second passes the resulting spectral gap from $\Delta$ to $E$, with a bound that does not depend on $n$ (Proposition~\ref{prop:cayley}).

Both sums of squares come from spectral gaps of two finite graphs, through Lemma~\ref{lem:transfer}. The random graph $\Gamma_\Phi$, with the image of each vertex under the immersion placed at that vertex, gives $E-\gap(\Gamma_\Phi)F\in\Sigma^2\mathbb R[G_\Phi]$. The vertex--letter graph $I_n$, which joins each vertex $x$ of $\Gamma_\Phi$ to the letters of its link $\tau_n(x)$ and so records which edges at the identity the immersions of $\Gamma_\Phi$ pass through (\hyperref[fig:starcopy]{Figure~\ref*{fig:star}}), gives a bound on $F$ in the other direction (Lemma~\ref{lem:local}). A positive combination of the two is $\Delta^2-\mu_0\Delta$ when $\gap(I_n)(1+2\gap(\Gamma_\Phi))>1$. Lemmas~\ref{lem:letterwalk}(c) and~\ref{lem:rose} show that $\gap(I_n)$ is close to $1-\lambda_2(\pi)^{1/2}$, where $\lambda_2(\pi)$ is the second largest eigenvalue of the letter walk $K_\pi$ of Section~\ref{sec:statement}, and Proposition~\ref{prop:expansion} with Cheeger's inequality shows that, with probability tending to~$1$, $\gap(\Gamma_\Phi)\ge h^2/2$ for $h$ close to $\displaystyle\frac{1-\lambda_2(\pi)}2-\varepsilon(\pmin)$, where $\pmin=\min_ap_a$ and $\varepsilon$ is the function in condition~\hyperref[def:D]{(E)}, defined in Section~\ref{sec:parts}. So the condition becomes $(1-\lambda_2(\pi)^{1/2})(1+h^2)>1$, which is condition~\hyperref[def:D]{(E)} (Section~\ref{sec:proof}). This combination of local spectral gaps is a form of Garland's method~\cite{Gar73,BS97,Zuk03}, and O'Donnell's presentation~\cite{OD26} of a proof that $\mathrm{SL}_3(\mathbb F_p[X])$ has property~(T) has the same structure.

\begin{figure}[H]
\phantomsection\label{fig:starcopy}
\centering
\begin{tikzpicture}[font=\small]
\begin{scope}
  \node[vtx] (x) at (0,0) {};
  \node[vtx] (xa) at (1.7,0) {};
  \node[vtx] (xb) at (0,1.45) {};
  \node[vtx] (xB) at (0,-1.45) {};
  \draw[gray] (xa) -- ++(35:0.5); \draw[gray] (xa) -- ++(-35:0.5);
  \draw[gray] (xb) -- ++(55:0.5); \draw[gray] (xb) -- ++(125:0.5);
  \draw[gray] (xB) -- ++(-55:0.5); \draw[gray] (xB) -- ++(-125:0.5);
  \draw[thick,midarrow] (x) -- node[below]{$a$} (xa);
  \draw[thick,midarrow] (x) -- node[left]{$b$} (xb);
  \draw[thick,midarrow] (xB) -- node[left]{$b$} (x);
  \node[below left=1pt] at (x) {$x$};
  \node[below=4pt] at (xa) {$x\cdot a$};
  \node[left=3pt] at (xb) {$x\cdot b$};
  \node[left=3pt] at (xB) {$x\cdot b^{-1}$};
  \node at (0.6,-2.35) {in $\Gamma_\Phi$};
\end{scope}
\draw[->,thick] (2.8,0) -- node[above]{$y\mapsto g_xg_y^{-1}$} (4.6,0);
\begin{scope}[xshift=7.1cm]
  \node[vtx] (e) at (0,0) {};
  \node[vtx] (a) at (1.7,0) {};
  \node[vtx] (b) at (0,1.45) {};
  \node[vtx] (B) at (0,-1.45) {};
  \node[circle,fill=gray,inner sep=0pt,minimum size=4.2pt] (A) at (-1.7,0) {};
  \draw[gray,midarrow] (A) -- node[above]{$a$} (e);
  \draw[thick,midarrow] (e) -- node[below]{$a$} (a);
  \draw[thick,midarrow] (e) -- node[right]{$b$} (b);
  \draw[thick,midarrow] (B) -- node[right]{$b$} (e);
  \node[below left=1pt] at (e) {$1$};
  \node[below=4pt] at (a) {$a$};
  \node[left=3pt] at (b) {$b$};
  \node[left=3pt] at (B) {$b^{-1}$};
  \node[below=4pt,gray] at (A) {$a^{-1}$};
  \node at (0,-2.35) {in the Cayley graph of $G_\Phi$};
\end{scope}
\node at (3.7,-3.0) {(a)};
\begin{scope}[yshift=-5.6cm,xshift=1.2cm]
  \node[ltr] (la) at (0,1.5) {};
  \node[ltr] (lA) at (1.6,1.5) {};
  \node[ltr] (lb) at (3.2,1.5) {};
  \node[ltr] (lB) at (4.8,1.5) {};
  \node[above=2pt] at (la) {$a$};
  \node[above=2pt] at (lA) {$a^{-1}$};
  \node[above=2pt] at (lb) {$b$};
  \node[above=2pt] at (lB) {$b^{-1}$};
  \node[vtx] (vx) at (1.6,0) {};
  \node[vtx] (vz) at (3.2,0) {};
  \node[below=2pt] at (vx) {$x$};
  \node[below=2pt] at (vz) {$z$};
  \draw[thick] (vx) -- (la); \draw[thick] (vx) -- (lb); \draw[thick] (vx) -- (lB);
  \draw[thick] (vz) -- (la); \draw[thick] (vz) -- (lA); \draw[thick] (vz) -- (lb);
  \node at (2.4,-1.0) {(b)};
\end{scope}
\end{tikzpicture}
\end{figure}

\section{Letter walks and the vertex--letter graph}\label{sec:rose}

We prove the facts about letter walks that both kinds of expanders rely on, and show that the vertex--letter graph is an expander whose spectral gap is controlled by a letter walk.

Recall from Section~\ref{sec:statement} that the link distribution $\pi$ is a probability distribution on the subsets of $T$, that $p_a$ is the $\pi$-probability that a link contains~$a$, that $\tau_n$ assigns to each vertex $x\in V_n$ its link $\tau_n(x)\subseteq T$, and that $V_a=\{x\in V_n:a\in\tau_n(x)\}$. The letter walk of $\pi$ is the $T\times T$ matrix
\[
K_\pi(a,b)\coloneqq\frac1{p_a}\sum_{\tau\ni a,b}\frac{\pi(\tau)}{|\tau|}\qquad(a,b\in T),
\]
and $\lambda_2(\pi)$ is its second largest eigenvalue, counted with multiplicity; its eigenvalues are real by Lemma~\ref{lem:letterwalk}(a).

For $W\subseteq V_n$ meeting every $V_a$, put $W_a\coloneqq W\cap V_a$. The \emph{letter walk} of $W$ is the $T\times T$ matrix
\[
K_W(a,b)\coloneqq\frac1{|W_a|}\sum_{x\in W_a\cap W_b}\frac1{|\tau_n(x)|}\qquad(a,b\in T),
\]
the transition matrix of the walk that moves from a letter $a$ to a uniformly chosen vertex of $W_a$, and then to a uniformly chosen letter of its link. If $W$ carries the links in the exact proportions $\pi$, then $K_W=K_\pi$. We write $\lambda_2(W)$ for the second largest eigenvalue of $K_W$, counted with multiplicity, and $J$ for the permutation matrix of the involution $a\mapsto\inv a$ of $T$ that exchanges $s$ and $s^{-1}$, so that $(Jf)(a)=f(\inv a)$ for $f\in\mathbb R^T$. Here $\mathbb R^T$ is the space of functions $f\colon T\to\mathbb R$, on which a $T\times T$ matrix $K$ acts by $(Kf)(a)=\sum_{b\in T}K(a,b)f(b)$. On $\mathbb R^T$ we use the inner products
\[
\langle f,g\rangle_W\coloneqq\sum_{a\in T}|W_a|\,f(a)g(a)\qquad\text{and}\qquad\langle f,g\rangle_\pi\coloneqq\sum_{a\in T}p_a\,f(a)g(a),
\]
and we write $\one$ for the constant function $1$ on~$T$.

Part~(c) of Lemma~\ref{lem:letterwalk} compares $K_W$ with $K_\pi$ when $W$ carries the links in proportions close to~$\pi$. For each $n$ let $W_n\subseteq V_n$, and write $W_{n,a}\coloneqq W_n\cap V_a$. We say that the sets $W_n$ are \emph{$\pi$-balanced at scale~$n'$}, where $n'=n'(n)\ge c_1n$ for a constant $c_1>0$ not depending on~$n$, if for every $\tau\subseteq T$ the number of $x\in W_n$ with $\tau_n(x)=\tau$ differs from $n'\pi(\tau)$ by at most a constant not depending on~$n$. By~\ref{cond:P2}, which says that for every link $\tau$ the number of $x\in V_n$ with $\tau_n(x)=\tau$ differs from $n\pi(\tau)$ by at most~$C$, the sets $V_n$ are $\pi$-balanced at scale~$n$.

\begin{lemma}[Letter walks]\label{lem:letterwalk}
Let $\pi$ be a link distribution with $p_a>0$ for all $a\in T$.
\begin{enumerate}[(a)]
\item The matrix $K_W$ is stochastic, and it is self-adjoint and positive semidefinite for $\langle\cdot,\cdot\rangle_W$. So its eigenvalues lie in $[0,1]$, and $1$ is an eigenvalue, with eigenvector $\one$. The same holds for $K_\pi$ and $\langle\cdot,\cdot\rangle_\pi$.
\item If $p_a=p_{\inv a}$ for all $a$ and $\lambda_2(\pi)<1$, then $1$ is an algebraically simple eigenvalue (multiplicity~$1$) of $JK_\pi$, and every other eigenvalue of $JK_\pi$ has modulus at most $\lambda_2(\pi)$.
\item If the sets $W_n\subseteq V_n$ are $\pi$-balanced at scale~$n'$, then for large $n$ the set $W_n$ meets every $V_a$, $K_{W_n}\to K_\pi$ entrywise as $n\to\infty$, and $\lambda_2(W_n)\to\lambda_2(\pi)$.
\end{enumerate}
\end{lemma}

\begin{proof}
(a) For $a\in T$, we have
\[
\sum_{b\in T}K_W(a,b)=\frac1{|W_a|}\sum_{x\in W_a}\,\sum_{b\in\tau_n(x)}\frac1{|\tau_n(x)|}=\frac1{|W_a|}\sum_{x\in W_a}|\tau_n(x)|^{-1}\,|\tau_n(x)|=1,
\]
since a vertex $x\in W_a$ lies in $W_b$ exactly for the letters $b$ of its link $\tau_n(x)$. For $f,g\in\mathbb R^T$,
\begin{align}
\langle K_Wf,g\rangle_W&=\sum_{a\in T}|W_a|\,g(a)\sum_{b\in T}K_W(a,b)f(b)\notag\\
&=\sum_{a,b\in T}\ \sum_{x\in W_a\cap W_b}\frac{g(a)f(b)}{|\tau_n(x)|}\tag{1}\\
&=\sum_{x\in W}\frac1{|\tau_n(x)|}\sum_{a,b\in\tau_n(x)}g(a)f(b)\tag{2}\\
&=\sum_{x\in W}\frac1{|\tau_n(x)|}\Bigl(\sum_{a\in\tau_n(x)}g(a)\Bigr)\Bigl(\sum_{b\in\tau_n(x)}f(b)\Bigr).\tag{3}
\end{align}
The first line is the definition of $\langle\cdot,\cdot\rangle_W$. Line~(1) substitutes the definition of $K_W(a,b)$, whose factor $1/|W_a|$ cancels $|W_a|$. Line~(2) exchanges the sums, since a vertex $x\in W$ lies in $W_a\cap W_b$ exactly when $a,b\in\tau_n(x)$, and line~(3) factors the double sum over $a$ and $b$. The last expression is symmetric in $f$ and $g$, and for $f=g$ it is a sum of terms $|\tau_n(x)|^{-1}\bigl(\sum_{a\in\tau_n(x)}f(a)\bigr)^2\ge0$. A stochastic matrix has no eigenvalue of modulus larger than~$1$. For $K_\pi$, replace the sum over $x\in W$ by $\sum_\tau\pi(\tau)$.

(b) Write $K\coloneqq K_\pi$. Since $p_{\inv a}=p_a$, the matrix $J$ is an orthogonal involution for $\langle\cdot,\cdot\rangle_\pi$, and $J\one=\one$. Both $J$ and $K$ are self-adjoint and fix $\one$, so both preserve the orthogonal complement $\one^\perp$ of $\one$. By~(a) and since $\lambda_2(\pi)<1$, the restriction of $K$ to $\one^\perp$ is self-adjoint with spectrum in $[0,\lambda_2(\pi)]$, so the operator norm of $JK$ on $\one^\perp$ is at most $\lambda_2(\pi)<1$. Since $\mathbb R^T=\mathbb R\one\oplus\one^\perp$ with both summands invariant under $JK$, the eigenvalues of $JK$ are $1$, with eigenvector~$\one$, and those of $JK$ on $\one^\perp$, which have modulus at most $\lambda_2(\pi)$.

(c) For $\tau\subseteq T$, let $N_\tau$ be the number of $x\in W_n$ with $\tau_n(x)=\tau$, and let $C'$ be a constant not depending on $n$ with $|N_\tau-n'\pi(\tau)|\le C'$ for all $\tau$. Let $a\in T$. A vertex $x\in W_n$ lies in $W_{n,a}$ exactly when $a\in\tau_n(x)$, and $p_a=\sum_{\tau\ni a}\pi(\tau)$, so
\[
\bigl||W_{n,a}|-n'p_a\bigr|=\Bigl|\sum_{\tau\ni a}\bigl(N_\tau-n'\pi(\tau)\bigr)\Bigr|\le\sum_{\tau\ni a}\bigl|N_\tau-n'\pi(\tau)\bigr|\le2^{|T|}C',
\]
since at most $2^{|T|}$ subsets $\tau$ of $T$ contain $a$. As $n'p_a\ge c_1p_an$, this makes $|W_{n,a}|$ positive for large $n$. Similarly, for $a,b\in T$,
\[
\Bigl|\sum_{x\in W_{n,a}\cap W_{n,b}}\frac1{|\tau_n(x)|}-n'\sum_{\tau\ni a,b}\frac{\pi(\tau)}{|\tau|}\Bigr|=\Bigl|\sum_{\tau\ni a,b}\frac{N_\tau-n'\pi(\tau)}{|\tau|}\Bigr|\le2^{|T|}C'.
\]
Dividing the first sum by $|W_{n,a}|$ gives $K_{W_n}(a,b)$, so dividing numerator and denominator by $n'$,
\[
K_{W_n}(a,b)=\frac{\sum_{\tau\ni a,b}\pi(\tau)/|\tau|+O(1/n')}{p_a+O(1/n')}\ \longrightarrow\ \frac1{p_a}\sum_{\tau\ni a,b}\frac{\pi(\tau)}{|\tau|}=K_\pi(a,b),
\]
because $n'\ge c_1n\to\infty$ and $p_a>0$. Both $K_{W_n}$ and $K_\pi$ have real eigenvalues by~(a), and the eigenvalues of a matrix, counted with multiplicity, depend continuously on its entries; so their second largest eigenvalues converge, that is, $\lambda_2(W_n)\to\lambda_2(\pi)$.
\end{proof}

\begin{definition}[The vertex--letter graph]\label{def:In}
The \emph{vertex--letter graph} $I_n$ is the bipartite graph with vertex set $V_n\sqcup T$ and an edge $\{x,a\}$ for each $x\in V_n$ and each $a\in\tau_n(x)$. A vertex $x\in V_n$ has degree $|\tau_n(x)|$ in $I_n$, and a letter $a$ has degree~$|V_a|$.
\end{definition}

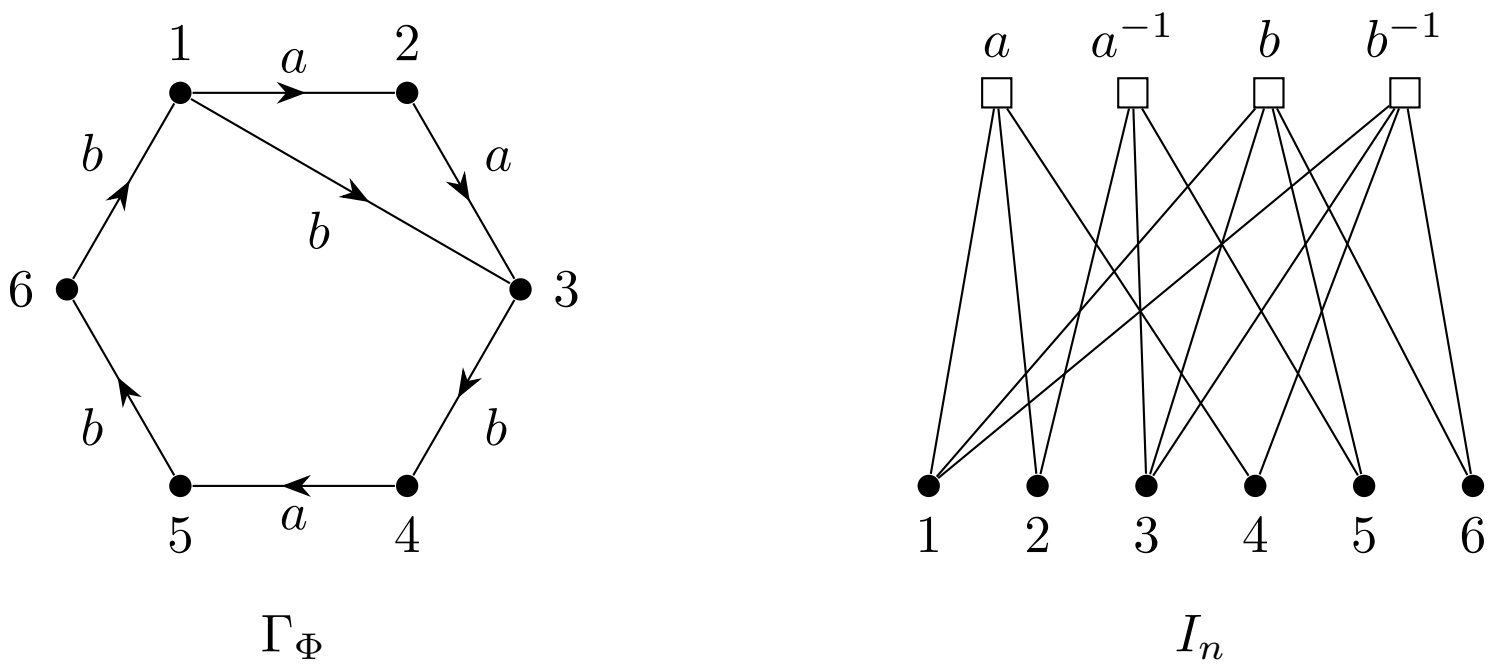
\begin{figure}[H]
\centering
\begin{tikzpicture}[font=\small]
\begin{scope}
  \node[vtx,label={above:$1$}] (v1) at (-0.75,1.3) {};
  \node[vtx,label={above:$2$}] (v2) at (0.75,1.3) {};
  \node[vtx,label={right:$3$}] (v3) at (1.5,0) {};
  \node[vtx,label={below:$4$}] (v4) at (0.75,-1.3) {};
  \node[vtx,label={below:$5$}] (v5) at (-0.75,-1.3) {};
  \node[vtx,label={left:$6$}] (v6) at (-1.5,0) {};
  \draw[midarrow] (v1) -- node[above] {$a$} (v2);
  \draw[midarrow] (v2) -- node[above right] {$a$} (v3);
  \draw[midarrow] (v3) -- node[below right] {$b$} (v4);
  \draw[midarrow] (v4) -- node[below] {$a$} (v5);
  \draw[midarrow] (v5) -- node[below left] {$b$} (v6);
  \draw[midarrow] (v6) -- node[above left] {$b$} (v1);
  \draw[midarrow] (v1) -- node[below left] {$b$} (v3);
  \node at (0,-2.3) {$\Gamma_\Phi$};
\end{scope}
\begin{scope}[xshift=4.2cm]
  \node[ltr,label={above:$a$}] (a) at (0.45,1.3) {};
  \node[ltr,label={above:$a^{-1}$}] (A) at (1.35,1.3) {};
  \node[ltr,label={above:$b$}] (b) at (2.25,1.3) {};
  \node[ltr,label={above:$b^{-1}$}] (B) at (3.15,1.3) {};
  \foreach \i/\x in {1/0,2/0.72,3/1.44,4/2.16,5/2.88,6/3.6}
    \node[vtx,label={below:$\i$}] (w\i) at (\x,-1.3) {};
  \foreach \v/\l in {1/a,1/b,1/B,2/a,2/A,3/A,3/b,3/B,4/a,4/B,5/A,5/b,6/b,6/B}
    \draw (w\v) -- (\l);
  \node at (1.8,-2.3) {$I_n$};
\end{scope}
\end{tikzpicture}
\end{figure}

Lemma~\ref{lem:rose} is the first expander estimate. Two steps of the random walk on $I_n$ starting at a letter are one step of the letter walk of $V_n$, so the positive eigenvalues of the random walk on $I_n$ are square roots of eigenvalues of~$K_{V_n}$. To make this precise, assume that every $\tau_n(x)$ and every $V_a$ is nonempty, and define the averaging operators $R\colon\mathbb R^{V_n}\to\mathbb R^T$ and $\tilde R\colon\mathbb R^T\to\mathbb R^{V_n}$ by
\[
(Rf)(a)\coloneqq\frac1{|V_a|}\sum_{x\in V_a}f(x)\qquad\text{and}\qquad(\tilde Rg)(x)\coloneqq\frac1{|\tau_n(x)|}\sum_{a\in\tau_n(x)}g(a).
\]
Exchanging the sums over $x$ and $b$, since $x\in V_a$ lies in $V_b$ exactly when $b\in\tau_n(x)$, gives
\[
(R\tilde Rg)(a)=\frac1{|V_a|}\sum_{x\in V_a}\frac1{|\tau_n(x)|}\sum_{b\in\tau_n(x)}g(b)=\sum_{b\in T}\Bigl(\frac1{|V_a|}\sum_{x\in V_a\cap V_b}\frac1{|\tau_n(x)|}\Bigr)g(b)=(K_{V_n}g)(a),
\]
that is, $R\tilde R=K_{V_n}$.

\begin{lemma}[The vertex--letter graph is an expander]\label{lem:rose}
Assume that every $\tau_n(x)$ and every $V_a$ is nonempty and that $\lambda_2(V_n)<1$. Then
\[
\gap(I_n)\ \ge\ 1-\sqrt{\lambda_2(V_n)} .
\]
\end{lemma}

\begin{proof}
Let $P$ be the random walk operator of $I_n$, and write a function on $V_n\sqcup T$ as $f=(f_V,f_T)$. The walk moves from a vertex $x$ to a uniformly chosen letter of $\tau_n(x)$, and from a letter $a$ to a uniformly chosen vertex of $V_a$; so, with $R$ and $\tilde R$ as above, $(Pf)_V=\tilde Rf_T$ and $(Pf)_T=Rf_V$, and $R\tilde R=K_{V_n}$. Suppose that $Pf=\lambda f$ with $\lambda>0$ and $f\ne0$. Then $f_T\ne0$, since otherwise $f_V=\lambda^{-1}\tilde Rf_T=0$, and
\[
K_{V_n}f_T=R\tilde Rf_T=\lambda Rf_V=\lambda^2f_T .
\]
So either $\lambda\le\sqrt{\lambda_2(V_n)}$, or $\lambda=1$ and $f_T$ is constant, because $1$ is a simple eigenvalue of $K_{V_n}$; in the second case $f_V=\tilde Rf_T$ is the same constant, and $f$ is constant. Hence $1$ is a simple eigenvalue of $P$, and every other eigenvalue of $P$ is at most $\sqrt{\lambda_2(V_n)}$, which is the claim.
\end{proof}

\section{The random graph is an expander}\label{sec:parts}

We show that, for $0<p_0<\pmin$ and $\lambda_2'>\lambda_2(\pi)$, with overwhelming probability (w.o.p.), that is, with $\nu^c_n$-probability tending to~$1$ for the measure $\nu^c_n$ recalled below, $\Gamma_\Phi$ has Cheeger constant at least $\displaystyle\frac{1-\lambda_2'}2-\varepsilon(p_0)$ (Proposition~\ref{prop:expansion}). The expected number of edges inside a set is controlled by eigenvalues of a letter walk (Lemma~\ref{lem:mean}); the actual number is small for small sets (Lemma~\ref{lem:small}), and close to its expectation for large sets (Lemma~\ref{lem:large}).

For $U\subseteq V_n$ put $\vol(U)\coloneqq\sum_{x\in U}|\tau_n(x)|$, let $e(U)$ be the number of edges of $\Gamma_\Phi$ with both endpoints in $U$, and let $\partial U$ be the edge boundary of $U$ in $\Gamma_\Phi$, as in Section~\ref{sec:expanders}. Every $U\subseteq V_n$ satisfies
\begin{equation}\label{eq:vol}
\vol(U)=2e(U)+|\partial U|,
\end{equation}
a loop being counted once in $e(U)$.

Recall from Section~\ref{sec:statement} that a configuration $\Phi=(\phi_s)_{s\in S}$ consists of bijections $\phi_s\colon V_s\to V_{s^{-1}}$, that $\Gamma_\Phi$ has an edge with label $s$ from $x$ to $\phi_s(x)$ for each $s\in S$ and $x\in V_s$, that $\dmin$ and $\dmax$ are the least and the largest sizes $|\tau_n(x)|$ of links, that $\pmin=\min_ap_a$, and that the integers $L_n$ satisfy $c\log n-C_0\le L_n\le c\log n$. Let $\nu_n$ be the uniform probability measure on the configurations, so that $\nu^c_n$ is $\nu_n$ conditioned on $\girth(\Gamma_\Phi)\ge L_n$. Fix $0<p_0<\pmin$. For $a\in T$, summing~\ref{cond:P2} over the at most $2^{|T|}$ links that contain $a$ shows that $|V_a|$ differs from $np_a$ by at most $2^{|T|}C$; so $|V_a|\ge p_0n$ for large~$n$. A \emph{prescription} is a triple $(x,s,y)$ of a letter $s\in S$, a vertex $x\in V_s$ and a vertex $y\in V_{s^{-1}}$, and it \emph{holds} if $\phi_s(x)=y$~\cite[Definition~2.6]{LM}. We use three facts.
\begin{enumerate}[label=(Fact~\arabic*), ref=Fact~\arabic*, leftmargin=*]
\item\label{fact:F1} Under $\nu_n$, the bijections $\phi_s$, for $s\in S$, are independent and uniformly random, since $\nu_n$ is the uniform measure on the product of the sets of bijections from $V_s$ onto $V_{s^{-1}}$. In particular, for $x\in V_n$ and $a\in\tau_n(x)$, the edge leaving $x$ with label $a$ ends at a uniformly random vertex of~$V_{\inv a}$.
\item\label{fact:F2} $\nu_n(\girth(\Gamma_\Phi)\ge L_n)\ge\eu^{-o(n)}$. This is~\cite[Lemma~3.2]{LM}, whose proof applies to bounded perturbations by the proofs of~\cite[Propositions~8.6 and~9.11]{LM}.
\item\label{fact:F3} Let $N_n=O(\dmax^{2L_n})=o(n)$ be as in~\cite[(3.1)]{LM}. Let $\mathcal S$ be a set of $k$ prescriptions that hold simultaneously with positive $\nu^c_n$-probability, and let $e=(x,s,y)\notin\mathcal S$ be a prescription with $|V_s|>k+N_n$. Then
\[
\nu^c_n(e\text{ holds}\mid\mathcal S\text{ holds})\le\frac1{|V_s|-k-N_n}.
\]
This is~\cite[Lemma~3.3]{LM}, whose proof uses the switching of~\cite[Lemma~3.1]{LM}; the proof of~\cite[Proposition~8.6]{LM} extends it to blocks, and the proof of~\cite[Proposition~9.11]{LM} to bounded perturbations. Consequently, for large $n$, any $q\le p_0n/4$ distinct prescriptions hold simultaneously with $\nu^c_n$-probability at most $(2/(p_0n))^q$: write this probability as the product of the conditional probabilities of the prescriptions given the earlier ones, which is $0$ if some conditioning event has probability $0$; each factor is at most $1/(p_0n-q-N_n)\le2/(p_0n)$, since $|V_s|\ge p_0n$ and $q+N_n\le p_0n/2$ for large~$n$.
\end{enumerate}

Lemma~\ref{lem:mean} bounds the expected number of edges inside a set under~$\nu_n$. The expected graph has the random walk $\bar P$ below, which goes from a vertex to a letter $a$ of its link and then to a uniformly random vertex of $V_{\inv a}$; its nonzero eigenvalues are those of the letter walk twisted by~$J$.

\begin{lemma}[The mean walk]\label{lem:mean}
Let $\lambda_2'>\lambda_2(\pi)$. For all large $n$, every $U\subseteq V_n$ with $\vol(U)\le\frac12\vol(V_n)$ satisfies
\[
\mathbb E_{\nu_n}2e(U)\le\frac{1+\lambda_2'}2\vol(U).
\]
\end{lemma}

\begin{proof}
Let $\bar P$ be the matrix on $V_n\times V_n$ given by
\[
\bar P(x,y)\coloneqq\frac1{|\tau_n(x)|}\sum_{a\in\tau_n(x)}\frac{\one_{V_{\inv a}}(y)}{|V_{\inv a}|},
\]
where, for $W\subseteq V_n$, the indicator function $\one_W$ is $1$ on $W$ and $0$ off~$W$; so $\one_U$ is the vector on $V_n$ that marks the vertices of~$U$. By~\ref{fact:F1}, $|\tau_n(x)|\bar P(x,y)$ is the expected number of oriented edges from $x$ to~$y$, and $2e(U)$ is the number of oriented edges with both endpoints in~$U$; so $\mathbb E_{\nu_n}2e(U)=\langle\bar P\one_U,\one_U\rangle$ for the inner product $\langle g,g'\rangle\coloneqq\sum_x|\tau_n(x)|g(x)g'(x)$ on $\mathbb R^{V_n}$. For $x,y\in V_n$, the letters $a\in\tau_n(x)$ with $y\in V_{\inv a}$ are those with $\inv a\in\tau_n(y)$, and $|V_{\inv a}|=|V_a|$ by~\ref{cond:P1}. So $|\tau_n(x)|\bar P(x,y)$ is the sum of $1/|V_a|$ over the letters $a\in\tau_n(x)$ with $\inv a\in\tau_n(y)$, which is symmetric in $x$ and $y$, since $a\mapsto\inv a$ maps these letters onto the letters $b\in\tau_n(y)$ with $\inv b\in\tau_n(x)$. Hence $\bar P$ is self-adjoint for this inner product; and $\bar P\one=\one$. If $\lambda_2'\ge1$, the lemma holds since $\langle\bar P\one_U,\one_U\rangle\le\vol(U)$; so assume that $\lambda_2(\pi)<\lambda_2'<1$.

\emph{Claim: for large $n$, $1$ is a simple eigenvalue of $\bar P$, and every other eigenvalue of $\bar P$ is at most $\lambda_2'$.} Assuming the claim is true, put $\theta\coloneqq\vol(U)/\vol(V_n)\le\frac12$, and let $g\coloneqq\one_U-\theta\one$, so that $\one_U=\theta\one+g$: here
\[
\theta\one=\frac{\langle\one_U,\one\rangle}{\|\one\|^2}\,\one
\]
is the orthogonal projection of $\one_U$ onto the constant functions, and $g$ is the part of $\one_U$ orthogonal to them. Indeed, for the inner product above, $\|\one\|^2=\vol(V_n)$, $\|\one_U\|^2=\vol(U)$ and $\langle\one_U,\one\rangle=\vol(U)=\theta\|\one\|^2$; so $g$ is orthogonal to $\one$, and
\[
\|g\|^2=\|\one_U\|^2-\theta^2\|\one\|^2=\vol(U)-\theta\vol(U)=(1-\theta)\vol(U).
\]
Hence
\begin{align}
\mathbb E_{\nu_n}2e(U)=\langle\bar P\one_U,\one_U\rangle&=\theta^2\langle\bar P\one,\one\rangle+\langle\bar Pg,g\rangle\tag{1}\\
&\le\theta^2\|\one\|^2+\lambda_2'\|g\|^2\tag{2}\\
&=\theta\vol(U)+\lambda_2'(1-\theta)\vol(U)\tag{3}\\
&=\bigl(\lambda_2'+\theta(1-\lambda_2')\bigr)\vol(U)\le\frac{1+\lambda_2'}2\vol(U).\tag{4}
\end{align}
In line~(1), the first equality was shown above, and the second expands $\langle\bar P(\theta\one+g),\theta\one+g\rangle$: the cross terms $\theta\langle\bar P\one,g\rangle$ and $\theta\langle\bar Pg,\one\rangle$ both equal $\theta\langle\one,g\rangle=0$, since $\bar P\one=\one$ and $\bar P$ is self-adjoint. Line~(2) uses $\bar P\one=\one$ and the claim: $\bar P$ is self-adjoint, so $\one^\perp$ is spanned by eigenvectors of $\bar P$ whose eigenvalues are at most~$\lambda_2'$, and $g\in\one^\perp$. Line~(3) uses $\theta^2\|\one\|^2=\theta\vol(U)$ and the formula for $\|g\|^2$, and line~(4) uses $\theta\le\frac12$ and $1-\lambda_2'>0$.

To prove the claim, let $R$ and $\tilde R$ be the averaging operators defined before Lemma~\ref{lem:rose}; then $R\tilde R=K_{V_n}$, and $\bar P=\tilde RJR$. The matrices $\bar P=\tilde R(JR)$, indexed by $V_n\times V_n$, and $(JR)\tilde R=JK_{V_n}$, indexed by $T\times T$, have the same nonzero eigenvalues, with algebraic multiplicities. Indeed, for matrices $A$ indexed by $V_n\times T$ and $B$ indexed by $T\times V_n$, Sylvester's determinant identity gives
\[
t^{|T|}\det(tI-AB)=t^{|V_n|}\det(tI-BA),
\]
and we apply it with $A=\tilde R$ and $B=JR$. Since the sets $V_n$ are $\pi$-balanced at scale~$n$, Lemma~\ref{lem:letterwalk}(c) gives $K_{V_n}\to K_\pi$, so $JK_{V_n}\to JK_\pi$. By Lemma~\ref{lem:letterwalk}(b) and~(H1), $1$ is an algebraically simple eigenvalue of $JK_\pi$, and its other eigenvalues have modulus at most $\lambda_2(\pi)<\lambda_2'$. Since eigenvalues depend continuously on the matrix, for large $n$ the matrix $JK_{V_n}$ has exactly one eigenvalue of modulus at least $\lambda_2'$, counted with algebraic multiplicity, and this eigenvalue is $1$, since $JK_{V_n}$ is stochastic. The eigenvalues of $\bar P$ are real, since $\bar P$ is self-adjoint, and the claim follows.
\end{proof}

We now define the function $\varepsilon$ of condition~\hyperref[def:D]{(E)}: for $\dmin>4$ and $0<p\le\pmin$, put
\begin{equation}\label{eq:epsdef}
\varepsilon(p)\coloneqq\biggl(\frac2{\dmin}\biggl(2+\max\biggl\{\log\frac{2\dmax}{p},\ \frac{8+\dmin\log\frac{8\eu\,\dmax}{\dmin p}}{\dmin-4}\biggr\}\biggr)\biggr)^{1/2}.
\end{equation}
Both entries of the maximum decrease as $p$ increases, so $\varepsilon$ is continuous and decreasing.
Here we use part~(i) of condition~\hyperref[def:D]{(E)} in the form $\dmin>4$: it makes $\varepsilon(p_0)$ and the number $\delta$ below well defined. Put $A\coloneqq8\eu\,\dmax/(\dmin p_0)$; since $\dmax\ge\dmin$ and $p_0<1$, we have $A\ge8\eu>1$. Define $\delta\in(0,1)$ by
\begin{equation}\label{eq:defdelta}
\log\frac1\delta\coloneqq\max\Bigl\{\log\frac{2\dmax}{p_0},\ \frac{8+\dmin\log A}{\dmin-4}\Bigr\},\tag{definition of $\delta$}
\end{equation}
so that, by the formula for $\varepsilon$ and~\eqref{eq:defdelta},
\begin{equation}\label{eq:eps}
\frac{\varepsilon(p_0)^2\dmin}2=2+\log\frac1\delta .
\end{equation}
A set $U\subseteq V_n$ is \emph{small} if $|U|\le\delta n$, and \emph{large} otherwise.

\begin{lemma}[Small sets]\label{lem:small}
Assume that $\dmin\ge8$, which is part~(i) of condition~\hyperref[def:D]{(E)}. Then w.o.p.\ every nonempty small set $U\subseteq V_n$ satisfies $2e(U)<\frac12\vol(U)$.
\end{lemma}

\begin{proof}
The proof uses condition~\hyperref[def:D]{(E)}(i) only in the form $\dmin-4>0$, at the places marked below. The first entry of the maximum in~\eqref{eq:defdelta} gives
\begin{equation}\label{eq:deltai}
\delta\le\frac{p_0}{2\dmax}.\tag{definition of $\delta$ (i)}
\end{equation}
The second entry, multiplied by $\dmin-4$, which is positive by condition~\hyperref[def:D]{(E)}(i), gives
\begin{equation}\label{eq:delta}
(\dmin-4)\log\frac1\delta\ge8+\dmin\log A .\tag{definition of $\delta$ (ii)}
\end{equation}
Since $A>1$, the right side of~\eqref{eq:delta} is larger than $(\dmin-4)\log A$; dividing by $\dmin-4>0$, again by condition~\hyperref[def:D]{(E)}(i), gives $\log(1/\delta)>\log A$, so $\delta<1/A$.

Let $k\coloneqq|U|$ for a set $U\subseteq V_n$ with $1\le|U|\le\delta n$, and put $q\coloneqq\lceil\dmin k/4\rceil$, so $q$ represents a lower bound on the number of edges inside~$U$ when $2e(U)\ge\frac12\vol(U)$. Then $q\le\dmax\delta n/4+1\le p_0n/8+1\le p_0n/4$ for large~$n$, by~\eqref{eq:deltai}.

Suppose that the lemma fails for~$U$, that is, $2e(U)\ge\frac12\vol(U)$. Since $\vol(U)\ge\dmin k$, this gives $e(U)\ge\dmin k/4$, so $e(U)\ge q$, and $q$ distinct prescriptions $(x,s,y)$ with $x,y\in U$ hold: the edges inside~$U$, each read in the direction in which its label lies in~$S$. There are at most $\dmax k^2$ prescriptions with both endpoints in $U$, since each $x\in U$ allows at most $|\tau_n(x)\cap S|\le\dmax$ letters $s$ and $k$ vertices~$y$. Hence, for $r_k\coloneqq\eu A^{\dmin/4}(k/n)^{(\dmin-4)/4}$,
\begin{align}
r_k^{\,k}&=\Bigl(\frac{\eu n}k\Bigr)^k\Bigl(\frac{Ak}n\Bigr)^{\dmin k/4}\tag{1}\\
&\ge\Bigl(\frac{\eu n}k\Bigr)^k\Bigl(\frac{Ak}n\Bigr)^q\tag{2}\\
&\ge\Bigl(\frac{\eu n}k\Bigr)^k\Bigl(\frac{2\eu\,\dmax k^2}{q\,p_0n}\Bigr)^q\tag{3}\\
&\ge\binom nk\binom{\dmax k^2}q\Bigl(\frac2{p_0n}\Bigr)^q\tag{4}\\
&\ge\nu^c_n\bigl(\exists\,U\colon|U|=k,\ 2e(U)\ge\tfrac12\vol(U)\bigr).\tag{5}
\end{align}
Line~(1) collects the powers of $k/n$. Line~(2) uses $Ak/n\le A\delta\le1$ and $q\ge\dmin k/4$. Line~(3) uses $k^2/q\le4k/\dmin$, which follows from $q\ge\dmin k/4$, and the definition of~$A$. Line~(4) uses $\binom nk\le(\eu n/k)^k$ and $\binom{\dmax k^2}q\le(\eu\dmax k^2/q)^q$. Line~(5) counts the sets $U$ of size $k$ and the sets of $q$ prescriptions with both endpoints in $U$, and bounds the probability that $q$ given prescriptions hold by~\ref{fact:F3}.

\textbf{Case: $k\le\sqrt n$.} Since $\dmin-4>0$ by condition~\hyperref[def:D]{(E)}(i), $r_k$ increases with $k$, so $r_k\le r_\star\coloneqq\eu A^{\dmin/4}n^{-(\dmin-4)/8}$, which tends to $0$, again because $\dmin>4$.

\textbf{Case: $\sqrt n<k\le\delta n$.} Then $k/n\le\delta$, so $r_k\le\eu A^{\dmin/4}\delta^{(\dmin-4)/4}$, since $\dmin-4>0$ by condition~\hyperref[def:D]{(E)}(i); and~\eqref{eq:delta} gives
\[
\log r_k\le1+\frac{\dmin}4\log A-\frac{\dmin-4}4\log\frac1\delta\le1+\frac{\dmin}4\log A-\frac{8+\dmin\log A}4=-1 .
\]

Summing over $k$, and taking $n$ so large that $r_\star\le\frac12$, we find that the probability that some nonempty small $U$ has $2e(U)\ge\frac12\vol(U)$ is at most
\[
\sum_{k\ge1}r_\star^{\,k}+\sum_{k>\sqrt n}\eu^{-k}\le2r_\star+2\eu^{-\sqrt n},
\]
which tends to~$0$.
\end{proof}

We now deal with large sets, which are the sets $U\subseteq V_n$ with $|U|>\delta n$.

\begin{lemma}[Large sets]\label{lem:large}
W.o.p.\ every large set $U\subseteq V_n$ satisfies
\[
e(U)\le\mathbb E_{\nu_n}e(U)+\tfrac12\varepsilon(p_0)\vol(U).
\]
\end{lemma}

\begin{proof}
Fix a large set $U\subseteq V_n$. Under $\nu_n$ we have $e(U)=\sum_{s\in S}|U_s|$, with $U_s\coloneqq\{x\in U\cap V_s:\phi_s(x)\in U\}$; indeed, each edge inside $U$ is counted at the endpoint that it leaves with a label in~$S$. By~\ref{fact:F1}, the $|U_s|$ are independent, and $\phi_s(U\cap V_s)$ is a uniformly random subset of size $|U\cap V_s|$ of $V_{s^{-1}}$; so $|U_s|$ is the number of elements of $U$ in a sample of $|U\cap V_s|$ elements of $V_{s^{-1}}$ drawn without replacement. By Hoeffding's comparison of sampling without and with replacement~\cite[Theorem~4]{Hoe63} and Hoeffding's lemma~\cite[\S4]{Hoe63}, $\mathbb E\exp(z(|U_s|-\mathbb E|U_s|))\le\exp(z^2|U\cap V_s|/8)$ for $z\in\mathbb R$. For $t>0$ put $z\coloneqq4t/\vol(U)$. Then
\begin{align}
\nu_n\bigl(e(U)-\mathbb E_{\nu_n}e(U)\ge t\bigr)
&\le\eu^{-zt}\,\mathbb E_{\nu_n}\exp\bigl(z(e(U)-\mathbb E_{\nu_n}e(U))\bigr)\tag{1}\\
&=\eu^{-zt}\prod_{s\in S}\mathbb E\exp\bigl(z(|U_s|-\mathbb E|U_s|)\bigr)\tag{2}\\
&\le\exp\bigl(-zt+z^2\vol(U)/8\bigr)\tag{3}\\
&=\exp\bigl(-2t^2/\vol(U)\bigr).\tag{4}
\end{align}
Line~(1) is Markov's inequality, line~(2) the independence of the $|U_s|$, line~(3) Hoeffding's bound together with $\sum_{s\in S}|U\cap V_s|=\sum_{x\in U}|\tau_n(x)\cap S|\le\vol(U)$, and line~(4) the choice of~$z$. For $t\coloneqq\frac12\varepsilon(p_0)\vol(U)$, using $\vol(U)\ge\dmin|U|$ and~\eqref{eq:eps}, the bound becomes
\[
\exp\Bigl(-\frac{\varepsilon(p_0)^2\vol(U)}2\Bigr)\le\exp\Bigl(-\frac{\varepsilon(p_0)^2\dmin}2|U|\Bigr)=\exp\Bigl(-|U|\Bigl(2+\log\frac1\delta\Bigr)\Bigr).
\]
For $k\ge\delta n$, there are at most $\binom nk\le(\eu n/k)^k\le(\eu/\delta)^k$ subsets of $V_n$ of size~$k$. So the $\nu_n$-probability that the inequality of the lemma fails for some large $U$ is at most
\[
\sum_{k\ge\delta n}\Bigl(\frac\eu\delta\Bigr)^k\exp\Bigl(-k\Bigl(2+\log\frac1\delta\Bigr)\Bigr)=\sum_{k\ge\delta n}\eu^{-k}\le2\eu^{-\delta n}.
\]
Since $\nu^c_n$ is $\nu_n$ conditioned on an event of $\nu_n$-probability at least $\eu^{-o(n)}$, by~\ref{fact:F2}, the $\nu^c_n$-probability of this failure is at most $2\eu^{-\delta n+o(n)}$, which tends to~$0$.
\end{proof}

For $\lambda_2'>\lambda_2(\pi)$ put $\displaystyle h'\coloneqq\frac{1-\lambda_2'}2-\varepsilon(p_0)$; it is the lower bound on the Cheeger constant of $\Gamma_\Phi$ in Proposition~\ref{prop:expansion}. For $\lambda>0$, a finite graph $Y$ is a \emph{$\lambda$-expander} if its spectral gap $\gap(Y)$ is at least~$\lambda$.

\begin{proposition}[The random graph is an expander]\label{prop:expansion}
Assume that $\dmin\ge8$, which is part~(i) of condition~\hyperref[def:D]{(E)}, let $\lambda_2'>\lambda_2(\pi)$, and suppose that $h'$ is positive. Then w.o.p.\ every nonempty $U\subseteq V_n$ with $\vol(U)\le\frac12\vol(V_n)$ satisfies $|\partial U|\ge h'\vol(U)$. In particular, w.o.p.\ $\Gamma_\Phi$ is connected and $\gap(\Gamma_\Phi)\ge h'^2/2$.
\end{proposition}

\begin{proof}
Let $n$ be so large that Lemma~\ref{lem:mean} holds for $\lambda_2'$, and assume the events of Lemmas~\ref{lem:small} and~\ref{lem:large}. Let $U\subseteq V_n$ be nonempty with $\vol(U)\le\frac12\vol(V_n)$.

\textbf{Case: $U$ is small.} By Lemma~\ref{lem:small} and~\eqref{eq:vol}, $|\partial U|>\frac12\vol(U)\ge h'\vol(U)$, since $h'\le\frac12$.

\textbf{Case: $U$ is large.} By Lemma~\ref{lem:large} and Lemma~\ref{lem:mean},
\[
2e(U)\le\mathbb E_{\nu_n}2e(U)+\varepsilon(p_0)\vol(U)\le\Bigl(\frac{1+\lambda_2'}2+\varepsilon(p_0)\Bigr)\vol(U),
\]
so, by~\eqref{eq:vol} and the definition of~$h'$,
\[
|\partial U|=\vol(U)-2e(U)\ge\Bigl(1-\frac{1+\lambda_2'}2-\varepsilon(p_0)\Bigr)\vol(U)=\Bigl(\frac{1-\lambda_2'}2-\varepsilon(p_0)\Bigr)\vol(U)=h'\vol(U).
\]

By the first assertion, $h(\Gamma_\Phi)\ge h'$, and Cheeger's inequality gives $\gap(\Gamma_\Phi)\ge h'^2/2$. So $\Gamma_\Phi$ is connected since it is an $(h'^2/2)$-expander. The hypotheses $\dmin\ge8$ and $h'>0$ are where condition~\hyperref[def:D]{(E)} enters this proposition; Section~\ref{sec:proof} derives $h'>0$ from its part~(iii).
\end{proof}

\section{The Cayley graph expands in every unitary representation}\label{sec:cayley}

We turn spectral gaps of the vertex--letter graph $I_n$ and of $\Gamma_\Phi$ into a sum of squares in the group algebra of $G_\Phi$ (Proposition~\ref{prop:sos}), which gives the Cayley graph $\operatorname{Cay}(G_\Phi,S)$ of $G_\Phi$ with respect to $S$ a spectral gap in every unitary representation of~$G_\Phi$ (Proposition~\ref{prop:cayley}).

Throughout this section, $\Phi$ is a configuration such that $\Gamma_\Phi$ is connected and has no loops and every $\tau_n(x)$ and every $V_a$ is nonempty, $G\coloneqq G_\Phi$, and $w(s)\coloneqq|V_s|$ for $s\in S$. Since $\Gamma_\Phi$ has no loops, $|\tau_n(x)|$ is the degree of $x$ in $\Gamma_\Phi$. For $x\in V_n$ and $a\in\tau_n(x)$, we write $x\cdot a$ for the other end of the edge leaving $x$ with label~$a$; this edge, read backwards, is the edge leaving $x\cdot a$ with label~$\inv a$. Counting the pairs $(x,a)$ with $a\in\tau_n(x)$ in two ways gives $\sum_{a\in T}|V_a|=\vol(V_n)$, with $\vol$ as in Section~\ref{sec:parts}; and $|V_{s^{-1}}|=|V_s|$ for $s\in S$, by~\ref{cond:P1}. Hence
\begin{equation}\label{eq:volS}
2\sum_{s\in S}|V_s|=\sum_{a\in T}|V_a|=\vol(V_n).
\end{equation}

\subsection*{Immersions of the random graph \texorpdfstring{$\Gamma_\Phi$}{Γ\textunderscoreΦ}}
The Cayley graph of $G$ with respect to $S$ has vertex set $G$ and, for each $g\in G$ and $s\in S$, an edge from $g$ to $gs$ with label~$s$, which read backwards has label~$s^{-1}$; so for $a\in T$, the edge from $g$ to $ga$ has label~$a$. Fix a vertex $x_0$ of $\Gamma_\Phi$. For $x\in V_n$, let $g_x\in G$ be the element represented by the label of a path in $\Gamma_\Phi$ from $x$ to~$x_0$, which exists since $\Gamma_\Phi$ is connected. It does not depend on the path: if $\gamma$ and $\gamma'$ are two such paths, then $\gamma$ followed by $\gamma'$ read backwards is a closed path in $\Gamma_\Phi$, so its label $\ell(\gamma)\ell(\gamma')^{-1}$ is a relator of~$G$. For $x\in V_n$, define $\iota_x\colon V_n\to G$ by $\iota_x(y)\coloneqq g_xg_y^{-1}$.

\begin{lemma}[Immersions of the random graph $\Gamma_\Phi$]\label{lem:copies}
Let $x\in V_n$ and $a\in\tau_n(x)$. Then $g_x=a\,g_{x\cdot a}$. Consequently, for every $x\in V_n$:
\begin{enumerate}[(a)]
\item $\iota_x$ sends $x$ to the identity, and each edge of $\Gamma_\Phi$ from $y$ to $y'$ with label~$b$ to the edge of the Cayley graph from $\iota_x(y)$ to $\iota_x(y')$, which has label~$b$;
\item for each $a\in\tau_n(x)$, $\iota_x$ sends the edge leaving $x$ with label $a$ to the edge from the identity to~$a$.
\end{enumerate}
\end{lemma}

\begin{proof}
The edge leaving $x$ with label $a$, followed by a path in $\Gamma_\Phi$ from $x\cdot a$ to $x_0$, is a path from $x$ to $x_0$, whose label is $a$ followed by the label of the second path; so $g_x=a\,g_{x\cdot a}$.

(a) We have $\iota_x(x)=g_xg_x^{-1}$, the identity. For an edge from $y$ to $y'$ with label $b$, we have $y'=y\cdot b$, so $g_y=b\,g_{y'}$ and $\iota_x(y')=g_xg_{y'}^{-1}=g_xg_y^{-1}b=\iota_x(y)\,b$; so the edge of the Cayley graph from $\iota_x(y)$ to $\iota_x(y')$ has label~$b$.

(b) Take $y=x$ and $b=a$ in~(a), and use $\iota_x(x\cdot a)=g_xg_{x\cdot a}^{-1}=a$.
\end{proof}

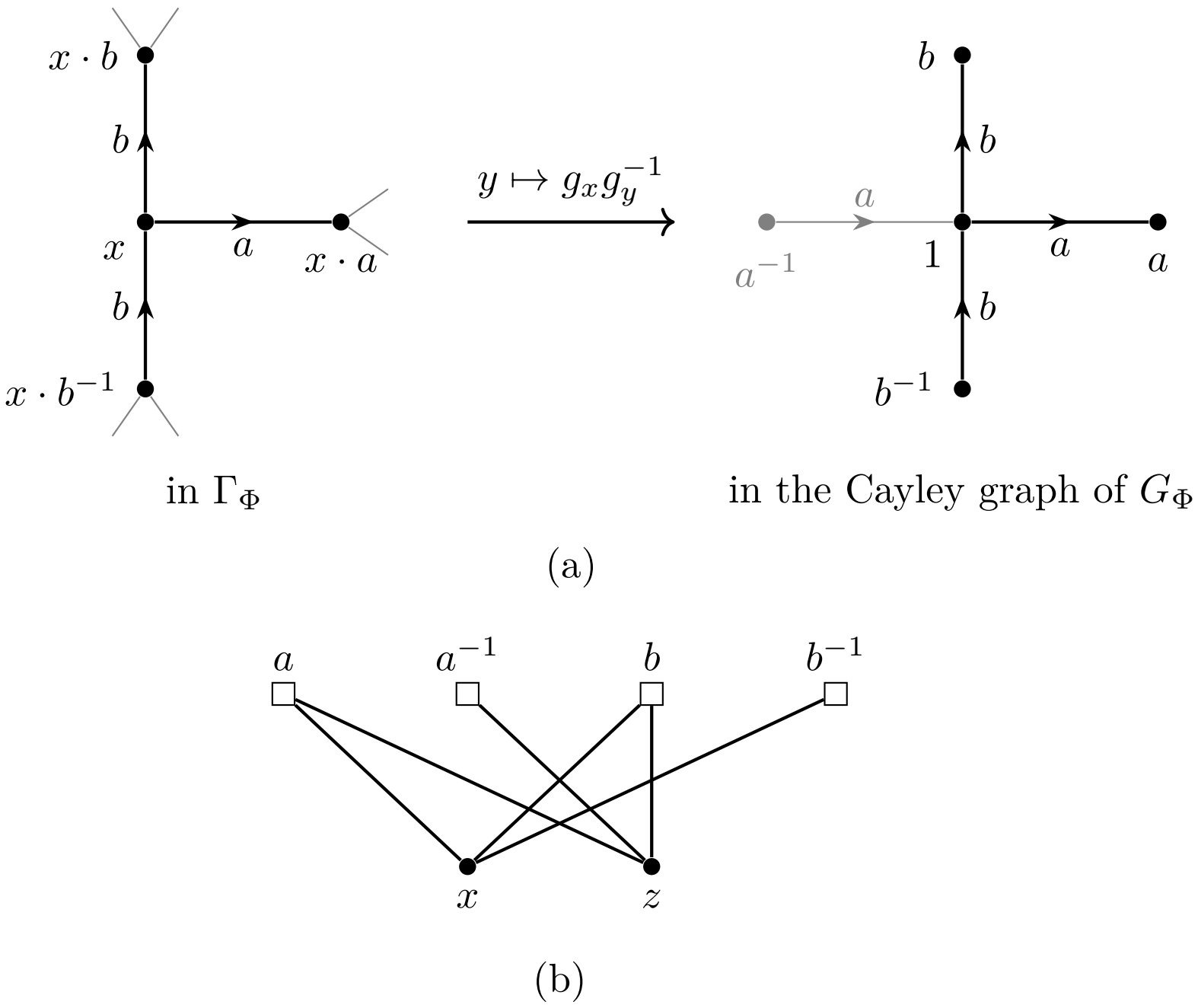
\begin{figure}[H]
\centering
\begin{tikzpicture}[font=\small]
\begin{scope}
  \node[vtx] (x) at (0,0) {};
  \node[vtx] (xa) at (1.7,0) {};
  \node[vtx] (xb) at (0,1.45) {};
  \node[vtx] (xB) at (0,-1.45) {};
  \draw[gray] (xa) -- ++(35:0.5); \draw[gray] (xa) -- ++(-35:0.5);
  \draw[gray] (xb) -- ++(55:0.5); \draw[gray] (xb) -- ++(125:0.5);
  \draw[gray] (xB) -- ++(-55:0.5); \draw[gray] (xB) -- ++(-125:0.5);
  \draw[thick,midarrow] (x) -- node[below]{$a$} (xa);
  \draw[thick,midarrow] (x) -- node[left]{$b$} (xb);
  \draw[thick,midarrow] (xB) -- node[left]{$b$} (x);
  \node[below left=1pt] at (x) {$x$};
  \node[below=4pt] at (xa) {$x\cdot a$};
  \node[left=3pt] at (xb) {$x\cdot b$};
  \node[left=3pt] at (xB) {$x\cdot b^{-1}$};
  \node at (0.6,-2.35) {in $\Gamma_\Phi$};
\end{scope}
\draw[->,thick] (2.8,0) -- node[above]{$y\mapsto g_xg_y^{-1}$} (4.6,0);
\begin{scope}[xshift=7.1cm]
  \node[vtx] (e) at (0,0) {};
  \node[vtx] (a) at (1.7,0) {};
  \node[vtx] (b) at (0,1.45) {};
  \node[vtx] (B) at (0,-1.45) {};
  \node[circle,fill=gray,inner sep=0pt,minimum size=4.2pt] (A) at (-1.7,0) {};
  \draw[gray,midarrow] (A) -- node[above]{$a$} (e);
  \draw[thick,midarrow] (e) -- node[below]{$a$} (a);
  \draw[thick,midarrow] (e) -- node[right]{$b$} (b);
  \draw[thick,midarrow] (B) -- node[right]{$b$} (e);
  \node[below left=1pt] at (e) {$1$};
  \node[below=4pt] at (a) {$a$};
  \node[left=3pt] at (b) {$b$};
  \node[left=3pt] at (B) {$b^{-1}$};
  \node[below=4pt,gray] at (A) {$a^{-1}$};
  \node at (0,-2.35) {in the Cayley graph of $G_\Phi$};
\end{scope}
\node at (3.7,-3.0) {(a)};
\begin{scope}[yshift=-5.6cm,xshift=1.2cm]
  \node[ltr] (la) at (0,1.5) {};
  \node[ltr] (lA) at (1.6,1.5) {};
  \node[ltr] (lb) at (3.2,1.5) {};
  \node[ltr] (lB) at (4.8,1.5) {};
  \node[above=2pt] at (la) {$a$};
  \node[above=2pt] at (lA) {$a^{-1}$};
  \node[above=2pt] at (lb) {$b$};
  \node[above=2pt] at (lB) {$b^{-1}$};
  \node[vtx] (vx) at (1.6,0) {};
  \node[vtx] (vz) at (3.2,0) {};
  \node[below=2pt] at (vx) {$x$};
  \node[below=2pt] at (vz) {$z$};
  \draw[thick] (vx) -- (la); \draw[thick] (vx) -- (lb); \draw[thick] (vx) -- (lB);
  \draw[thick] (vz) -- (la); \draw[thick] (vz) -- (lA); \draw[thick] (vz) -- (lb);
  \node at (2.4,-1.0) {(b)};
\end{scope}
\end{tikzpicture}
\caption{The immersion $\iota_x$ of $\Gamma_\Phi$ based at~$x$ (Lemma~\ref{lem:copies}) and the vertex--letter graph. (a)~Left: a vertex $x$ of $\Gamma_\Phi$ with $\tau_n(x)=\{a,b,b^{-1}\}$, and the edges leaving it with these labels, drawn in the direction in which their labels lie in~$S$; other edges are gray. Right: the immersion $\iota_x\colon y\mapsto g_xg_y^{-1}$ sends $x$ to the identity $1$ of the Cayley graph of $G_\Phi$, and these edges to the edges from $1$ to $a$, $b$ and $b^{-1}$, with the same labels and directions. The edge from $a^{-1}$ to $1$, in gray, is not the image of an edge at~$x$. (b)~The part of $I_n$ spanned by $x$, a second vertex $z$ with $\tau_n(z)=\{a,a^{-1},b\}$, and the letters, drawn as squares. In the proof of Lemma~\ref{lem:local}(b), each letter $c$ carries the element $c$ of $\mathbb R[G_\Phi]$, and $x$ carries $g_xM$, the degree-weighted mean of the images $\iota_x(y)=g_xg_y^{-1}$ of the vertices $y$ of~$\Gamma_\Phi$.}\label{fig:star}
\end{figure}

By Lemma~\ref{lem:copies}(a), $\iota_x$ sends the edge leaving each vertex $y$ with label $b$ to the edge leaving $\iota_x(y)$ with label~$b$. Since distinct edges leaving a vertex have distinct labels, $\iota_x$ is injective on the edges leaving each vertex; that is, it is an \emph{immersion}. We call $\iota_x$ the \emph{immersion of $\Gamma_\Phi$ based at~$x$}. By Lemma~\ref{lem:copies}(b), it passes through the edge from the identity to $a$ for every $a\in\tau_n(x)$. So the edges $\{x,a\}$ of the vertex--letter graph $I_n$ record, for each vertex $x$ of $\Gamma_\Phi$, the edges at the identity through which $\iota_x$ passes (Figure~\ref{fig:star}).

\subsection*{Sums of squares}
We work in the real group algebra $\mathbb R[G]$, with the involution $\bigl(\sum_gc_gg\bigr)^*\coloneqq\sum_gc_gg^{-1}$. Let $\Sigma^2\mathbb R[G]$ be the set of finite sums $u_1^*u_1+\dots+u_k^*u_k$ with $u_1,\dots,u_k\in\mathbb R[G]$, and for $X,Y\in\mathbb R[G]$ write $X\succeq Y$ if $X-Y\in\Sigma^2\mathbb R[G]$. A unitary representation $\rho$ of $G$ on $\Hil$ extends linearly to $\mathbb R[G]$, with $\rho(XY)=\rho(X)\rho(Y)$ and $\rho(X^*)=\rho(X)^*$. So $\langle\rho(u^*u)\xi,\xi\rangle=\|\rho(u)\xi\|^2$ for $u\in\mathbb R[G]$ and $\xi\in\Hil$, and if $X\succeq Y$, then the operator $\rho(X)-\rho(Y)$ is nonnegative.

Lemma~\ref{lem:transfer} is the source of positivity in this section: it turns a spectral gap of a finite graph into a sum of squares in $\mathbb R[G]$, for any elements of $\mathbb R[G]$ placed at the vertices of the graph; \cite[Example~5]{Oza16} does this for the link graph of a generating set, with each generator placed at its own vertex. Let $Y$ be a finite directed graph, possibly with loops and multiple edges, whose edges $e$ go from an initial vertex $e^-$ to a terminal vertex $e^+$ and carry weights $w(e)>0$, and whose degrees $\deg(y)$, the total weights of the edges at~$y$ with a loop counted twice, are positive. The random walk on $Y$ moves from a vertex along an edge at it, in either direction, chosen with probability proportional to its weight, and $\gap(Y)$ is $1$ minus the largest eigenvalue of its operator on the orthogonal complement of the constants in $\ell^2(V(Y),\deg)$; the degrees and $\gap(Y)$ do not depend on the directions of the edges. Put $\vol(Y)\coloneqq\sum_y\deg(y)$, and for a map $\varphi\colon V(Y)\to\mathbb R[G]$ let
\[
\bar\varphi\coloneqq\frac1{\vol(Y)}\sum_{y\in V(Y)}\deg(y)\,\varphi(y)
\]
be its degree-weighted mean.

\begin{lemma}[Transfer]\label{lem:transfer}
For every map $\varphi\colon V(Y)\to\mathbb R[G]$,
\[
\sum_{e\in E(Y)}w(e)\bigl(\varphi(e^+)-\varphi(e^-)\bigr)^*\bigl(\varphi(e^+)-\varphi(e^-)\bigr)\ \succeq\ \gap(Y)\sum_{y\in V(Y)}\deg(y)\bigl(\varphi(y)-\bar\varphi\bigr)^*\bigl(\varphi(y)-\bar\varphi\bigr).
\]
\end{lemma}

\begin{proof}
For a real symmetric matrix $Q$ indexed by $V(Y)\times V(Y)$, put
\[
Q[\varphi]\coloneqq\sum_{y,y'\in V(Y)}Q(y,y')\,\varphi(y)^*\varphi(y'),
\]
which is linear in~$Q$. For $v\in\mathbb R^{V(Y)}$, the matrix $vv^{\mathsf T}$ gives $(vv^{\mathsf T})[\varphi]=u^*u$ with $u\coloneqq\sum_yv(y)\varphi(y)$. Let $\one_y\in\mathbb R^{V(Y)}$ be the indicator vector of~$y$, and $m\in\mathbb R^{V(Y)}$ the vector with entries $m(y)\coloneqq\deg(y)/\vol(Y)$, so that $\bar\varphi=\sum_ym(y)\varphi(y)$. Put
\[
Q_Y\coloneqq\sum_{e\in E(Y)}w(e)\,(\one_{e^+}-\one_{e^-})(\one_{e^+}-\one_{e^-})^{\mathsf T}-\gap(Y)\sum_{y\in V(Y)}\deg(y)\,(\one_y-m)(\one_y-m)^{\mathsf T}.
\]
By linearity, $Q_Y[\varphi]$ is the left side of the inequality of the lemma minus its right side.

For $f\in\mathbb R^{V(Y)}$ with degree-weighted mean $\bar f\coloneqq\sum_ym(y)f(y)$, we have
\[
f^{\mathsf T}Q_Yf=\sum_ew(e)\bigl(f(e^+)-f(e^-)\bigr)^2-\gap(Y)\sum_y\deg(y)\bigl(f(y)-\bar f\bigr)^2 .
\]
Recall from~\eqref{eq:gap} that $\sum_ew(e)\|g(e^+)-g(e^-)\|^2\ge\gap(Y)\sum_y\deg(y)\|g(y)\|^2$ for every Hilbert space $\Hil$ and every $g\colon V(Y)\to\Hil$ with $\sum_y\deg(y)g(y)=0$. So $f^{\mathsf T}Q_Yf$ is nonnegative, by this inequality for $\Hil=\mathbb R$, applied to $g=f-\bar f$, which has degree-weighted mean $0$ and the same differences along the edges as~$f$. So $Q_Y$ is positive semidefinite, and $Q_Y=B^{\mathsf T}B$ for a real matrix~$B$, for instance $B\coloneqq Q_Y^{1/2}$. If $b_1,b_2,\dots$ are the rows of $B$, then $Q_Y=\sum_kb_k^{\mathsf T}b_k$, so $Q_Y[\varphi]=\sum_ku_k^*u_k$ with $u_k\coloneqq\sum_yb_k(y)\varphi(y)$. Hence $Q_Y[\varphi]$ is a sum of squares in $\mathbb R[G_\Phi]$, which is the inequality of the lemma.
\end{proof}

\subsection*{The certificate}
Define the elements
\begin{gather*}
E\coloneqq\sum_{s\in S}|V_s|\,(1-s)^*(1-s),\qquad M\coloneqq\frac1{\vol(V_n)}\sum_{x\in V_n}|\tau_n(x)|\,g_x^{-1},\\
F\coloneqq\sum_{x\in V_n}|\tau_n(x)|\,\bigl(g_x^{-1}-M\bigr)^*\bigl(g_x^{-1}-M\bigr)
\end{gather*}
of $\mathbb R[G]$, and put $\Delta\coloneqq E+F$. For a unitary representation $\rho$ of $G$ and $\xi\in\Hil$, the number $\langle\rho(E)\xi,\xi\rangle=\sum_{s\in S}|V_s|\,\|\rho(s)\xi-\xi\|^2$ is the left side of~\eqref{eq:cayleygap} for $\Sigma=S$ and $w(s)=|V_s|$; so $E$ measures how far the generators $s\in S$ move vectors, with the weights $|V_s|$. By Lemma~\ref{lem:copies}(a), the elements $g_y^{-1}$, for $y\in V_n$, are the images $\iota_{x_0}(y)$ of the vertices of $\Gamma_\Phi$, since $g_{x_0}$ is the identity, and $M$ is their degree-weighted mean, with $\deg(y)=|\tau_n(y)|$ in~$\Gamma_\Phi$; so $F$ measures how far these images are from this mean.

\begin{lemma}[The elements $E$, $F$ and $\Delta$]\label{lem:delta}
\begin{enumerate}[(a)]
\item The elements $E$, $F$ and $\Delta$ are self-adjoint, and $E,F,\Delta\succeq0$.
\item $E=\sum_{a\in T}|V_a|(1-a)$ and $F=\vol(V_n)(1-M^*M)$.
\item For every unitary representation $\rho$ of $G$, the kernel of $\rho(\Delta)$ consists of the $\rho$-invariant vectors.
\end{enumerate}
\end{lemma}

\begin{proof}
(a) By their definitions, $E$ and $F$ are sums of terms $c\,u^*u$ with $c>0$, so they are self-adjoint and $E,F\succeq0$; hence so is~$\Delta$.

(b) For $s\in S$ we have $(1-s)^*(1-s)=2-s-s^{-1}$, so
\[
E=\sum_{s\in S}|V_s|\,(2-s-s^{-1})=\sum_{s\in S}\bigl(|V_s|\,(1-s)+|V_{s^{-1}}|\,(1-s^{-1})\bigr)=\sum_{a\in T}|V_a|\,(1-a),
\]
where the second equality uses $|V_s|=|V_{s^{-1}}|$, and the third uses $T=S\sqcup S^{-1}$. Since $(g_x^{-1})^*g_x^{-1}=1$ for every $x$, and since $\sum_x|\tau_n(x)|g_x^{-1}=\vol(V_n)M$ and $\sum_x|\tau_n(x)|g_x=\vol(V_n)M^*$, expanding the products in $F$ gives
\[
F=\vol(V_n)-\vol(V_n)M^*M-\vol(V_n)M^*M+\vol(V_n)M^*M=\vol(V_n)(1-M^*M).
\]

(c) If $\rho(\Delta)\xi=0$, then
\[
0=\langle\rho(\Delta)\xi,\xi\rangle=\sum_{s\in S}|V_s|\,\|\rho(s)\xi-\xi\|^2+\sum_{x\in V_n}|\tau_n(x)|\,\bigl\|\rho\bigl(g_x^{-1}-M\bigr)\xi\bigr\|^2 ,
\]
so $\rho(s)\xi=\xi$ for every $s\in S$, since every $|V_s|$ is positive; and $\xi$ is invariant, since $S$ generates~$G$. Conversely, if $\xi$ is invariant, then $\rho(1-s)\xi=0$ for every $s\in S$, and $\rho(g_x^{-1}-M)\xi=\xi-\xi=0$ for every $x$, since the coefficients of $M$ add up to~$1$. So $\rho(E)\xi=\rho(F)\xi=0$, since $E$ and $F$ are sums of terms $c\,u^*u$ with $\rho(u)\xi=0$.
\end{proof}

Lemma~\ref{lem:local} gives the two local certificates, by Lemma~\ref{lem:transfer} applied to two finite graphs $Y$, each with a map $\varphi\colon V(Y)\to\mathbb R[G]$. Part~(a) takes $Y=\Gamma_\Phi$ and $\varphi(x)\coloneqq\iota_{x_0}(x)=g_x^{-1}$, the image of $x$ under the immersion based at~$x_0$. Then $\bar\varphi=M$, the left side of Lemma~\ref{lem:transfer} is $E$, and its right side is $\gap(\Gamma_\Phi)F$; so, since $\Gamma_\Phi$ is an expander, the images stay close to their degree-weighted mean, in terms of~$E$. Part~(b) takes for $Y$ the vertex--letter graph $I_n$, which is an expander, with $\varphi(a)\coloneqq a$ for each letter $a$, the neighbor of the identity along the edge with label~$a$, and $\varphi(x)\coloneqq g_xM$ for each vertex~$x$, the degree-weighted mean of the images $\iota_x(y)$ (Figure~\ref{fig:star}(b)). Then the left side of Lemma~\ref{lem:transfer} is $F$, and $\bar\varphi=1-\Delta/(2\vol(V_n))$.

\begin{lemma}[Two local certificates]\label{lem:local}
\begin{enumerate}[(a)]
\item $E\succeq\gap(\Gamma_\Phi)\,F$.
\item $2E+F-\Delta^2/(2\vol(V_n))\succeq0$, and
\[
F\succeq\gap(I_n)\Bigl(2E+F-\frac{\Delta^2}{2\vol(V_n)}\Bigr).
\]
\end{enumerate}
\end{lemma}

\begin{proof}
(a) Apply Lemma~\ref{lem:transfer} to $Y=\Gamma_\Phi$, with all weights $1$, and to $\varphi(x)\coloneqq g_x^{-1}$. The degree of $x$ is $|\tau_n(x)|$, so $\bar\varphi=M$, and the right side of Lemma~\ref{lem:transfer} is $\gap(\Gamma_\Phi)F$. For an edge $e$ of $\Gamma_\Phi$, let $s_e\in S$ be its label read in the direction in which it lies in~$S$, and direct $e$ that way. Then $g_{e^-}=s_e\,g_{e^+}$ by Lemma~\ref{lem:copies}, so $\varphi(e^+)-\varphi(e^-)=g_{e^-}^{-1}(s_e-1)$, and
\[
\bigl(\varphi(e^+)-\varphi(e^-)\bigr)^*\bigl(\varphi(e^+)-\varphi(e^-)\bigr)=(s_e-1)^*g_{e^-}g_{e^-}^{-1}(s_e-1)=(1-s_e)^*(1-s_e).
\]
Since $\Gamma_\Phi$ has exactly $|V_s|$ edges with label $s\in S$, one leaving each vertex of $V_s$, the left side of Lemma~\ref{lem:transfer} is~$E$.

(b) Apply Lemma~\ref{lem:transfer} to $Y=I_n$, with each edge $\{x,a\}$ directed from the letter $a$ to the vertex~$x$, with all weights $1$, and to $\varphi(a)\coloneqq a$ for $a\in T$ and $\varphi(x)\coloneqq g_xM$ for $x\in V_n$. The degrees in $I_n$ are $|V_a|$ at a letter $a$ and $|\tau_n(x)|$ at a vertex~$x$, and by~\eqref{eq:volS} they add up to $2\vol(V_n)$. Since $\sum_x|\tau_n(x)|g_x=\vol(V_n)M^*$,
\begin{align}
2\vol(V_n)\,\bar\varphi&=\sum_{a\in T}|V_a|\,a+\sum_{x\in V_n}|\tau_n(x)|\,g_xM\tag{1}\\
&=\sum_{a\in T}|V_a|\,a+\vol(V_n)\,M^*M\tag{2}\\
&=2\vol(V_n)-\Delta .\tag{3}
\end{align}
Line~(1) is the definition of $\bar\varphi$, line~(2) uses the formula for $\sum_x|\tau_n(x)|g_x$, and line~(3) uses $\Delta=E+F$, Lemma~\ref{lem:delta}(b), and $\sum_a|V_a|+\vol(V_n)=2\vol(V_n)$. So $1-\bar\varphi=\Delta/(2\vol(V_n))$.

\emph{The left side of Lemma~\ref{lem:transfer}.} Let $x\in V_n$ and $a\in\tau_n(x)$. By Lemma~\ref{lem:copies}, $g_x=a\,g_{x\cdot a}$, so $\varphi(x)-\varphi(a)=a\,g_{x\cdot a}\bigl(M-g_{x\cdot a}^{-1}\bigr)$, and
\[
\bigl(\varphi(x)-\varphi(a)\bigr)^*\bigl(\varphi(x)-\varphi(a)\bigr)=\bigl(M-g_{x\cdot a}^{-1}\bigr)^*\bigl(M-g_{x\cdot a}^{-1}\bigr).
\]
The map $(x,a)\mapsto(x\cdot a,\inv a)$ is a bijection from the set of pairs $(x,a)$ with $x\in V_n$ and $a\in\tau_n(x)$ onto itself, since the edge leaving $x$ with label $a$, read backwards, is the edge leaving $x\cdot a$ with label~$\inv a$. Hence the left side of Lemma~\ref{lem:transfer} is
\[
\sum_{x\in V_n}\sum_{a\in\tau_n(x)}\bigl(M-g_{x\cdot a}^{-1}\bigr)^*\bigl(M-g_{x\cdot a}^{-1}\bigr)=\sum_{x\in V_n}|\tau_n(x)|\,\bigl(M-g_x^{-1}\bigr)^*\bigl(M-g_x^{-1}\bigr)=F .
\]

\emph{The right side of Lemma~\ref{lem:transfer}.} Let $v$ run over the vertices of $I_n$. Since $\sum_v\deg(v)\varphi(v)=2\vol(V_n)\bar\varphi$, expanding the products shows that both
\[
\sum_v\deg(v)\bigl(\varphi(v)-\bar\varphi\bigr)^*\bigl(\varphi(v)-\bar\varphi\bigr)\quad\text{and}\quad\sum_v\deg(v)\bigl(\varphi(v)-1\bigr)^*\bigl(\varphi(v)-1\bigr)-2\vol(V_n)\bigl(\bar\varphi-1\bigr)^*\bigl(\bar\varphi-1\bigr)
\]
equal $\sum_v\deg(v)\varphi(v)^*\varphi(v)-2\vol(V_n)\bar\varphi^*\bar\varphi$. For a letter $a$, we have $(\varphi(a)-1)^*(\varphi(a)-1)=2-a-a^{-1}$, and $\sum_{a\in T}|V_a|(2-a-a^{-1})=2E$ by Lemma~\ref{lem:delta}(b), since $|V_{\inv a}|=|V_a|$. For a vertex $x$, we have $\varphi(x)-1=g_x\bigl(M-g_x^{-1}\bigr)$, so $(\varphi(x)-1)^*(\varphi(x)-1)=\bigl(M-g_x^{-1}\bigr)^*\bigl(M-g_x^{-1}\bigr)$; these terms, weighted by $|\tau_n(x)|$, add up to~$F$. Finally, since $\Delta^*=\Delta$ and
\[
\bar\varphi-1=-\frac{\Delta}{2\vol(V_n)},
\]
we have
\[
2\vol(V_n)\bigl(\bar\varphi-1\bigr)^*\bigl(\bar\varphi-1\bigr)=\frac{\Delta^2}{2\vol(V_n)}.
\]
So the right side of Lemma~\ref{lem:transfer} is
\[
\gap(I_n)\Bigl(2E+F-\frac{\Delta^2}{2\vol(V_n)}\Bigr),
\]
and the element in parentheses, being a sum of terms $\deg(v)\,u^*u$, is $\succeq0$.
\end{proof}

For numbers $0<\lambda_I\le1$ and $\lambda_\Gamma>0$, put
\[
\eta\coloneqq\lambda_I(1+2\lambda_\Gamma)-1\qquad\text{and}\qquad\mu_0\coloneqq\frac{2\eta\vol(V_n)}{\lambda_I(1+\lambda_\Gamma)} .
\]
Proposition~\ref{prop:sos} combines the two certificates: when $\gap(I_n)\ge\lambda_I$, $\gap(\Gamma_\Phi)\ge\lambda_\Gamma$ and $\eta>0$, the element $\Delta^2-\mu_0\Delta$ equals a positive combination of two sums of squares built from them ($A$ and $B$ in its proof), and so $\Delta^2-\mu_0\Delta$ is a sum of squares in~$\mathbb R[G]$. By Lemma~\ref{lem:delta}(b),
\[
\Delta=\sum_{a\in T}|V_a|\,(1-a)+\frac1{\vol(V_n)}\sum_{x,y\in V_n}|\tau_n(x)|\,|\tau_n(y)|\,\bigl(1-g_xg_y^{-1}\bigr)
\]
is $2\vol(V_n)\Delta_\beta$, where $\Delta_\beta=1-\sum_g\beta(g)\,g$ is the Laplacian of Section~\ref{sec:expanders} for the probability measure $\beta$ on $G$ that gives mass $|V_a|/(2\vol(V_n))$ to each letter $a$ and mass $|\tau_n(x)|\,|\tau_n(y)|/(2\vol(V_n)^2)$ to each element $g_xg_y^{-1}$, adding the masses of equal elements. By~\eqref{eq:volS}, the masses add up to $\frac12+\frac12=1$; $\beta$ is symmetric, since $|V_{\inv a}|=|V_a|$ and $(g_xg_y^{-1})^{-1}=g_yg_x^{-1}$; and its support contains $T$, so it generates~$G$. So $\Delta^2-\mu_0\Delta\succeq0$ is the condition of Ozawa's criterion (Theorem~\ref{thm:ozawa}) for $\beta$, with $\lambda=\mu_0/(2\vol(V_n))$. We need only the direction from this condition to spectral gaps, which Proposition~\ref{prop:cayley} proves.

\begin{proposition}[A sum-of-squares certificate]\label{prop:sos}
Let $0<\lambda_I\le1$ and $\lambda_\Gamma>0$ be such that $\gap(I_n)\ge\lambda_I$, that $\gap(\Gamma_\Phi)\ge\lambda_\Gamma$, and that $\eta>0$. Then
\[
\Delta^2-\mu_0\Delta\succeq0\qquad\text{and}\qquad E\succeq\frac{\lambda_\Gamma}{1+\lambda_\Gamma}\,\Delta .
\]
\end{proposition}

\begin{proof}
Write $\vol\coloneqq\vol(V_n)$.

\emph{The two certificates.} Put
\[
A\coloneqq E-\lambda_\Gamma F\qquad\text{and}\qquad B\coloneqq F-\lambda_I\Bigl(2E+F-\frac{\Delta^2}{2\vol}\Bigr).
\]
Then $A=\bigl(E-\gap(\Gamma_\Phi)F\bigr)+\bigl(\gap(\Gamma_\Phi)-\lambda_\Gamma\bigr)F\succeq0$, by Lemma~\ref{lem:local}(a), since $F\succeq0$ and $\gap(\Gamma_\Phi)\ge\lambda_\Gamma$. Likewise
\[
B=\Bigl(F-\gap(I_n)\Bigl(2E+F-\frac{\Delta^2}{2\vol}\Bigr)\Bigr)+\bigl(\gap(I_n)-\lambda_I\bigr)\Bigl(2E+F-\frac{\Delta^2}{2\vol}\Bigr)\succeq0,
\]
by both parts of Lemma~\ref{lem:local}(b), since $\gap(I_n)\ge\lambda_I$.

\emph{The identity.} Put $c\coloneqq2\vol(1+\lambda_I)/(\lambda_I(1+\lambda_\Gamma))$, which is positive. Expanding $A$ and $B$, and using $\Delta=E+F$, we get
\begin{equation}\label{eq:combo}
\frac{2\vol}{\lambda_I}\,B+c\,A=\Delta^2+(c-4\vol)\,E+\Bigl(\frac{2\vol}{\lambda_I}-2\vol-c\lambda_\Gamma\Bigr)F .
\end{equation}
Both coefficients on the right are $-\mu_0$. Indeed, since $2\lambda_I(1+\lambda_\Gamma)-(1+\lambda_I)=\eta$,
\[
4\vol-c=\frac{2\vol}{\lambda_I(1+\lambda_\Gamma)}\bigl(2\lambda_I(1+\lambda_\Gamma)-(1+\lambda_I)\bigr)=\frac{2\eta\vol}{\lambda_I(1+\lambda_\Gamma)}=\mu_0 ;
\]
and
\begin{align}
\frac{2\vol}{\lambda_I}-2\vol-c\lambda_\Gamma&=\frac{2\vol}{\lambda_I}-2\vol-4\vol\,\lambda_\Gamma+\mu_0\lambda_\Gamma\tag{1}\\
&=-\frac{2\vol}{\lambda_I}\,\eta+\mu_0\lambda_\Gamma\tag{2}\\
&=-\mu_0(1+\lambda_\Gamma)+\mu_0\lambda_\Gamma=-\mu_0 .\tag{3}
\end{align}
Line~(1) uses $c=4\vol-\mu_0$, line~(2) uses $1-\lambda_I-2\lambda_I\lambda_\Gamma=-\eta$, and line~(3) uses $2\eta\vol/\lambda_I=\mu_0(1+\lambda_\Gamma)$, which is the definition of~$\mu_0$.
So the right side of~\eqref{eq:combo} is $\Delta^2-\mu_0(E+F)=\Delta^2-\mu_0\Delta$. Its left side is $\succeq0$, since $A,B\succeq0$ and $2\vol/\lambda_I$ and $c$ are positive.

\emph{The second assertion.} Since $\Delta=E+F$,
\[
E-\frac{\lambda_\Gamma}{1+\lambda_\Gamma}\,\Delta=\frac{(1+\lambda_\Gamma)E-\lambda_\Gamma E-\lambda_\Gamma F}{1+\lambda_\Gamma}=\frac{A}{1+\lambda_\Gamma}\succeq0 .\qedhere
\]
\end{proof}

\begin{proposition}[The Cayley graph expands in every representation]\label{prop:cayley}
Under the hypotheses of Proposition~\ref{prop:sos}, for every unitary representation $\rho$ of $G$, the Cayley graph of $G$ with respect to $S$ and $w$ has spectral gap at least $2\lambda_\Gamma\eta/(\lambda_I(1+\lambda_\Gamma)^2)$ in~$\rho$.
\end{proposition}

\begin{proof}
Let $\rho$ be a unitary representation of $G$ on~$\Hil$. The operator $\rho(\Delta)$ is bounded and self-adjoint, and it is nonnegative by Lemma~\ref{lem:delta}(a). By Proposition~\ref{prop:sos}, the operator $\rho(\Delta)^2-\mu_0\rho(\Delta)=\rho(\Delta^2-\mu_0\Delta)$ is nonnegative. By the spectral mapping theorem, the spectrum of $\rho(\Delta)$ lies in $\{\mu\ge0:\mu^2\ge\mu_0\mu\}=\{0\}\cup[\mu_0,\infty)$; this is the direction of Theorem~\ref{thm:ozawa} that we use, for $\Delta_\beta=\Delta/(2\vol(V_n))$ and $\lambda=\mu_0/(2\vol(V_n))$. The kernel $K$ of $\rho(\Delta)$ consists of the invariant vectors by Lemma~\ref{lem:delta}(c). Since $\rho(\Delta)$ is self-adjoint, it maps $K^\perp$ into itself, and its restriction $B$ to $K^\perp$ is self-adjoint and injective, with spectrum contained in that of $\rho(\Delta)$, hence in $\{0\}\cup[\mu_0,\infty)$. An isolated point of the spectrum of a self-adjoint operator is an eigenvalue, so $0$ is not in the spectrum of $B$, which therefore lies in $[\mu_0,\infty)$. Hence $\langle\rho(\Delta)\xi,\xi\rangle=\langle B\xi,\xi\rangle\ge\mu_0\|\xi\|^2$ for every $\xi\in K^\perp$, that is, for every $\xi\in\Hil$ orthogonal to the invariant vectors. For such $\xi$,
\begin{align}
\sum_{s\in S}|V_s|\,\|\rho(s)\xi-\xi\|^2=\langle\rho(E)\xi,\xi\rangle&\ge\frac{\lambda_\Gamma}{1+\lambda_\Gamma}\langle\rho(\Delta)\xi,\xi\rangle\tag{1}\\
&\ge\frac{\lambda_\Gamma\,\mu_0}{1+\lambda_\Gamma}\|\xi\|^2\tag{2}\\
&=\frac{2\lambda_\Gamma\eta}{\lambda_I(1+\lambda_\Gamma)^2}\vol(V_n)\,\|\xi\|^2\tag{3}\\
&=2\cdot\frac{2\lambda_\Gamma\eta}{\lambda_I(1+\lambda_\Gamma)^2}\sum_{s\in S}|V_s|\,\|\xi\|^2 .\tag{4}
\end{align}
Line~(1) is the second assertion of Proposition~\ref{prop:sos}, line~(2) the bound $\langle\rho(\Delta)\xi,\xi\rangle\ge\mu_0\|\xi\|^2$, line~(3) the definition of $\mu_0$, and line~(4) uses~\eqref{eq:volS}.
This is~\eqref{eq:cayleygap} with $\lambda=2\lambda_\Gamma\eta/(\lambda_I(1+\lambda_\Gamma)^2)$.
\end{proof}

\section{Proof of Theorem~\ref{thm:main}}\label{sec:proof}

We restate Theorem~\ref{thm:main} and prove it by checking that condition~\hyperref[def:D]{(E)} gives the hypotheses of Proposition~\ref{prop:cayley} with constants that do not depend on~$n$. We first define the function $\psi$ of condition~\hyperref[def:D]{(E)}: for $0\le\lambda<1$, put
\begin{equation}\label{eq:psidef}
\psi(\lambda)\coloneqq\frac{1-\lambda}2-\Bigl(\frac{\lambda^{1/2}}{1-\lambda^{1/2}}\Bigr)^{1/2}.
\end{equation}
It is continuous and decreasing, since $(1-\lambda)/2$ decreases and $\lambda^{1/2}/(1-\lambda^{1/2})$ increases as $\lambda\in[0,1)$ increases. Recall from Definition~\ref{def:D} that the link distribution $\pi$ and the link assignments $\tau_n$ satisfy condition~\hyperref[def:D]{(E)} if
\begin{enumerate}[(i)]
\item $\dmin\ge8$;
\item $\lambda_2(\pi)<1$, where $\lambda_2(\pi)$ is the second largest eigenvalue of the letter walk of~$\pi$;
\item $\psi(\lambda_2(\pi))>\varepsilon(\pmin)$, that is,
\begin{equation}\label{eq:Diii}
\frac{1-\lambda_2(\pi)}2-\Bigl(\frac{\lambda_2(\pi)^{1/2}}{1-\lambda_2(\pi)^{1/2}}\Bigr)^{1/2}>\varepsilon(\pmin),
\end{equation}
where $\varepsilon$ is the function defined in~\eqref{eq:epsdef}.
\end{enumerate}

\begin{mainrestated}
Suppose the link distribution $\pi$ and the link assignments $\tau_n$ satisfy condition~\textup{\hyperref[def:D]{(E)}}, let the configuration $\Phi$ have the distribution $\nu^c_n$, the uniform probability measure on the configurations with $\girth(\Gamma_\Phi)\ge L_n$, and put $w(s)\coloneqq|V_s|$ for $s\in S$. There is a constant $\lambda_0>0$, not depending on~$n$ and defined in \hyperref[par:lambda0]{Section~\ref*{sec:proof}}, such that w.o.p.\ the Cayley graph of $G_\Phi$ with respect to $S$ and $w$ has spectral gap at least $\lambda_0$ in every unitary representation of~$G_\Phi$. Consequently, w.o.p.:
\begin{enumerate}[(1)]
\item $\sqrt{2\lambda_0}$ is a Kazhdan constant of $G_\Phi$ with respect to~$S$;
\item for every normal subgroup $\Lambda$ of finite index in $G_\Phi$, the Cayley graph of $G_\Phi/\Lambda$ with respect to $S$ and $w$ has spectral gap at least~$\lambda_0$.
\end{enumerate}
In particular, w.o.p.\ $G_\Phi$ has property~\textup{(T)}.
\end{mainrestated}

\begin{proof}
We use the three parts of condition~\hyperref[def:D]{(E)} as follows: part~(iii) to choose the constants, part~(ii) to keep the second eigenvalues $\lambda_2(\pi)$ and $\lambda_2(V_n)$ of the letter walks below~$1$, and part~(i) through Proposition~\ref{prop:expansion}.

\emph{Choice of constants.} The function $\varepsilon$ is continuous and decreasing, as shown after~\eqref{eq:epsdef}. So $\varepsilon(p_0)>\varepsilon(\pmin)$ for $p_0<\pmin$, but, by continuity, condition~\hyperref[def:D]{(E)}(iii), that is,~\eqref{eq:Diii}, still lets us choose $0<p_0<\pmin$ such that~\eqref{eq:Diii} holds with $\varepsilon(p_0)$ in place of $\varepsilon(\pmin)$; we use this $p_0$ in Section~\ref{sec:parts}. By condition~\hyperref[def:D]{(E)}(ii), $\lambda_2(\pi)$ lies in $[0,1)$, where the left side $\psi(\lambda_2(\pi))$ of~\eqref{eq:Diii} is continuous and decreasing in $\lambda_2(\pi)$, as shown after~\eqref{eq:psidef}. So increasing $\lambda_2(\pi)$ decreases the left side, but, since the inequality is strict, we may still choose $\lambda_2'\in(\lambda_2(\pi),1)$ so close to $\lambda_2(\pi)$ that $\displaystyle h'\coloneqq\frac{1-\lambda_2'}2-\varepsilon(p_0)$ satisfies
\begin{equation}\label{eq:choice}
h'>\Bigl(\frac{(\lambda_2')^{1/2}}{1-(\lambda_2')^{1/2}}\Bigr)^{1/2} .
\end{equation}
Put $\lambda_I\coloneqq1-(\lambda_2')^{1/2}$ and $\lambda_\Gamma\coloneqq h'^2/2$. Then $0<\lambda_I\le1$, since $0\le\lambda_2'<1$. Since the right side of~\eqref{eq:choice} is nonnegative, \eqref{eq:choice} gives $h'>0$; and squaring~\eqref{eq:choice} gives $h'^2>(\lambda_2')^{1/2}/(1-(\lambda_2')^{1/2})=(1-\lambda_I)/\lambda_I$, that is, $h'^2\lambda_I>1-\lambda_I$, that is,
\[
\eta_0\coloneqq\lambda_I(1+2\lambda_\Gamma)-1>0 .
\]
So $h'>0$ and $\eta_0>0$ come from condition~\hyperref[def:D]{(E)}(iii), through~\eqref{eq:choice}.
\phantomsection\label{par:lambda0}Put
\[
\lambda_0\coloneqq\frac{2\lambda_\Gamma\eta_0}{\lambda_I(1+\lambda_\Gamma)^2},
\]
which is positive and does not depend on~$n$.

\emph{The events.} For large $n$, every $V_a$ is nonempty, by~\ref{cond:P2} and since $p_a>0$; every link has at least $3$ letters by~\ref{cond:P3}; and $\lambda_2(V_n)<\lambda_2'$, since $\lambda_2(V_n)\to\lambda_2(\pi)<\lambda_2'$ by Lemma~\ref{lem:letterwalk}(c), the sets $V_n$ being $\pi$-balanced at scale~$n$. Moreover, the following hold w.o.p.:
\begin{itemize}
\item $\girth(\Gamma_\Phi)\ge L_n\ge3$, since $\nu^c_n$ is carried by such configurations; in particular, $\Gamma_\Phi$ has no loops;
\item by Proposition~\ref{prop:expansion}, applied with $\lambda_2'$, the graph $\Gamma_\Phi$ is connected and $\gap(\Gamma_\Phi)\ge h'^2/2=\lambda_\Gamma$; its hypotheses hold, since $\dmin\ge8$ by condition~\hyperref[def:D]{(E)}(i) and $h'>0$ by~\eqref{eq:choice}.
\end{itemize}

\emph{Conclusion.} On these events, Lemma~\ref{lem:rose}, whose hypothesis $\lambda_2(V_n)<1$ holds since $\lambda_2(V_n)<\lambda_2'<1$ by condition~\hyperref[def:D]{(E)}(ii), gives $\gap(I_n)\ge1-\lambda_2(V_n)^{1/2}>\lambda_I$. So Proposition~\ref{prop:cayley} applies with $\lambda_I$ and $\lambda_\Gamma$, and with $\eta=\eta_0$, which is positive by condition~\hyperref[def:D]{(E)}(iii). It shows, through the direction of Theorem~\ref{thm:ozawa} used in its proof, that the Cayley graph of $G_\Phi$ with respect to $S$ and $w$ has spectral gap at least $\lambda_0$ in every unitary representation of~$G_\Phi$.

(1) Let $\rho$ be a unitary representation of $G_\Phi$ on $\Hil$ without nonzero invariant vectors, and let $\xi\in\Hil$ be nonzero. The $\rho$-invariant vectors form the subspace $\{0\}$, so $\xi$ is orthogonal to them. By the previous paragraph, the Cayley graph of $G_\Phi$ with respect to $S$ and $w$ has spectral gap at least $\lambda_0$ in~$\rho$. By~\eqref{eq:cayleygap}, with $\Sigma=S$ and $w(s)=|V_s|$, this means that every vector orthogonal to the invariant vectors, and in particular~$\xi$, satisfies
\[
\sum_{s\in S}|V_s|\,\|\rho(s)\xi-\xi\|^2\ge2\lambda_0\sum_{s\in S}|V_s|\,\|\xi\|^2 .
\]
Choose $s\in S$ for which $\|\rho(s)\xi-\xi\|$ is largest. Then the left side is at most $\|\rho(s)\xi-\xi\|^2\sum_{s'\in S}|V_{s'}|$, and $\sum_{s'\in S}|V_{s'}|>0$; dividing by it gives $\|\rho(s)\xi-\xi\|^2\ge2\lambda_0\|\xi\|^2$, that is, $\|\rho(s)\xi-\xi\|\ge\sqrt{2\lambda_0}\,\|\xi\|$. As $\rho$ and $\xi$ were arbitrary, $\sqrt{2\lambda_0}$ is a Kazhdan constant of $G_\Phi$ with respect to~$S$ (Definition~\ref{def:kazhdan}).

(2) Recall from Section~\ref{sec:statement} that the Cayley graph of $G_\Phi/\Lambda$ with respect to $S$ and $w$ has vertex set $G_\Phi/\Lambda$ and, for each $u\in G_\Phi/\Lambda$ and $s\in S$, an edge from $u$ to $u\,(s\Lambda)$ of weight $w(s)$, and that $R_\Lambda$ is the unitary representation of $G_\Phi$ on $\ell^2(G_\Phi/\Lambda)$ given by $(R_\Lambda(g)f)(u)=f(u\,(g\Lambda))$. Every vertex of this Cayley graph has degree $2\sum_{s\in S}w(s)$, and the $R_\Lambda$-invariant vectors are the constant functions. So, for $f\in\ell^2(G_\Phi/\Lambda)$, the left side of~\eqref{eq:cayleygap} for $R_\Lambda$, $\Sigma=S$ and $\xi=f$ is $\sum_ew(e)|f(e^+)-f(e^-)|^2$, the sum running over the edges $e$ of this Cayley graph, and the right side is $\lambda\sum_u\deg(u)|f(u)|^2$; hence this Cayley graph has spectral gap at least $\lambda$ if and only if the Cayley graph of $G_\Phi$ has spectral gap at least $\lambda$ in~$R_\Lambda$. Applied with $\lambda=\lambda_0$, this shows that the Cayley graph of $G_\Phi/\Lambda$ with respect to $S$ and $w$ has spectral gap at least~$\lambda_0$.

Finally, $S$ is a finite generating set of $G_\Phi$, so~(1) gives property~(T).
\end{proof}

\section{Several parts}\label{sec:several}

We extend Theorem~\ref{thm:main} to the model of~\cite[Definition~9.10]{LM} with several parts, ordinary or bipartite (Theorem~\ref{thm:several}), and apply the extension to the model of~\cite[Example~9.15]{LM} to prove Corollary~\ref{cor:oddT}. The proof of Theorem~\ref{thm:several} follows Sections~\ref{sec:rose}--\ref{sec:proof}; we state the results that change, and give the changes in their proofs.

\subsection*{The model with several parts}
Let $\pi_1,\dots,\pi_N$ be link distributions that satisfy (H1)--(H3), let $\chi_1,\dots,\chi_N>0$ be rational numbers with $\chi_1+\dots+\chi_N=1$, and put $\bar\pi\coloneqq\sum_i\chi_i\pi_i$. The vertex set $V_n$ is partitioned into parts $V^{(1)},\dots,V^{(N)}$, each of which is either ordinary or bipartite, with halves $V^{(i)+}$ and $V^{(i)-}$. Put $V^{(i)}_a\coloneqq V_a\cap V^{(i)}$, and, for a bipartite part $V^{(i)}$, put $V^\pm_a\coloneqq V_a\cap V^{(i)\pm}$. The \emph{blocks} are the sets $V^{(i)}_a$ for the ordinary parts and $V^\pm_a$ for the bipartite ones; the block $V^{(i)}_s$ is paired with $V^{(i)}_{s^{-1}}$, and $V^\pm_s$ with $V^\mp_{s^{-1}}$~\cite[Example~8.5]{LM}. Put $n_i\coloneqq\chi_in$ if $V^{(i)}$ is ordinary and $n_i\coloneqq\chi_in/2$ if it is bipartite. We fix a bounded perturbation of $(\pi_i,\chi_i)_{1\le i\le N}$ with tolerance~$C$~\cite[Definition~9.10]{LM}; this means that, for all~$n$:
\begin{enumerate}[(P1$'$)]
\item\label{cond:P1p} paired blocks have the same size;
\item\label{cond:P2p} for every link $\tau\subseteq T$ and every $U$ that is an ordinary part $V^{(i)}$ or a half of a bipartite part $V^{(i)}$, the number of $x\in U$ with $\tau_n(x)=\tau$ differs from $n_i\pi_i(\tau)$ by at most~$C$;
\item\label{cond:P3p} $|\tau_n(x)|\ge3$ for all $x\in V_n$.
\end{enumerate}
A configuration now consists of bijections $\phi_s\colon V_s\to V_{s^{-1}}$ that map each block onto the block paired with it. As in Section~\ref{sec:statement}, the graph $\Gamma_\Phi$ has, for each $s\in S$ and $x\in V_s$, an edge from $x$ to $\phi_s(x)$ with label~$s$, which read backwards has label~$s^{-1}$, and $G_\Phi\coloneqq\langle S\mid\ell(\gamma):\gamma\text{ a closed path in }\Gamma_\Phi\rangle$, where $\ell(\gamma)$ is the label of~$\gamma$. An edge at a vertex of $V^{(i)}$ has both endpoints in $V^{(i)}$, and we write $\Gamma^{(i)}_\Phi$ for the subgraph spanned by $V^{(i)}$, which is a union of components of~$\Gamma_\Phi$. Put $b_i\coloneqq1$ if $V^{(i)}$ is ordinary and $b_i\coloneqq2$ if it is bipartite, and let $\pmin\coloneqq\min_{i,a}\chi_ip_a(\pi_i)/b_i$, the least proportion $|Q|/n$ of a block $Q$ in the model. Put $\dmin\coloneqq\min_{n,x}|\tau_n(x)|$ and $\dmax\coloneqq\max_{n,x}|\tau_n(x)|$. With this $\pmin$, let $c$, $L_n$ and $\nu^c_n$ be as in~\cite[Proposition~9.11]{LM}: the $L_n$ are integers with $c\log n-C_0\le L_n\le c\log n$ for a constant $C_0$, and $\nu^c_n$ is the uniform probability measure on the configurations $\Phi$ with $\girth(\Gamma_\Phi)\ge L_n$. An event holds w.o.p.\ if its $\nu^c_n$-probability tends to~$1$ as $n\to\infty$, and $\varepsilon(p)$ is defined by~\eqref{eq:epsdef} with these $\dmin$, $\dmax$ and~$\pmin$. For one ordinary part, this is the model of Section~\ref{sec:statement}.

\begin{definition}[Condition (E) for several parts]\label{def:Dseveral}
The model $\Mod(\bpi,c)$ satisfies \emph{condition~(E)} if
\begin{enumerate}[(i)]
\item $\dmin\ge8$;
\item $\lambda_2(\bar\pi)<1$;
\item $\displaystyle\frac{1-\max_i\lambda_2(\pi_i)}2-\Bigl(\frac{\lambda_2(\bar\pi)^{1/2}}{1-\lambda_2(\bar\pi)^{1/2}}\Bigr)^{1/2}>\varepsilon(\pmin)$.
\end{enumerate}
\end{definition}

For one ordinary part, this is Definition~\ref{def:D}, by~\eqref{eq:psidef}.

\begin{theorem}\label{thm:several}
Suppose that the model $\Mod(\bpi,c)$ satisfies condition~\textup{\hyperref[def:Dseveral]{(E)}} of Definition~\ref{def:Dseveral}, let the configuration $\Phi$ have the distribution $\nu^c_n$, the uniform probability measure on the configurations with $\girth(\Gamma_\Phi)\ge L_n$, and put $w(s)\coloneqq|V_s|$ for $s\in S$. There is a constant $\lambda_0>0$, not depending on~$n$ and defined in \hyperref[par:lambda0several]{the proof below}, such that w.o.p.\ the Cayley graph of $G_\Phi$ with respect to $S$ and $w$ has spectral gap at least $\lambda_0$ in every unitary representation of~$G_\Phi$. Consequently, w.o.p.:
\begin{enumerate}[(1)]
\item $\sqrt{2\lambda_0}$ is a Kazhdan constant of $G_\Phi$ with respect to~$S$;
\item for every normal subgroup $\Lambda$ of finite index in $G_\Phi$, the Cayley graph of $G_\Phi/\Lambda$ with respect to $S$ and $w$ has spectral gap at least~$\lambda_0$.
\end{enumerate}
In particular, w.o.p.\ $G_\Phi$ has property~\textup{(T)}.
\end{theorem}

\subsection*{The parts are expanders}
For $x\in V^{(i)}$ and $a\in\tau_n(x)$, the edge leaving $x$ with label $a$ ends in the \emph{target block} $Q_a(x)$, which is $V^{(i)}_{\inv a}$ if $V^{(i)}$ is ordinary, and $V^\mp_{\inv a}$ if $V^{(i)}$ is bipartite and $x\in V^{(i)\pm}$. For $y\in V^{(i)}$, we have $y\in Q_a(x)$ if and only if $x\in Q_{\inv a}(y)$, and then $|Q_a(x)|=|Q_{\inv a}(y)|$ by~\ref{cond:P1p}, since these two blocks are paired. Every edge at a vertex of $V^{(i)}$ stays in~$V^{(i)}$, so for $U\subseteq V^{(i)}$ every edge of $\partial U$ joins $U$ to $V^{(i)}-U$, and~\eqref{eq:vol} holds.

Fix $0<p_0<\pmin$; by~\cite[(9.1)]{LM}, every block has at least $p_0n$ vertices for large~$n$. \ref{fact:F2} and \ref{fact:F3} of Section~\ref{sec:parts} hold with the same references, which cover several parts, with the block of $V_s$ containing $x$ in place of $V_s$ in~\ref{fact:F3}, and~\ref{fact:F1} holds in the following form: under $\nu_n$, the restrictions of the bijections $\phi_s$ to the blocks are independent and uniformly random~\cite[proof of Proposition~8.6]{LM}; in particular, the edge leaving $x$ with label $a$ ends at a uniformly random vertex of~$Q_a(x)$. Lemma~\ref{lem:small} holds as stated, with the same proof, which uses only~\ref{fact:F3}, the degrees, and $\dmin>4$; the last holds by part~(i) of condition~\hyperref[def:Dseveral]{(E)}.

\begin{lemma}[The mean walk for several parts]\label{lem:meanseveral}
Fix a part $V^{(i)}$ and $\lambda_2'>\lambda_2(\pi_i)$. For all large $n$, every $U\subseteq V^{(i)}$ with $\vol(U)\le\frac12\vol(V^{(i)})$ satisfies
\[
\mathbb E_{\nu_n}2e(U)\le\frac{1+\lambda_2'}2\vol(U).
\]
\end{lemma}

\begin{proof}
Let $\bar P$ be the matrix on $V^{(i)}\times V^{(i)}$ given by $\bar P(x,y)\coloneqq|\tau_n(x)|^{-1}\sum_{a\in\tau_n(x)}\one_{Q_a(x)}(y)/|Q_a(x)|$. As in the proof of Lemma~\ref{lem:mean}, with $V^{(i)}$ in place of $V_n$, the form of~\ref{fact:F1} above gives $\mathbb E_{\nu_n}2e(U)=\langle\bar P\one_U,\one_U\rangle$, and $\bar P$ is self-adjoint, now by the symmetry of target blocks: the terms of $|\tau_n(x)|\bar P(x,y)$ and of $|\tau_n(y)|\bar P(y,x)$ correspond under $a\mapsto\inv a$. The deduction of the lemma from the claim in that proof uses only that $\bar P$ is self-adjoint and that $\bar P\one=\one$, which holds here since $\sum_y\one_{Q_a(x)}(y)/|Q_a(x)|=1$. So the lemma holds if $\lambda_2'\ge1$, and otherwise it suffices to show that for large $n$, $1$ is a simple eigenvalue of $\bar P$ and every other eigenvalue of $\bar P$ is at most~$\lambda_2'$. Define $R$ and $\tilde R$ as in that proof, with $V^{(i)}$ in place of $V_n$, so that $R\tilde R=K_{V^{(i)}}$.

\textbf{Case: $V^{(i)}$ is ordinary.} Then $Q_a(x)=V^{(i)}_{\inv a}$, so $\bar P=\tilde RJR$, and the proof of the claim in Lemma~\ref{lem:mean} applies, with $JK_{V^{(i)}}\to JK_{\pi_i}$ by Lemma~\ref{lem:letterwalk}(c), since the parts $V^{(i)}$ are $\pi_i$-balanced at scale~$n_i$ by~\ref{cond:P2p}.

\textbf{Case: $V^{(i)}$ is bipartite, with halves $V^\pm\coloneqq V^{(i)\pm}$.} Define $R_\pm$ and $\tilde R_\pm$ as $R$ and $\tilde R$, with $V^\pm$ in place of $V^{(i)}$, so that $R_\pm\tilde R_\pm=K_{V^\pm}$. Here $Q_a(x)=V^\mp_{\inv a}$ for $x\in V^\pm$, so with respect to $\mathbb R^{V^{(i)}}=\mathbb R^{V^+}\oplus\mathbb R^{V^-}$,
\[
\bar P=\begin{pmatrix}0&\tilde R_+JR_-\\ \tilde R_-JR_+&0\end{pmatrix}=\begin{pmatrix}\tilde R_+&0\\0&\tilde R_-\end{pmatrix}\begin{pmatrix}0&J\\J&0\end{pmatrix}\begin{pmatrix}R_+&0\\0&R_-\end{pmatrix}.
\]
So the nonzero eigenvalues of $\bar P$ are those of
\[
\begin{pmatrix}0&J\\J&0\end{pmatrix}\begin{pmatrix}K_{V^+}&0\\0&K_{V^-}\end{pmatrix}=\begin{pmatrix}0&JK_{V^-}\\JK_{V^+}&0\end{pmatrix}\ \longrightarrow\ \begin{pmatrix}0&JK_{\pi_i}\\JK_{\pi_i}&0\end{pmatrix},
\]
the convergence holding by Lemma~\ref{lem:letterwalk}(c), since the halves $V^\pm$ are $\pi_i$-balanced at scale~$n_i$ by~\ref{cond:P2p}. The limit is similar to $\operatorname{diag}(JK_{\pi_i},-JK_{\pi_i})$, so by Lemma~\ref{lem:letterwalk}(b) it has the algebraically simple eigenvalues $1$ and $-1$, and its other eigenvalues have modulus at most $\lambda_2(\pi_i)<\lambda_2'$. The matrix $\bar P$ has the eigenvalues $1$ and $-1$, with eigenvectors $\one$ and $\one_{V^+}-\one_{V^-}$. So for large $n$ these are its only eigenvalues of modulus at least $\lambda_2'$, and both are simple; as $-1<\lambda_2'$, the claim follows.
\end{proof}

\begin{lemma}[Large sets in several parts]\label{lem:largeseveral}
W.o.p., for every part $V^{(i)}$, every large set $U\subseteq V^{(i)}$ satisfies
\[
e(U)\le\mathbb E_{\nu_n}e(U)+\tfrac12\varepsilon(p_0)\vol(U).
\]
\end{lemma}

\begin{proof}
For a large set $U\subseteq V^{(i)}$, we have $e(U)=\sum_{(s,Q)}|U_{s,Q}|$, the sum running over $s\in S$ and the blocks $Q$ of $V_s$ in $V^{(i)}$, with $U_{s,Q}\coloneqq\{x\in U\cap Q:\phi_s(x)\in U\}$. By the form of~\ref{fact:F1} above, the $|U_{s,Q}|$ are independent, and $|U_{s,Q}|$ is the number of elements of $U$ in a sample of $|U\cap Q|$ elements of the block paired with $Q$, drawn without replacement. With these variables in place of the $|U_s|$, and since $\sum_{(s,Q)}|U\cap Q|=\sum_{x\in U}|\tau_n(x)\cap S|\le\vol(U)$, lines~(1)--(4) of the proof of Lemma~\ref{lem:large} give the same bound $\exp(-|U|(2+\log\frac1\delta))$ for each~$U$. For $k\ge\delta n$, each of the $N$ parts has at most $\binom nk\le(\eu/\delta)^k$ subsets of size~$k$. So the $\nu_n$-probability that the inequality of the lemma fails for some large $U$ in some part is at most
\[
N\sum_{k\ge\delta n}\Bigl(\frac\eu\delta\Bigr)^k\exp\Bigl(-k\Bigl(2+\log\frac1\delta\Bigr)\Bigr)=N\sum_{k\ge\delta n}\eu^{-k}\le2N\eu^{-\delta n},
\]
and~\ref{fact:F2} gives $\nu^c_n$-probability at most $2N\eu^{-\delta n+o(n)}$, which tends to~$0$.
\end{proof}

For $\lambda_2'>\max_i\lambda_2(\pi_i)$ put $\displaystyle h'\coloneqq\frac{1-\lambda_2'}2-\varepsilon(p_0)$, as in Section~\ref{sec:parts}.

\begin{proposition}[The parts are expanders]\label{prop:expansionseveral}
Assume that $\dmin\ge8$, which is part~(i) of condition~\hyperref[def:Dseveral]{(E)}, let $\lambda_2'>\max_i\lambda_2(\pi_i)$, and suppose that $h'$ is positive. Then w.o.p., for every part $V^{(i)}$, every nonempty $U\subseteq V^{(i)}$ with $\vol(U)\le\frac12\vol(V^{(i)})$ satisfies $|\partial U|\ge h'\vol(U)$. In particular, w.o.p.\ every $\Gamma^{(i)}_\Phi$ is connected and $\gap(\Gamma^{(i)}_\Phi)\ge h'^2/2$.
\end{proposition}

\begin{proof}
The proof of Proposition~\ref{prop:expansion} applies to each part $V^{(i)}$, with $V^{(i)}$ in place of $V_n$, with Lemmas~\ref{lem:meanseveral} and~\ref{lem:largeseveral} in place of Lemmas~\ref{lem:mean} and~\ref{lem:large}, and with~\eqref{eq:vol} for $U\subseteq V^{(i)}$.
\end{proof}

\subsection*{Several components}
W.o.p.\ the components of $\Gamma_\Phi$ are now the graphs $\Gamma^{(i)}_\Phi$, so Section~\ref{sec:cayley} is needed for a graph $\Gamma_\Phi$ that is not connected.

Let $\Phi$ be a configuration such that $\Gamma_\Phi$ has no loops and every $\tau_n(x)$ and every $V_a$ is nonempty, but $\Gamma_\Phi$ need not be connected. Put $G\coloneqq G_\Phi$ and $w(s)\coloneqq|V_s|$ for $s\in S$, let $\Gamma_1,\Gamma_2,\dots$ be the components of $\Gamma_\Phi$, and fix a vertex $x_j$ of each~$\Gamma_j$. For a vertex $x$ of $\Gamma_j$, let $g_x\in G$ be represented by the label of a path in $\Gamma_j$ from $x$ to~$x_j$; Lemma~\ref{lem:copies} and its proof hold with $\Gamma_j$ in place of $\Gamma_\Phi$ and $x_j$ in place of $x_0$, for $x$ and $y$ in~$\Gamma_j$. Let $\vol(\Gamma_j)\coloneqq\sum_x|\tau_n(x)|$ and $M_j\coloneqq\vol(\Gamma_j)^{-1}\sum_x|\tau_n(x)|g_x^{-1}$, the sums running over the vertices $x$ of $\Gamma_j$, and redefine
\[
F\coloneqq\sum_j\sum_x|\tau_n(x)|\,\bigl(g_x^{-1}-M_j\bigr)^*\bigl(g_x^{-1}-M_j\bigr),
\]
the inner sum running over the vertices $x$ of~$\Gamma_j$, with $E\coloneqq\sum_{s\in S}|V_s|(1-s)^*(1-s)$ and $\Delta\coloneqq E+F$ as in Section~\ref{sec:cayley}.

\begin{proposition}[Several components]\label{prop:components}
Let $0<\lambda_I\le1$ and $\lambda_\Gamma>0$ be such that $\gap(I_n)\ge\lambda_I$, that $\gap(\Gamma_j)\ge\lambda_\Gamma$ for every component $\Gamma_j$ of~$\Gamma_\Phi$, and that $\eta\coloneqq\lambda_I(1+2\lambda_\Gamma)-1>0$, and put $\mu_0\coloneqq2\eta\vol(V_n)/(\lambda_I(1+\lambda_\Gamma))$. Then
\[
\Delta^2-\mu_0\Delta\succeq0\qquad\text{and}\qquad E\succeq\frac{\lambda_\Gamma}{1+\lambda_\Gamma}\,\Delta,
\]
and, for every unitary representation $\rho$ of $G$, the Cayley graph of $G$ with respect to $S$ and $w$ has spectral gap at least $2\lambda_\Gamma\eta/(\lambda_I(1+\lambda_\Gamma)^2)$ in~$\rho$.
\end{proposition}

\begin{proof}
For a connected graph $\Gamma_\Phi$, these are Propositions~\ref{prop:sos} and~\ref{prop:cayley}. In general, the proofs of Section~\ref{sec:cayley} apply with the following changes.
\begin{itemize}
\item Lemma~\ref{lem:delta}: in~(b), $F=\sum_j\vol(\Gamma_j)(1-M_j^*M_j)$, by the computation for each component, with total weight $\vol(\Gamma_j)$; in~(c), $\rho(g_x^{-1}-M_j)\xi=0$ for invariant~$\xi$.
\item Lemma~\ref{lem:local}(a) becomes $E\succeq\lambda_\Gamma F$. Its proof, applied to $\Gamma_j$, shows that the sum of the elements $(1-s_e)^*(1-s_e)$ over the edges $e$ of $\Gamma_j$ is $\succeq\gap(\Gamma_j)$ times the sum of the terms of $F$ for $\Gamma_j$, and hence $\succeq\lambda_\Gamma$ times it, since these terms are sums of squares and $\gap(\Gamma_j)\ge\lambda_\Gamma$. Adding over $j$ gives $E\succeq\lambda_\Gamma F$, since the edges with label $s\in S$ of the components are the $|V_s|$ edges of $\Gamma_\Phi$ with that label.
\item Lemma~\ref{lem:local}(b): put $\varphi(x)\coloneqq g_xM_j$ for $x$ in $\Gamma_j$. In line~(2) of its proof, $\vol(V_n)M^*M$ becomes $\sum_j\vol(\Gamma_j)M_j^*M_j$, and line~(3) holds as before, by the new form of Lemma~\ref{lem:delta}(b) and since $\sum_j\vol(\Gamma_j)=\vol(V_n)$. The vertex $x\cdot a$ lies in the component of $x$, so the bijection $(x,a)\mapsto(x\cdot a,\inv a)$ preserves the pairs with $x$ in $\Gamma_j$, and the left side of Lemma~\ref{lem:transfer} is computed for each component as before; it is again~$F$. The right side is computed as before, with $\varphi(x)-1=g_x(M_j-g_x^{-1})$ for $x$ in~$\Gamma_j$.
\end{itemize}
In the proof of Proposition~\ref{prop:sos}, $A\succeq0$ is now the new form of Lemma~\ref{lem:local}(a), and the rest of the proofs of Propositions~\ref{prop:sos} and~\ref{prop:cayley} applies verbatim.
\end{proof}

\begin{proof}[Proof of Theorem~\ref{thm:several}]
\emph{Choice of constants.} Since $\varepsilon$ is continuous (and decreasing, as shown after~\eqref{eq:epsdef}), part~(iii) of condition~\hyperref[def:Dseveral]{(E)} lets us choose $0<p_0<\pmin$ such that its inequality holds with $\varepsilon(p_0)$ in place of $\varepsilon(\pmin)$; we use this $p_0$ in Lemmas~\ref{lem:small} and~\ref{lem:largeseveral} and in Proposition~\ref{prop:expansionseveral}. The inequality is strict, and its left side is continuous and decreasing in $\max_i\lambda_2(\pi_i)$ and in $\lambda_2(\bar\pi)\in[0,1)$, as in the proof of Theorem~\ref{thm:main}, by part~(ii), since $\lambda\mapsto(\lambda^{1/2}/(1-\lambda^{1/2}))^{1/2}$ is continuous on $[0,1)$; so choose $\lambda_2'>\max_i\lambda_2(\pi_i)$ and $\lambda_2''\in(\lambda_2(\bar\pi),1)$ so close to these numbers that $\displaystyle h'\coloneqq\frac{1-\lambda_2'}2-\varepsilon(p_0)$ satisfies $\displaystyle h'>\Bigl(\frac{(\lambda_2'')^{1/2}}{1-(\lambda_2'')^{1/2}}\Bigr)^{1/2}$. Put $\lambda_I\coloneqq1-(\lambda_2'')^{1/2}$ and $\lambda_\Gamma\coloneqq h'^2/2$. Then $0<\lambda_I\le1$ and $h'>0$, and squaring the last inequality gives $h'^2>(1-\lambda_I)/\lambda_I$, that is, $h'^2\lambda_I>1-\lambda_I$, that is,
\[
\eta_0\coloneqq\lambda_I(1+2\lambda_\Gamma)-1>0;
\]
as for one part, these come from part~(iii) of condition~\hyperref[def:Dseveral]{(E)}. \phantomsection\label{par:lambda0several}Put
\[
\lambda_0\coloneqq\frac{2\lambda_\Gamma\eta_0}{\lambda_I(1+\lambda_\Gamma)^2},
\]
which is positive and does not depend on~$n$.

\emph{The events.} By~\ref{cond:P2p}, summed over the parts and their halves, for every $\tau\subseteq T$ the number of $x\in V_n$ with $\tau_n(x)=\tau$ differs from $n\bar\pi(\tau)$ by at most $2NC$; that is, the sets $V_n$ are $\bar\pi$-balanced at scale~$n$. So, for large $n$, every $V_a$ is nonempty, since $p_a(\bar\pi)>0$ by~(H1); and $\lambda_2(V_n)\to\lambda_2(\bar\pi)$ by Lemma~\ref{lem:letterwalk}(c), so that $\lambda_2(V_n)<\lambda_2''$. Every link has at least $3$ letters by~\ref{cond:P3p}. W.o.p., $\Gamma_\Phi$ has no loops, since $\girth(\Gamma_\Phi)\ge L_n\ge3$; and, by Proposition~\ref{prop:expansionseveral} applied with $\lambda_2'$, whose hypotheses hold since $\dmin\ge8$ by part~(i) of condition~\hyperref[def:Dseveral]{(E)} and $h'>0$, the components of $\Gamma_\Phi$ are the graphs $\Gamma^{(i)}_\Phi$, with $\gap(\Gamma^{(i)}_\Phi)\ge\lambda_\Gamma$.

\emph{Conclusion.} On these events, Lemma~\ref{lem:rose}, whose hypothesis $\lambda_2(V_n)<1$ holds since $\lambda_2(V_n)<\lambda_2''<1$ by part~(ii) of condition~\hyperref[def:Dseveral]{(E)}, gives $\gap(I_n)\ge1-\lambda_2(V_n)^{1/2}>\lambda_I$. So Proposition~\ref{prop:components} applies with $\lambda_I$ and $\lambda_\Gamma$, and with $\eta=\eta_0$, which is positive by part~(iii) of condition~\hyperref[def:Dseveral]{(E)}. It shows that the Cayley graph of $G_\Phi$ with respect to $S$ and $w$ has spectral gap at least $\lambda_0$ in every unitary representation of~$G_\Phi$. Applied to representations without nonzero invariant vectors, this gives~(1), as in the proof of Theorem~\ref{thm:main}; applied to the representations $R_\Lambda$, it gives~(2); and~(1) gives property~(T).
\end{proof}

\subsection*{Non-sofic hyperbolic groups with property (T) in odd characteristic}
We prove Corollary~\ref{cor:oddT} by checking condition~\hyperref[def:Dseveral]{(E)} for the model of~\cite[Example~9.15]{LM}. Let $p$ be an odd prime and $q=p^e\ge100p^4$. Recall from~\cite[Example~9.15]{LM} the link distribution $\pi_{\mathrm{DF}_{\mathrm{odd}}}$. The alphabet $T$ consists of the $q^2+q+1$ points of the projective plane over $\mathbb F_q$ and a set $E$ of $p$ extra letters. A line $\ell_\infty$, distinct points $o_1,o_2\in\ell_\infty$, and weights $\omega_P\in\{\omega_{\min},\omega_{\max},1\}$ for $P\in\ell_\infty$ are fixed, where
\[
\omega_{\min}\coloneqq\frac{p+3}{2p+4}\qquad\text{and}\qquad\omega_{\max}\coloneqq\frac{p+3}{p+2}=2\omega_{\min},
\]
with $\omega_{o_1}=\omega_{o_2}=\omega_{\min}$ and $\sum_{P\in\ell_\infty}\omega_P=q$. The distribution $\pi_{\mathrm{DF}_{\mathrm{odd}}}$ gives each line $\ell\ne\ell_\infty$ the probability $\omega_{P_\ell}/q^2$, where $P_\ell\coloneqq\ell\cap\ell_\infty$, the link being $\ell\cup E$ if $\ell$ passes through $o_1$ or $o_2$, and $\ell$ otherwise. So a point of $\ell_\infty$ lies in a proportion $p_P=\omega_P/q$ of the links, and any other point in a proportion $1/q$. An extra letter lies in the links of the $q$ lines $\ell\ne\ell_\infty$ through $o_1$ and of the $q$ such lines through $o_2$; these links have total probability
\[
p_E\coloneqq\frac{\omega_{o_1}+\omega_{o_2}}q=\frac{\omega_{\max}}q,
\]
which is the proportion of links that contain any given extra letter. Note that $\frac12<\omega_{\min}\le\omega_P\le\omega_{\max}\le\frac65$, since $p\ge3$.

\begin{lemma}[The letter walk of $\pi_{\mathrm{DF}_{\mathrm{odd}}}$]\label{lem:kappaodd}
For an odd prime $p$ and $q=p^e\ge100p^4$,
\[
\lambda_2(\pi_{\mathrm{DF}_{\mathrm{odd}}})\le\frac{2p+8}{q+1}.
\]
\end{lemma}

\begin{proof}
Write $\pi\coloneqq\pi_{\mathrm{DF}_{\mathrm{odd}}}$, let $X$ be the set of points of the plane, and recall the inner product $\langle f,g\rangle_\pi=\sum_ap_af(a)g(a)$ on $\mathbb R^T$ of Section~\ref{sec:rose}. By Lemma~\ref{lem:letterwalk}(a), $K_\pi$ is self-adjoint for $\langle\cdot,\cdot\rangle_\pi$ and $K_\pi\one=\one$; so $\lambda_2(\pi)$ is the largest value of $\langle K_\pi f,f\rangle_\pi$ over the $f\in\mathbb R^T$ with $\langle f,\one\rangle_\pi=0$ and $\langle f,f\rangle_\pi=1$. Fix such an $f$. By the computation in the proof of Lemma~\ref{lem:letterwalk}(a), with $\sum_\tau\pi(\tau)$ in place of $\sum_{x\in W}$,
\[
\langle K_\pi f,f\rangle_\pi=\sum_{\tau\subseteq T}\frac{\pi(\tau)}{|\tau|}\Bigl(\sum_{a\in\tau}f(a)\Bigr)^2 .
\]
For a line $\ell$ put $S_\ell\coloneqq\sum_{x\in\ell}f(x)$, and put $F_E\coloneqq\sum_{e\in E}f(e)$; write $\pi(\ell)$ for the probability of the link of a line $\ell\ne\ell_\infty$.

\emph{Step 1: the extra letters.} Every link has at least $q+1$ letters, and $(u+v)^2\le2u^2+2v^2$; the links that contain $E$ have total probability $p_E$; and $F_E^2\le p\sum_{e\in E}f(e)^2$ by the Cauchy--Schwarz inequality, so that
\begin{equation}\label{eq:FE}
p_EF_E^2\le p\sum_{e\in E}p_Ef(e)^2\le p .
\end{equation}
Hence
\begin{equation}\label{eq:step1}
\langle K_\pi f,f\rangle_\pi\le\frac2{q+1}\Bigl(\sum_{\ell\ne\ell_\infty}\pi(\ell)S_\ell^2+p_EF_E^2\Bigr)\le\frac2{q+1}\sum_{\ell\ne\ell_\infty}\pi(\ell)S_\ell^2+\frac{2p}{q+1}.
\end{equation}

\emph{Step 2: incidences.} Two distinct points lie on exactly one line, and every point lies on $q+1$ lines. So, summing over all lines $\ell$, including $\ell_\infty$,
\[
\sum_\ell S_\ell^2=\sum_{x,y\in X}f(x)f(y)\,\bigl|\{\ell:x,y\in\ell\}\bigr|=q\sum_{x\in X}f(x)^2+\Bigl(\sum_{x\in X}f(x)\Bigr)^2 .
\]
Since $\pi(\ell)\le\omega_{\max}/q^2$ for every line $\ell\ne\ell_\infty$, this gives
\begin{equation}\label{eq:step2}
\sum_{\ell\ne\ell_\infty}\pi(\ell)S_\ell^2\le\frac{\omega_{\max}}q\sum_{x\in X}f(x)^2+\frac{\omega_{\max}}{q^2}\Bigl(\sum_{x\in X}f(x)\Bigr)^2 .
\end{equation}
Every point $x$ has $p_x\ge\omega_{\min}/q$, so the first term on the right is at most $(\omega_{\max}/\omega_{\min})\sum_xp_xf(x)^2\le2$.

\emph{Step 3: the sum over the points.} The constraint $\langle f,\one\rangle_\pi=0$ reads
\[
\frac1q\sum_{x\in X-\ell_\infty}f(x)+\sum_{P\in\ell_\infty}\frac{\omega_P}qf(P)+p_EF_E=0,
\]
so $\sum_{x\in X}f(x)=\sum_{P\in\ell_\infty}(1-\omega_P)f(P)-qp_EF_E$, and
\[
\Bigl(\sum_{x\in X}f(x)\Bigr)^2\le2\Bigl(\sum_{P\in\ell_\infty}(1-\omega_P)f(P)\Bigr)^2+2q^2p_E^2F_E^2 .
\]
For the first term, $|1-\omega_P|\le\frac12$ and $\omega_P>\frac12$, so $(1-\omega_P)^2/\omega_P<\frac12$; the Cauchy--Schwarz inequality, with weights $p_P=\omega_P/q$, and $|\ell_\infty|=q+1$ give
\[
\Bigl(\sum_{P\in\ell_\infty}(1-\omega_P)f(P)\Bigr)^2\le\sum_{P\in\ell_\infty}\frac{q(1-\omega_P)^2}{\omega_P}\cdot\sum_{P\in\ell_\infty}\frac{\omega_P}qf(P)^2\le\frac{q(q+1)}2 .
\]
For the second term, \eqref{eq:FE} and $qp_E=\omega_{\max}$ give $q^2p_E^2F_E^2\le q^2p_E\,p=pq\,\omega_{\max}$. Hence
\begin{align*}
\frac{\omega_{\max}}{q^2}\Bigl(\sum_{x\in X}f(x)\Bigr)^2&\le\frac{\omega_{\max}}{q^2}\bigl(q(q+1)+2pq\,\omega_{\max}\bigr)=\omega_{\max}\Bigl(1+\frac1q\Bigr)+\frac{2p\,\omega_{\max}^2}q\\
&\le\frac65\cdot\frac{8101}{8100}+\frac{72}{25}\cdot\frac{p}{100p^4}<2,
\end{align*}
using $\omega_{\max}\le\frac65$ and $q\ge100p^4\ge8100$.

\emph{Conclusion.} By Steps 2 and 3, the right side of~\eqref{eq:step2} is at most $2+2=4$, and~\eqref{eq:step1} gives
\[
\langle K_\pi f,f\rangle_\pi\le\frac{2\cdot4}{q+1}+\frac{2p}{q+1}=\frac{2p+8}{q+1}.\qedhere
\]
\end{proof}

Let $\Mod(\bpi,c)$, with $\bpi=(\pi_i,\chi_i)_{1\le i\le2}$, be the model of~\cite[Example~9.15]{LM}, which we call the \emph{odd direct-finiteness model}. Its part $A=V^{(1)}$ is bipartite and its part $B=V^{(2)}$ is ordinary, $\pi_1=\pi_2=\pi_{\mathrm{DF}_{\mathrm{odd}}}$, $\chi_1=\frac23$ and $\chi_2=\frac13$, and the links have between $q$ and $q+p+1$ letters, the root $x_A$ having $q$ letters~\cite[Example~9.15]{LM}.

\begin{lemma}[Condition (E) for the odd direct-finiteness model]\label{lem:DFoddE}
For every odd prime $p$, the odd direct-finiteness model $\Mod(\bpi,c)$ satisfies condition~\hyperref[def:Dseveral]{(E)} of Definition~\ref{def:Dseveral}.
\end{lemma}

\begin{proof}
By the description of the model before the lemma, $\dmin=q$ and $\dmax=q+p+1\le2q$, and $\bar\pi=\chi_1\pi_1+\chi_2\pi_2=\pi_{\mathrm{DF}_{\mathrm{odd}}}$. Put $\lambda\coloneqq\lambda_2(\pi_{\mathrm{DF}_{\mathrm{odd}}})$, which is both $\lambda_2(\bar\pi)$ and $\max_i\lambda_2(\pi_i)$. Note that $q\ge100p^4\ge8100$.

\emph{Part~(i).} $\dmin=q\ge8$.

\emph{Part~(ii).} Since $(2p+8)/p^4$ decreases in $p$ and $p\ge3$, Lemma~\ref{lem:kappaodd} gives
\[
\lambda\le\frac{2p+8}{q+1}<\frac{2p+8}{100p^4}\le\frac{14}{8100}<\frac1{576}<1 .
\]

\emph{Part~(iii).} By Section~\ref{sec:several}, $\pmin=\min_{i,a}\chi_ip_a(\pi_i)/b_i$, with $b_1=2$ and $b_2=1$; so $\chi_i/b_i=\frac13$ for both parts, and the least proportion of a letter is $\omega_{\min}/q$, attained for instance at~$o_1$. Hence
\[
\pmin=\frac{\omega_{\min}}{3q}>\frac1{6q} .
\]
Both entries of the maximum in~\eqref{eq:epsdef} decrease as $p$ increases, so we may bound them with $p=1/(6q)$. The first entry is at most $\log(2\cdot2q\cdot6q)=\log(24q^2)$. For the second, put $A'\coloneqq8\eu\cdot2q\cdot6q/q=96\eu q$; then
\[
\frac{8+\dmin\log\frac{8\eu\,\dmax}{\dmin p}}{\dmin-4}\le\frac{8+q\log A'}{q-4}=\log A'+\frac{8+4\log A'}{q-4}\le\log A'+1<\log(24q^2).
\]
Here the second inequality uses $4\log A'\le8\log q$, which holds since $96\eu<q$, and $8+8\log q\le q-4$, which holds for $q\ge8100$; the last uses $\eu A'=96\eu^2q<24q^2$. Hence, since $t\mapsto(4\log t+11)/t$ decreases for $t\ge1$,
\[
\varepsilon(\pmin)^2<\frac2q\bigl(2+\log(24q^2)\bigr)=\frac{4\log q+4+2\log24}q<\frac{4\log q+11}q\le\frac{4\log8100+11}{8100}<0.006,
\]
so $\varepsilon(\pmin)<0.08$. On the other side, by part~(ii), $\lambda^{1/2}<\frac1{24}$, so $\lambda^{1/2}/(1-\lambda^{1/2})<\frac1{23}$, and
\[
\frac{1-\lambda}2-\Bigl(\frac{\lambda^{1/2}}{1-\lambda^{1/2}}\Bigr)^{1/2}>\frac{1-\frac1{576}}2-\Bigl(\frac1{23}\Bigr)^{1/2}>0.49-0.21=0.28>0.08>\varepsilon(\pmin).
\]
This is part~(iii), since $\lambda=\max_i\lambda_2(\pi_i)=\lambda_2(\bar\pi)$.
\end{proof}

\begin{oddrestated}
For every odd prime $p$, there exist $\bpi=(\pi_i,\chi_i)_{1\le i\le2}$ and $c>0$ such that, for a suitable bounded perturbation, w.o.p.\ the random group $G_\Phi$ of $\Mod(\bpi,c)$ has the following properties: the group algebra of $G_\Phi$ over every field of characteristic $p$ is not directly finite, $G_\Phi$ has property~\textup{(T)}, with a Kazhdan constant with respect to $S$ that does not depend on~$n$, $G_\Phi$ is torsion-free and non-elementary hyperbolic but neither sofic nor residually finite, and $X_\Phi$ is a finite two-dimensional $K(G_\Phi,1)$.
\end{oddrestated}

\begin{proof}
Take the odd direct-finiteness model $\Mod(\bpi,c)$, described before Lemma~\ref{lem:DFoddE}. By~\cite[Example~9.15]{LM}, it is a bounded perturbation as in Section~\ref{sec:several}, with the bipartite part $A$ and the ordinary part $B$, with $\pi_1=\pi_2=\pi_{\mathrm{DF}_{\mathrm{odd}}}$, and with thresholds $L_n$ satisfying $c\log n-C_0\le L_n\le c\log n$ for some $c<c_*$ and a constant~$C_0$. By~\cite[Corollary~9.13]{LM}, w.o.p.\ $G_\Phi$ is torsion-free and non-elementary hyperbolic, $X_\Phi$ is a finite two-dimensional $K(G_\Phi,1)$, the group algebra of $G_\Phi$ over every field of characteristic $p$ is not directly finite, and $G_\Phi$ is neither sofic nor residually finite. By Lemma~\ref{lem:DFoddE}, the model satisfies condition~\hyperref[def:Dseveral]{(E)} of Definition~\ref{def:Dseveral}, so Theorem~\ref{thm:several} gives a constant $\lambda_0>0$, not depending on~$n$, such that w.o.p.\ the Cayley graph of $G_\Phi$ with respect to $S$ and $w$ has spectral gap at least $\lambda_0$ in every unitary representation of $G_\Phi$, $\sqrt{2\lambda_0}$ is a Kazhdan constant of $G_\Phi$ with respect to $S$, and $G_\Phi$ has property~(T). The intersection of these events has probability tending to~$1$.
\end{proof}

\section{Property (FA) and Menger curve boundaries}\label{sec:menger}

We prove Theorem~\ref{thm:menger} and Corollary~\ref{thm:everyprime}. Recall that a group has property~(FA) if every action of it on a simplicial tree without inversions has a fixed vertex. Condition~(E) gives property~(FA) through property~(T). The argument under condition~\hyperref[par:F]{(F)} is an application of the theorem of Dahmani, Guirardel and Przytycki stated as Proposition~\ref{prop:DGP} below: we show by Chebyshev's inequality that w.o.p.\ every $\frac13$-large basic automaton accepts the label of some cycle of $\Gamma_\Phi$, and such a label is a relator of $G_\Phi$. This gives Proposition~\ref{prop:genericFA}, generic property~(FA), and Proposition~\ref{prop:FA-Menger} then turns property~(FA) into a Menger curve boundary. We work in the model with several parts of Section~\ref{sec:several}, which is the model of Section~\ref{sec:statement} when there is one ordinary part, and we use Facts~\hyperref[fact:F1]{1}--\hyperref[fact:F3]{3} of Sections~\ref{sec:parts} and~\ref{sec:several}.

\phantomsection\label{par:F}We recall condition~(F) of Definition~\ref{def:W}. For a link distribution $\pi$ that satisfies~(H1) and letters $a,b\in T$ with $b\ne\inv a$, the turn probability is $w_\pi(a,b)=\pi(b\in\tau\mid\inv a\in\tau)$, and the turn matrix is $W_\pi=(w_\pi(a,b))_{a,b\in T}$, with $w_\pi(a,\inv a)=0$. Condition~(F) asks that, for some real number $0<w_0\le1$ and some integer $z\ge0$, every row and every column of $W_\pi$ have at most $z$ entries $w_\pi(a,b)<w_0$ with $b\ne\inv a$, and that
\begin{equation}\label{eq:Fcond}
\lceil|T|/3\rceil>\max\Bigl\{2(z+1),\ z+1+\frac1{w_0}\Bigr\}.
\end{equation}

\subsection*{The theorem of Dahmani, Guirardel and Przytycki}

\begin{definition}[Basic automata {\cite[Definition~2.1]{DGP11}}]\label{def:automaton}
A \emph{basic automaton} $\mathcal A$ consists of a nonempty set $I\subseteq T$ and a set $A_a\subseteq T$ for each $a\in T$. It \emph{accepts} the words $a_1\cdots a_k$ over $T$ with $a_1\in I$ and $a_{j+1}\in A_{a_j}$ for $1\le j<k$. It is \emph{$\frac13$-large} if $|A_a|\ge\frac13|T|$ for every $a\in T$.
\end{definition}

In~\cite{DGP11} this is $\lambda$-largeness with $\lambda=\frac13$. Since $|A_a|$ is an integer, $\frac13$-largeness means $|A_a|\ge\lceil|T|/3\rceil$. Acceptance imposes no condition on the transition from $a_k$ back to~$a_1$.

\begin{proposition}[{\cite[Proposition~2.6]{DGP11}}]\label{prop:DGP}
Let $R$ be a set of words over $T$. If every $\frac13$-large basic automaton accepts some word of $R$, then the group $\langle S\mid R\rangle$ has property~\textup{(FA)}.
\end{proposition}

Condition~\hyperref[par:F]{(F)} is matched to the largeness $\frac13$ in Proposition~\ref{prop:DGP}. The relators we use are labels of cycles of $\Gamma_\Phi$, and a cyclically reduced word $a_1\cdots a_k$ is the label of roughly $\frac1{2k}\prod_jw(a_j,a_{j+1})$ cycles of $\Gamma_\Phi$ in expectation, with $a_{k+1}\coloneqq a_1$ (see the proof of Lemma~\ref{lem:mean-accepted}); so a word with a turn $(a,b)$ of small turn probability $w(a,b)$ is unlikely to be a relator. A $\frac13$-large basic automaton allows at least $\lceil|T|/3\rceil$ letters after each letter $a$. By condition~\hyperref[par:F]{(F)}, at most $z$ of them give a turn with $w(a,b)<w_0$, and one more is $\inv a$, which cannot follow $a$ in a cycle label; so at least $\lceil|T|/3\rceil-1-z$ of them give turns with $w(a,b)\ge w_0$. The last letter $a_k$ must satisfy two more constraints, since the label of a cycle is a cyclic word. First, the closing turn from $a_k$ to $a_1$ must also be feasible, that is, $w(a_k,a_1)\ge w_0$; by the bound on the column of $a_1$ in condition~\hyperref[par:F]{(F)}, this excludes at most $z$ letters, on top of the at most $z$ letters already excluded by $w(a_{k-1},a_k)\ge w_0$ and the letter $\inv a_{k-1}$. Second, $a_k\ne\inv a_1$, so that the word is cyclically reduced. So at least $\lceil|T|/3\rceil-2-2z$ of the letters allowed after $a_{k-1}$ are available for~$a_k$. The two inequalities in condition~\hyperref[par:F]{(F)} say that $\lceil|T|/3\rceil-2-2z>0$, so that the closing turn can always be made, and that $(\lceil|T|/3\rceil-1-z)w_0>1$, so that at each step the factor $\lceil|T|/3\rceil-1-z$ gained in the number of feasible continuations outweighs the factor $w_0$ lost in probability. Then the expected number of cycles of length $k$ whose labels the automaton accepts is at least a positive constant times $\bigl((\lceil|T|/3\rceil-1-z)w_0\bigr)^k/k$ (Lemmas~\ref{lem:words} and~\ref{lem:mean-accepted}). We take $k$ to be the girth threshold $L_n$, or $L_n+1$ in a bipartite part; so $k\ge c\log n-C_0$ tends to infinity with~$n$, and so does this expected number. Chebyshev's inequality then shows that, in particular, w.o.p.\ every $\frac13$-large basic automaton accepts the label of some cycle of $\Gamma_\Phi$ of length~$k$, which is a relator of $G_\Phi$ (Proposition~\ref{prop:genericFA}).

\subsection*{Prescription probabilities}
\begin{figure}[H]
\centering
\begin{tikzpicture}[font=\small]
\begin{scope}
  \draw[rounded corners=8pt,gray] (-2.8,-1.7) rectangle (2.8,1.7);
  \node[gray,anchor=south west] at (-2.8,1.7) {$V^{(i)}$};
  \draw (-0.85,-0.1) ellipse (1.55 and 1.1);
  \draw (0.85,-0.1) ellipse (1.55 and 1.1);
  \node at (-1.55,0.42) {$Q$};
  \node at (1.55,0.42) {$Q'$};
  \node[vtx] (x) at (-1.75,-0.35) {};
  \node[vtx] (y) at (1.75,-0.35) {};
  \node[below=2pt] at (x) {$x$};
  \node[below=2pt] at (y) {$y$};
  \draw[thick,dashed,midarrow] (x) to[bend left=28] node[above]{$s$} (y);
  \node at (0,-2.4) {(a) ordinary part};
\end{scope}
\begin{scope}[xshift=7.0cm]
  \draw[rounded corners=8pt,gray] (-2.8,-1.9) rectangle (2.8,1.9);
  \draw[gray] (-2.8,0) -- (2.8,0);
  \node[gray,anchor=west] at (2.85,1.0) {$V^{(i)+}$};
  \node[gray,anchor=west] at (2.85,-1.0) {$V^{(i)-}$};
  \draw (-1.35,1.0) ellipse (1.1 and 0.7);
  \draw (1.35,1.0) ellipse (1.1 and 0.7);
  \draw (-1.35,-1.0) ellipse (1.1 and 0.7);
  \draw (1.35,-1.0) ellipse (1.1 and 0.7);
  \node at (-1.35,1.35) {$V^+_s$};
  \node at (1.35,1.35) {$V^+_{s^{-1}}$};
  \node at (-1.35,-1.35) {$V^-_{s^{-1}}$};
  \node at (1.35,-1.35) {$V^-_s$};
  \node[vtx] (p) at (-1.35,0.75) {};
  \node[vtx] (q) at (-1.35,-0.75) {};
  \node[vtx] (p2) at (1.35,-0.75) {};
  \node[vtx] (q2) at (1.35,0.75) {};
  \draw[thick,dashed,midarrow] (p) -- node[left=1pt,pos=0.28]{$s$} (q);
  \draw[thick,dashed,midarrow] (p2) -- node[right=1pt,pos=0.28]{$s$} (q2);
  \node at (0,-2.4) {(b) bipartite part};
\end{scope}
\end{tikzpicture}
\caption{Blocks for a letter $s$. (a)~In an ordinary part $V^{(i)}$, the block $Q=V^{(i)}_s$ of the vertices whose link contains $s$ is paired with $Q'=V^{(i)}_{s^{-1}}$; the two may intersect. The bijection $\phi_s$ maps $Q$ onto $Q'$; the dashed arrow is a prescription $e=(x,s,y)$, which can hold only because $x\in Q$ and $y\in Q'$, and has weight $\kappa_n(e)=1/|Q|$. (b)~In a bipartite part with halves $V^{(i)\pm}$, the block $V^+_s$ is paired with $V^-_{s^{-1}}$, and $V^-_s$ with $V^+_{s^{-1}}$; so every edge labeled $s$ joins the two halves.}\label{fig:blocks}
\end{figure}
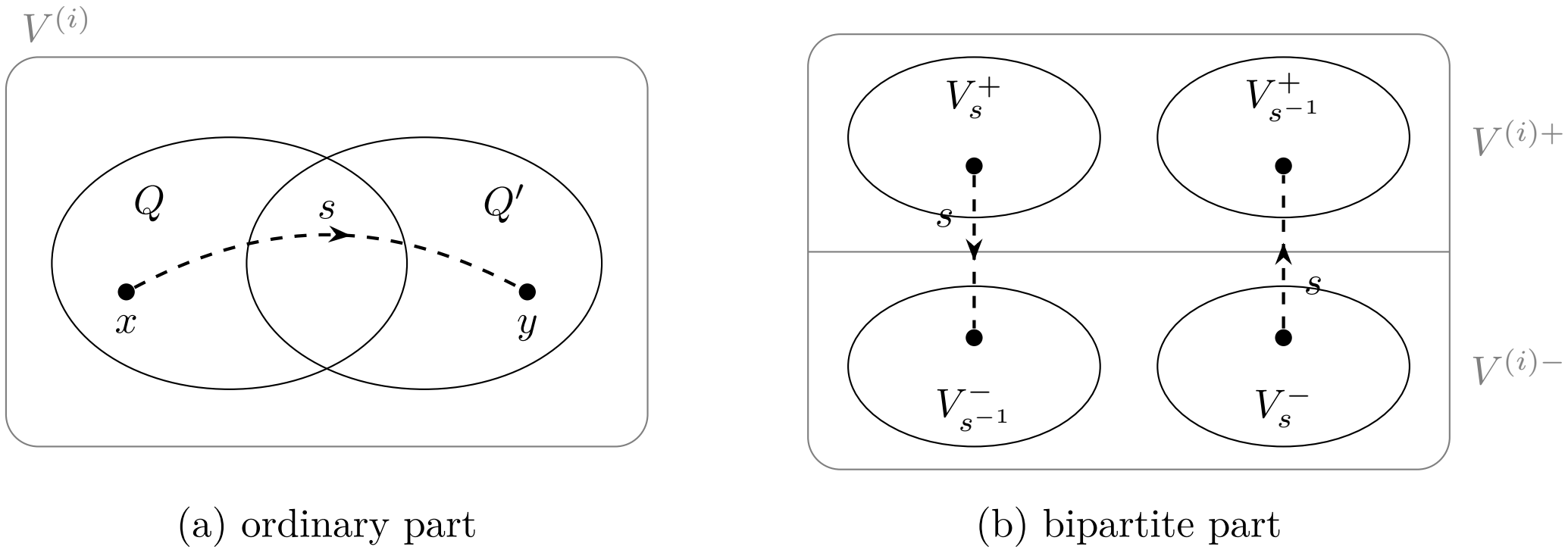

Recall from Section~\ref{sec:several} that the blocks are the sets $V^{(i)}_a=V_a\cap V^{(i)}$ for an ordinary part $V^{(i)}$, and $V^\pm_a=V_a\cap V^{(i)\pm}$ for a bipartite part; the block $V^{(i)}_s$ is paired with $V^{(i)}_{s^{-1}}$, and $V^\pm_s$ with $V^\mp_{s^{-1}}$, and $\phi_s$ maps each block of $V_s$ onto the block paired with it (Figure~\ref{fig:blocks}). If $x$ lies in the block $Q$ of $V_s$, then a prescription $e=(x,s,y)$ can hold only if $y$ lies in the block $Q'$ paired with~$Q$, and the block kernel of~\cite[Definition~8.4]{LM} gives $e$ the weight $\kappa_n(e)\coloneqq1/|Q|$.

A finite set $\mathcal S$ of prescriptions is \emph{compatible} if every $(x,s,y)\in\mathcal S$ has $y$ in the block paired with the block of~$x$, and no two prescriptions of $\mathcal S$ assign different values to the same $\phi_s(x)$ or to the same $\phi_s^{-1}(y)$. We also write $\mathcal S$ for the graph formed by the edges of its prescriptions, and for the event that all of them hold.

In the rest of this section, $L\coloneqq L_n$ and $r\coloneqq\dmax-1$, and $n$ is so large that $L\ge3$. Recall that $L\le c\log n$ and that $c<c_*\le1/(2\log\dmax)$ by~\cite[(2.1) and Proposition~9.11]{LM}; so $2c\log\dmax<1$ and, since $r<\dmax$, also $c\log r<\frac12$. Hence
\begin{equation}\label{eq:powers}
r^L\le n^{c\log r}\le n^{1/2}\qquad\text{and}\qquad\dmax^{2L}\le n^{2c\log\dmax}=o(n).
\end{equation} We write $C_1$ for constants that depend only on the model $\Mod(\bpi,c)$ and on the bounds fixed explicitly, such as $K$ below, and not on~$n$, on prescriptions or on words. Recall \ref{fact:F3} of Section~\ref{sec:parts}, in its form for blocks from Section~\ref{sec:several}: by the switching of~\cite[Lemma~3.1]{LM}, it bounds the probability that a prescription holds given that a set of other prescriptions holds. Namely, if $\mathcal S$ holds with positive $\nu^c_n$-probability, $e=(x,s,y)\notin\mathcal S$, and $x$ lies in the block $Q$ of $V_s$ with $|Q|>|\mathcal S|+N_n$, where $N_n=O(\dmax^{2L})=o(n)$ is as in~\cite[(3.1)]{LM}, then $\nu^c_n(e\mid\mathcal S)\le1/(|Q|-|\mathcal S|-N_n)$. Recall also that the block kernel gives $e$ the weight $\kappa_n(e)=1/|Q|$, the probability that $e$ holds under the uniform measure $\nu_n$, by~\ref{fact:F1}, since $\phi_s$ maps $Q$ onto the paired block uniformly at random. Lemma~\ref{lem:insert} gives a lower bound of the same order, $\kappa_n(e)(1-o(1))$, under the girth conditioning.

\begin{lemma}[Insertion bound]\label{lem:insert}
Fix $K>0$. Let $\mathcal S$ be a set of $k\le KL$ prescriptions with $\nu^c_n(\mathcal S)>0$, and let $e$ be a prescription such that $\mathcal S\cup\{e\}$ is compatible and its graph has girth at least~$L$. Then
\[
\nu^c_n(e\mid\mathcal S)\ge\kappa_n(e)\Bigl(1-\frac{C_1(k+1)^2r^L}n\Bigr).
\]
\end{lemma}

\begin{proof}
Write $e=(x,s,y)$, and let $Q$ be the block of $V_s$ containing~$x$. For a configuration in which $\mathcal S$ holds, put $y'\coloneqq\phi_s(x)$ and $x'\coloneqq\phi_s^{-1}(y)$. If $e$ already holds, that is, $y'=y$, so that the edge from $x$ to $y$ labeled $s$ is already present, leave the configuration unchanged; otherwise delete the edges $xy'$ and $x'y$, and insert the edges $xy$ and $x'y'$. Neither deleted edge is in~$\mathcal S$, since $\mathcal S\cup\{e\}$ is compatible, and the switch respects the blocks. Call the switch \emph{successful} if the new configuration still has girth at least~$L$.

\emph{Failure needs a short old path.} Put $U\coloneqq V(\mathcal S)\cup\{x,y\}$. Call a path of the old graph a \emph{detour} if it has length at most $L$, its endpoints lie in $U$, its interior lies outside $U$, and it has an edge not in~$\mathcal S$; paths of length one are allowed. We show that if the switch is not successful, then the old graph contains a detour. Detours are rare, since a detour leaves the small set $U$ and returns to it, and the last step of the return has probability $O(|U|/n)$ by~\ref{fact:F3}; so this reduces the failure of the switch, an event about the new graph, to an event about the old graph, which the next paragraph bounds. Let $\gamma$ be a cycle of length less than $L$ in the new graph; Figure~\ref{fig:switchcases} shows the switch and the cases below.

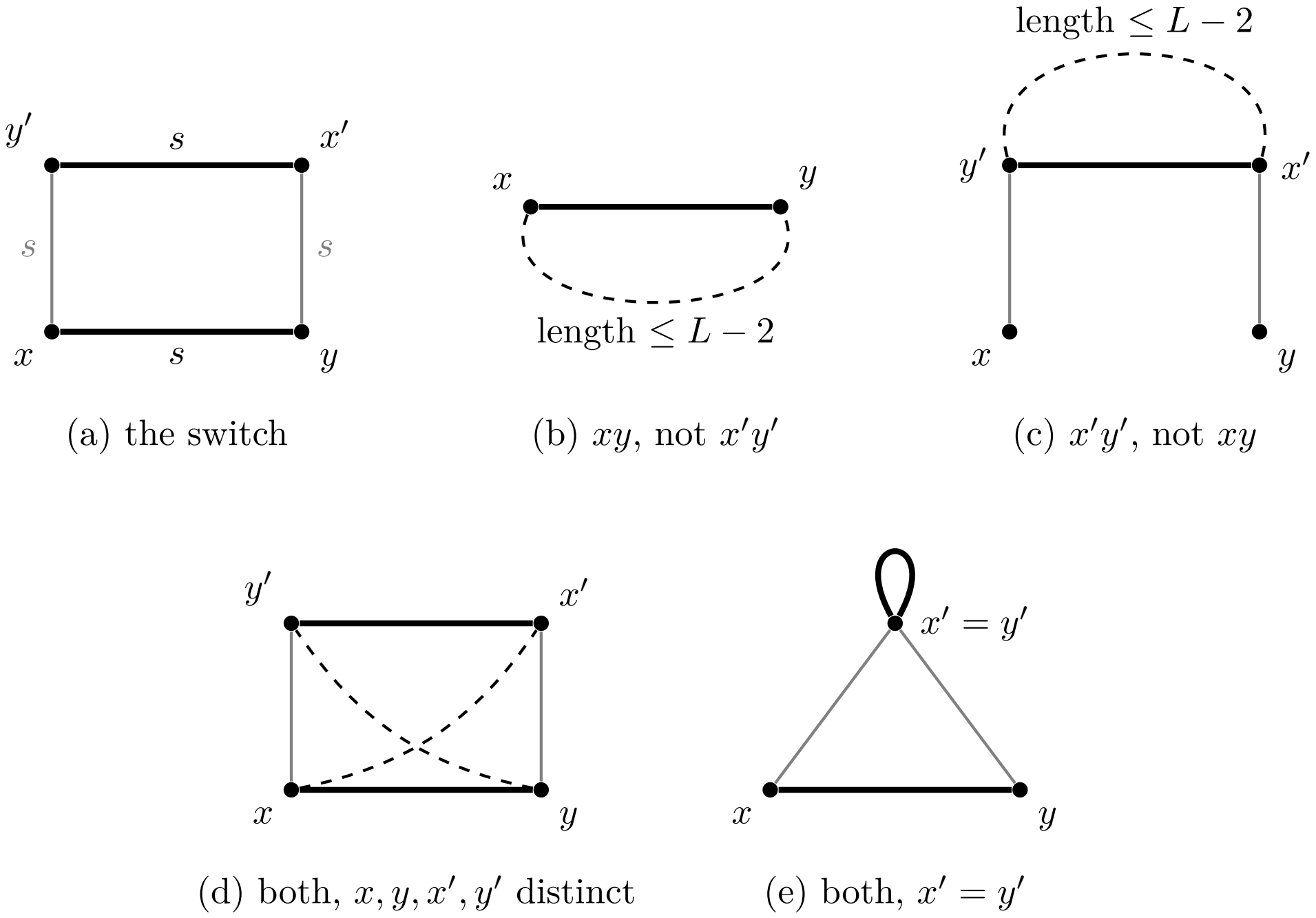
\begin{figure}[H]
\centering
\begin{tikzpicture}[font=\small,
  newe/.style={line width=1.6pt},
  olde/.style={gray,line width=0.8pt},
  oldp/.style={dashed,line width=0.8pt}]
\begin{scope}
  \node[vtx] (x) at (0,0) {}; \node[vtx] (y) at (2.4,0) {};
  \node[vtx] (yp) at (0,1.6) {}; \node[vtx] (xp) at (2.4,1.6) {};
  \draw[olde] (x) -- node[left]{$s$} (yp);
  \draw[olde] (xp) -- node[right]{$s$} (y);
  \draw[newe] (x) -- node[below]{$s$} (y);
  \draw[newe] (xp) -- node[above]{$s$} (yp);
  \node[below left=1pt] at (x) {$x$}; \node[below right=1pt] at (y) {$y$};
  \node[above left=1pt] at (yp) {$y'$}; \node[above right=1pt] at (xp) {$x'$};
  \node at (1.2,-1.0) {(a) the switch};
\end{scope}
\begin{scope}[xshift=4.6cm]
  \node[vtx] (x) at (0,1.2) {}; \node[vtx] (y) at (2.4,1.2) {};
  \draw[newe] (x) -- (y);
  \draw[oldp] (x) .. controls (-0.5,0.0) and (2.9,0.0) .. node[below]{length $\le L-2$} (y);
  \node[above left=1pt] at (x) {$x$}; \node[above right=1pt] at (y) {$y$};
  \node at (1.2,-1.0) {(b) $xy$, not $x'y'$};
\end{scope}
\begin{scope}[xshift=9.2cm]
  \node[vtx] (x) at (0,0) {}; \node[vtx] (y) at (2.4,0) {};
  \node[vtx] (yp) at (0,1.6) {}; \node[vtx] (xp) at (2.4,1.6) {};
  \draw[olde] (x) -- (yp);
  \draw[olde] (xp) -- (y);
  \draw[newe] (xp) -- (yp);
  \draw[oldp] (yp) .. controls (-0.4,3.0) and (2.8,3.0) .. node[above]{length $\le L-2$} (xp);
  \node[below left=1pt] at (x) {$x$}; \node[below right=1pt] at (y) {$y$};
  \node[left=2pt] at (yp) {$y'$}; \node[right=2pt] at (xp) {$x'$};
  \node at (1.2,-1.0) {(c) $x'y'$, not $xy$};
\end{scope}
\begin{scope}[xshift=2.3cm,yshift=-4.4cm]
  \node[vtx] (x) at (0,0) {}; \node[vtx] (y) at (2.4,0) {};
  \node[vtx] (yp) at (0,1.6) {}; \node[vtx] (xp) at (2.4,1.6) {};
  \draw[olde] (x) -- (yp);
  \draw[olde] (xp) -- (y);
  \draw[newe] (x) -- (y);
  \draw[newe] (xp) -- (yp);
  \draw[oldp] (x) to[bend right=22] (xp);
  \draw[oldp] (y) to[bend left=22] (yp);
  \node[below left=1pt] at (x) {$x$}; \node[below right=1pt] at (y) {$y$};
  \node[above left=1pt] at (yp) {$y'$}; \node[above right=1pt] at (xp) {$x'$};
  \node at (1.2,-1.0) {(d) both, $x,y,x',y'$ distinct};
\end{scope}
\begin{scope}[xshift=6.9cm,yshift=-4.4cm]
  \node[vtx] (x) at (0,0) {}; \node[vtx] (y) at (2.4,0) {};
  \node[vtx] (v) at (1.2,1.6) {};
  \draw[olde] (x) -- (v);
  \draw[olde] (v) -- (y);
  \draw[newe] (x) -- (y);
  \draw[newe] (v) .. controls (0.7,2.5) and (1.7,2.5) .. (v);
  \node[below left=1pt] at (x) {$x$}; \node[below right=1pt] at (y) {$y$};
  \node[right=3pt] at (v) {$x'=y'$};
  \node at (1.2,-1.0) {(e) both, $x'=y'$};
\end{scope}
\end{tikzpicture}
\caption{The switch in the proof of Lemma~\ref{lem:insert} and the cases of a short new cycle~$\gamma$. Thick edges are the new edges $xy$ and $x'y'$, thin gray edges are the deleted old edges $xy'$ and $x'y$, and dashed curves are old paths given by the argument. (a)~The switch replaces the edges $xy'$ and $x'y$ labeled $s$ by $xy$ and $x'y'$. (b)~If $\gamma$ uses $xy$ but not $x'y'$, it leaves an old path from $x$ to $y$ of length at most $L-2$, not contained in~$\mathcal S$. (c)~If $\gamma$ uses $x'y'$ but not $xy$, it leaves an old path from $x'$ to $y'$; with the deleted edges it gives an old walk $x,y',\dots,x',y$ of length at most~$L$. (d)~If $\gamma$ uses both new edges and the four vertices are distinct, the two old paths, here from $x$ to $x'$ and from $y$ to $y'$, and the two deleted edges form an old cycle of the same length as~$\gamma$, contradicting the old girth; for the other pairing, one deleted edge closes one path to a shorter old cycle. (e)~If $x'=y'$, the new edge $x'y'$ is a loop, and the deleted edges form an old path $x,y',y$ of length two.}\label{fig:switchcases}
\end{figure}

\textbf{Case: $\gamma$ uses $xy$ but not $x'y'$.} Deleting $xy$ from $\gamma$ gives an old path from $x$ to $y$. This path is not contained in $\mathcal S$, since $\mathcal S\cup\{e\}$ has girth at least~$L$; so a segment of it between consecutive visits to $U$ contains an edge not in $\mathcal S$, and is a detour.

\textbf{Case: $\gamma$ uses $x'y'$ but not $xy$.} Deleting $x'y'$ from $\gamma$ gives an old path from $x'$ to $y'$ of length at most $L-2$, which together with the deleted edges $xy'$ and $x'y$ gives an old walk from $x$ to $y$ of length at most~$L$. This walk does not backtrack at either added end, since the path does not contain a deleted edge, and it contains edges not in~$\mathcal S$. If it repeats a vertex, its segment before the first repetition is a path, since the old girth excludes shorter closed walks without backtracking; in either case, as in the first case, a segment of it between consecutive visits to $U$ that contains an edge not in $\mathcal S$ is a detour.

\textbf{Case: $\gamma$ uses both $xy$ and $x'y'$.} If $x$, $y$, $x'$ and $y'$ are distinct, deleting the two new edges from $\gamma$ leaves two disjoint old paths. If these join $x$ to $x'$ and $y$ to $y'$, the two deleted edges close them to an old cycle of the same length as~$\gamma$; for the other pairing, one deleted edge closes one of the paths to a shorter old cycle. Both contradict the old girth. Since there are no old loops and $e$ does not hold, the only other possibility is $x'=y'$; then the new edge $x'y'$ is a loop, and the old edges $xy'$ and $x'y$ form a path of length two from $x$ to~$y$ with no edge in~$\mathcal S$; so its segment from $x$ to its first vertex in $U$ after $x$ is a detour.

\emph{The probability of failure.} For a length $\ell\le L$, a detour of length $\ell$ is obtained by starting at a vertex of $U$ and following the edges labeled by the letters of a reduced word of length~$\ell$, that is, a word in which each letter differs from the inverse of the previous one; there are at most $|U|\dmax r^{\ell-1}$ pairs of a starting vertex in $U$ and such a word. Fix such a pair, and follow the word from the starting vertex in a configuration in which $\mathcal S$ holds. Given $\mathcal S$ and the first $\ell-1$ edges, which together form at most $k+L$ prescriptions, the last edge is not in~$\mathcal S$: for $\ell\ge2$ its initial vertex lies outside $U\supseteq V(\mathcal S)$, and for $\ell=1$ this holds by the choice of the path. By~\ref{fact:F3}, since every block has at least $p_0n$ vertices and $k+L+N_n=o(n)$, the last edge ends in $U$ with conditional probability at most $C_1|U|/n$. Summing over these pairs and over $\ell\le L$, and using $|U|\le2(k+1)$ and $r\ge2$, gives
\begin{align*}
\nu^c_n(\text{the switch is not successful}\mid\mathcal S)
&\le\sum_{\ell=1}^L|U|\dmax r^{\ell-1}\cdot\frac{C_1|U|}n\\
&=\frac{C_1|U|^2\dmax}n\cdot\frac{r^L-1}{r-1}\\
&\le\frac{C_1\cdot4(k+1)^2\cdot3r^L}n .
\end{align*}
Writing $C_1$ again for $12C_1$, we get
\begin{equation}\label{eq:insertfail}
\nu^c_n(\text{the switch is not successful}\mid\mathcal S)\le\frac{C_1(k+1)^2r^L}n .
\end{equation}

\emph{Counting.} Let $\Omega_{\mathcal S}$ be the set of configurations with girth at least $L$ in which $\mathcal S$ holds, and $\Omega_{\mathcal S,e}\subseteq\Omega_{\mathcal S}$ the set of those in which $e$ also holds. A successful switch maps a configuration of $\Omega_{\mathcal S}$ into $\Omega_{\mathcal S,e}$, and each configuration of $\Omega_{\mathcal S,e}$ has at most $|Q|$ preimages: itself, and at most $|Q|-1$ configurations, one for each choice of the edge labeled $s$ that the reverse switch exchanges with~$e$. By~\eqref{eq:insertfail}, at least $(1-C_1(k+1)^2r^L/n)|\Omega_{\mathcal S}|$ configurations of $\Omega_{\mathcal S}$ give successful switches, so
\[
\Bigl(1-\frac{C_1(k+1)^2r^L}n\Bigr)|\Omega_{\mathcal S}|\le|Q|\,|\Omega_{\mathcal S,e}| .
\]
Since $\nu^c_n$ is uniform, $\nu^c_n(e\mid\mathcal S)=|\Omega_{\mathcal S,e}|/|\Omega_{\mathcal S}|$, and the lemma follows.
\end{proof}

\begin{proposition}[Relative prescription estimate]\label{prop:relative}
Fix $K>0$. Uniformly over the compatible sets $\mathcal S$ of $k\le KL$ prescriptions whose graph has girth at least~$L$,
\begin{equation}\label{eq:relative}
\nu^c_n(\mathcal S)=\prod_{e\in\mathcal S}\kappa_n(e)\,\Bigl(1+O\Bigl(\frac{k^3r^L+k\dmax^{2L}+k^2}n\Bigr)\Bigr),
\end{equation}
and these events have positive probability for large~$n$.
\end{proposition}

\begin{proof}
Order the prescriptions of $\mathcal S$; every initial segment is compatible and its graph has girth at least~$L$. Starting from the empty set, Lemma~\ref{lem:insert} shows inductively that every initial segment holds with positive probability. Given the first $j$ prescriptions, the next prescription $e$ holds with probability at most $\kappa_n(e)(1+O((j+\dmax^{2L})/n))$, by~\ref{fact:F3}, since every block has at least $p_0n$ vertices and $N_n=O(\dmax^{2L})$; and at least $\kappa_n(e)(1-C_1(j+1)^2r^L/n)$, by Lemma~\ref{lem:insert}. Multiplying over $j<k$ gives~\eqref{eq:relative}, since the sum of the relative errors is $O((k^3r^L+k\dmax^{2L}+k^2)/n)$, which tends to~$0$. Indeed, $k=O(L)=O(\log n)$, and~\eqref{eq:powers} gives $k^3r^L/n=O((\log n)^3n^{-1/2})$, $k\dmax^{2L}/n=O(n^{2c\log\dmax-1}\log n)$ and $k^2/n=O((\log n)^2/n)$.
\end{proof}

\subsection*{Cycles and automata}
Fix a part $V^{(i)}$ whose link distribution $\pi_i$ satisfies condition~\hyperref[par:F]{(F)}, with $w_0$ and $z$ as in~\eqref{eq:Fcond}. Write $w\coloneqq w_{\pi_i}$ and $p_a\coloneqq p_a(\pi_i)$, and let $p_{a,b}$ be the $\pi_i$-probability that a link contains both $a$ and $b$, so that $w(a,b)=p_{\inv a,b}/p_{\inv a}$ for $b\ne\inv a$. For $a,b\in T$, let
\[
R(a)\coloneqq\{b'\in T:b'\ne\inv a,\ w(a,b')<w_0\}\qquad\text{and}\qquad C(b)\coloneqq\{a'\in T:a'\ne\inv b,\ w(a',b)<w_0\}
\]
be the sets of small entries in the row of $a$ and in the column of~$b$; by condition~\hyperref[par:F]{(F)}, they have at most $z$ elements. If $V^{(i)}$ is ordinary, put $k\coloneqq L$; if it is bipartite, let $k$ be the least even integer with $k\ge L$, so that $k\in\{L,L+1\}$. A \emph{possible $k$-cycle} is a compatible set of $k$ prescriptions in $V^{(i)}$ whose graph is a simple cycle; we identify it with this set, without a root or an orientation. Let $\mathcal C_k$ be the set of possible $k$-cycles, and for $H\in\mathcal C_k$ let $I_H\coloneqq\one_{\{H\subseteq\Gamma_\Phi\}}$, the indicator of the event that $H$ is a cycle of $\Gamma_\Phi$. The random variable $Z_k\coloneqq\sum_{H\in\mathcal C_k}I_H$ is the number of $k$-cycles of $\Gamma_\Phi$, that is, of its simple cycles of length~$k$. Its mean $\mathbb EZ_k$ is the sum of $\nu^c_n(H)$ over $H\in\mathcal C_k$; Lemma~\ref{lem:overlap}(i) bounds it, and the proof of Lemma~\ref{lem:overlap}(iii) uses this bound to sum over $H$ with weights $\nu^c_n(H)$. Put
\begin{equation}\label{eq:deltan}
\delta_n\coloneqq\frac{L^3r^L+L\dmax^{2L}+L^2}n ,
\end{equation}
which tends to~$0$: since $L\le c\log n$, \eqref{eq:powers} gives
\[
\delta_n\le\frac{(c\log n)^3}{n^{1/2}}+\frac{c\log n}{n^{1-2c\log\dmax}}+\frac{(c\log n)^2}n ,
\]
and $1-2c\log\dmax>0$. Proposition~\ref{prop:relative}, with $K\coloneqq3$, applies to one possible $k$-cycle and to the union of two vertex-disjoint ones, with relative error $O(\delta_n)$.

\begin{lemma}[Intersecting cycles]\label{lem:overlap}
\begin{enumerate}[label=\textup{(\roman*)}]
\item $\mathbb E Z_k\le C_1r^k/k$.
\item Uniformly for $H\in\mathcal C_k$,
\[
\mathbb E\Bigl[\sum_{H'}I_{H'}\Bigm|I_H=1\Bigr]\le\frac{C_1k^3r^k}n ,
\]
the sum running over the $H'\in\mathcal C_k$ with $H'\ne H$ and $V(H')\cap V(H)\ne\emptyset$.
\item We have
\begin{equation}\label{eq:overlap}
\sum_{H\ne H',\ V(H)\cap V(H')\ne\emptyset}\nu^c_n(H\cap H')\le\frac{C_1k^2r^{2k}}n ,
\end{equation}
which tends to~$0$; here $H\cap H'$ is the event that both $H$ and $H'$ hold.
\end{enumerate}
\end{lemma}

\begin{proof}
\textbf{(i)} A possible $k$-cycle with a root and an orientation is determined by its starting vertex and a reduced word of length $k$, the word read along it; so there are at most $n\dmax r^{k-1}$ such pairs of a starting vertex and a word. Exposing the cycle edge by edge, the last edge must close at the starting vertex, which by~\ref{fact:F3} has probability at most $C_1/n$, the earlier exposures having total probability at most~$1$. Dividing by the $2k$ roots and orientations of each cycle gives $\mathbb E Z_k\le C_1r^k/k$.

\textbf{(ii)} Given $I_H=1$, a possible $k$-cycle $H'\ne H$ meeting $V(H)$ has an edge outside $H$. It decomposes into $j\ge1$ \emph{excursions}, paths with endpoints in $V(H)$, interiors outside $V(H)$ and no edge in $H$, separated by arcs of $H$, possibly of length~$0$. For $j$ excursions there are at most $k^{2j}$ ordered lists of endpoints, at most $2^j$ choices of the arcs of $H$ between them, and at most $k^j$ choices of the lengths of the excursions; if these lengths add up to $\ell\le k$, there are at most $(\dmax/r)^jr^\ell\le C_1^jr^k$ sequences of letters along the excursions. Exposing the excursions in order, each last edge must close at a given vertex of $H$, after at most $2k$ given prescriptions; by~\ref{fact:F3}, this has probability at most $C_1/n$ for each excursion, so at most $(C_1/n)^j$ for all $j$ of them. Multiplying these counts and this probability, and summing over $j$, the conditional expectation is at most
\begin{align*}
\sum_{j=1}^k k^{2j}\cdot2^j\cdot k^j\cdot C_1^jr^k\cdot\Bigl(\frac{C_1}n\Bigr)^j
&=r^k\sum_{j=1}^k\Bigl(\frac{2C_1^2k^3}n\Bigr)^j\\
&\le r^k\cdot2\cdot\frac{2C_1^2k^3}n ,
\end{align*}
since $2C_1^2k^3/n\le\frac12$ for large $n$, as $k\le L+1\le c\log n+1$, and a geometric series with ratio at most $\frac12$ is at most twice its first term. Writing $C_1$ again for $4C_1^2$ gives~(ii). This count includes cycles $H'$ that share paths with $H$ and cycles that share only vertices with~$H$.

\textbf{(iii)} Since $\nu^c_n(H\cap H')=\nu^c_n(H)\,\nu^c_n(I_{H'}=1\mid I_H=1)$ when $\nu^c_n(H)>0$, and both sides vanish otherwise,
\begin{align*}
\sum_{H\ne H',\ V(H)\cap V(H')\ne\emptyset}\nu^c_n(H\cap H')
&=\sum_{H\in\mathcal C_k,\ \nu^c_n(H)>0}\nu^c_n(H)\,\mathbb E\Bigl[\sum_{H'}I_{H'}\Bigm|I_H=1\Bigr]\\
&\le\frac{C_1k^3r^k}n\sum_{H\in\mathcal C_k}\nu^c_n(H)=\frac{C_1k^3r^k}n\,\mathbb EZ_k\\
&\le\frac{C_1k^3r^k}n\cdot\frac{C_1r^k}k=\frac{C_1^2k^2r^{2k}}n ,
\end{align*}
by~(ii) and then~(i); writing $C_1$ again for $C_1^2$ gives~\eqref{eq:overlap}. It tends to~$0$: since $k\le L+1\le c\log n+1$ and $r^{c\log n}=n^{c\log r}$,
\[
\frac{C_1k^2r^{2k}}n\le\frac{C_1(c\log n+1)^2\,r^2\,n^{2c\log r}}n=C_1r^2(c\log n+1)^2\,n^{2c\log r-1},
\]
and $2c\log r<1$, as noted just before~\eqref{eq:powers}.
\end{proof}

A cyclically reduced word $a_1\cdots a_k$ is \emph{feasible} if $w(a_j,a_{j+1})\ge w_0$ for $1\le j\le k$, with $a_{k+1}\coloneqq a_1$. Put $t\coloneqq\lceil|T|/3\rceil-1-z$ and $u\coloneqq\lceil|T|/3\rceil-2-2z$.

\begin{lemma}[Accepted feasible words]\label{lem:words}
Every $\frac13$-large basic automaton accepts at least $ut^{k-2}$ feasible cyclically reduced words of length $k\ge3$.
\end{lemma}

\begin{proof}
Fix $a_1\in I$. For $2\le j\le k-1$, choose $a_j\in A_{a_{j-1}}$ outside $\{\inv a_{j-1}\}\cup R(a_{j-1})$; there are at least $\lceil|T|/3\rceil-1-z=t$ choices. Then choose $a_k\in A_{a_{k-1}}$ outside
\[
\{\inv a_{k-1},\inv a_1\}\cup R(a_{k-1})\cup C(a_1);
\]
there are at least $\lceil|T|/3\rceil-2-2z=u$ choices. Avoiding $\inv a_{j-1}$ and $\inv a_1$ makes the word cyclically reduced, and avoiding $R(a_{j-1})$ and $C(a_1)$ is what makes it feasible.
\end{proof}

\begin{definition}[Accepted cycle count]\label{def:XA}
Let $\mathcal A$ be a $\frac13$-large basic automaton. For $H\in\mathcal C_k$, let $\alpha_{\mathcal A}(H)$ be the number of pairs of a root and an orientation of $H$ whose label is a feasible word accepted by $\mathcal A$, divided by $2k$; if $V^{(i)}$ is bipartite, only the roots in the half $V^{(i)+}$ are counted. The \emph{accepted cycle count} of $\mathcal A$ is the random variable
\[
X_{\mathcal A}\coloneqq\sum_{H\in\mathcal C_k}\alpha_{\mathcal A}(H)\,I_H .
\]
\end{definition}

Since $H$ has $k$ roots and two orientations, $0\le\alpha_{\mathcal A}(H)\le1$. So $X_{\mathcal A}$ counts the $k$-cycles of $\Gamma_\Phi$ whose label, read from some root in some direction, is a feasible word accepted by~$\mathcal A$, each weighted by the proportion $\alpha_{\mathcal A}(H)$ of such readings. In particular, $X_{\mathcal A}>0$ if and only if some $k$-cycle of $\Gamma_\Phi$ has such a label, and this label is a relator of $G_\Phi$ accepted by~$\mathcal A$. The proof of Proposition~\ref{prop:genericFA} shows by Chebyshev's inequality that w.o.p.\ $X_{\mathcal A}>0$ for every $\frac13$-large basic automaton $\mathcal A$, and then applies Proposition~\ref{prop:DGP}. The weights serve two purposes. First, $2k\,X_{\mathcal A}$ is the number of triples of an $k$-cycle of $\Gamma_\Phi$, a root of it, in $V^{(i)+}$ in the bipartite case, and an orientation, whose label is a feasible word accepted by~$\mathcal A$; so $\mathbb EX_{\mathcal A}$ can be computed word by word, which Lemma~\ref{lem:mean-accepted} does. Second, $\alpha_{\mathcal A}(H)^2\le\alpha_{\mathcal A}(H)$, which bounds the diagonal terms of the variance.

\begin{lemma}[Expected number of accepted cycles]\label{lem:mean-accepted}
Let $\mathcal A$ be a $\frac13$-large basic automaton. Then its accepted cycle count $X_{\mathcal A}$ satisfies
\begin{equation}\label{eq:mean-accepted}
\mathbb EX_{\mathcal A}\ge(1-o(1))\,\frac u{2t^2}\cdot\frac{(tw_0)^k}k ,
\end{equation}
which tends to~$\infty$, uniformly over the finitely many basic automata.
\end{lemma}

\begin{proof}
Let $n_i$ be as in Section~\ref{sec:several}. Fix a feasible word $a_1\cdots a_k$ accepted by~$\mathcal A$. A \emph{rooted traversal} of it consists of vertices $x_0,\dots,x_{k-1}$ of $V^{(i)}$, with $x_k\coloneqq x_0$, and the edges from $x_{j-1}$ to $x_j$ with labels~$a_j$; if $V^{(i)}$ is bipartite, the vertices alternate between the halves, and $x_0\in V^{(i)+}$. The link of $x_j$ must contain $\inv a_j$ and $a_{j+1}$, indices being read modulo~$k$. Recall that~\ref{cond:P2p} says that, for every link $\tau$, the number of vertices with link $\tau$ in $V^{(i)}$, or in each half of $V^{(i)}$ if it is bipartite, differs from $n_i\pi_i(\tau)$ by at most~$C$. Summing this over the at most $2^{|T|}$ links that contain both $\inv a_j$ and $a_{j+1}$ shows that the number of vertices of $V^{(i)}$, or of the relevant half, whose link contains both letters differs from $n_ip_{\inv a_j,a_{j+1}}$ by at most $2^{|T|}C$. Moreover, $p_{\inv a_j,a_{j+1}}=w(a_j,a_{j+1})\,p_{\inv a_j}\ge w_0\min_bp_b>0$, since the word is feasible. Choose $x_0,\dots,x_{k-1}$ in turn, each distinct from the earlier ones. Given $x_0,\dots,x_{j-1}$, the vertex $x_j$ ranges over the vertices of $V^{(i)}$, or of the relevant half, whose link contains $\inv a_j$ and $a_{j+1}$, minus at most $k$ earlier choices. By the two facts above, the number of choices for $x_j$ is therefore $n_ip_{\inv a_j,a_{j+1}}+O(1)+O(k)=n_ip_{\inv a_j,a_{j+1}}\bigl(1+O(k/n)\bigr)$, since $n_ip_{\inv a_j,a_{j+1}}\ge n_iw_0\min_bp_b$ is of order~$n$. Multiplying over $j$ gives the product of the $n_ip_{\inv a_j,a_{j+1}}$ times a product $\prod_{j=1}^k(1+\varepsilon_j)$ with $|\varepsilon_j|\le C_1k/n$. For large $n$ we have $C_1k/n\le\frac12$, so $|\log(1+\varepsilon_j)|\le2|\varepsilon_j|$ and $\bigl|\sum_j\log(1+\varepsilon_j)\bigr|\le2C_1k^2/n\le1$; since $|\eu^x-1|\le2|x|$ for $|x|\le1$, this product is $1+O(k^2/n)$. This gives
\[
n_i^k\prod_{j=1}^k p_{\inv a_j,a_{j+1}}\,\bigl(1+O(k^2/n)\bigr)
\]
choices of $x_0,\dots,x_{k-1}$, uniformly over the words. Since the word is cyclically reduced, the $k$ prescriptions of each such traversal are compatible. The block containing the initial vertex of the edge labeled $a_j$ has $n_ip_{a_j}$ vertices up to an error bounded independently of~$n$, by~\cite[(9.1)]{LM}; for $a_j\in S^{-1}$ this uses that paired blocks have the same size. Write $Q_j$ for this block, so that $\kappa_n$ gives the $j$-th prescription the weight $1/|Q_j|$ and $|Q_j|=n_ip_{a_j}(1+O(1/n))$. The expected number of rooted traversals of the word is the sum, over the traversals counted above, of the probability that their $k$ prescriptions hold. Hence
\begin{align*}
\mathbb E\#\{\text{rooted traversals}\}
&=n_i^k\prod_{j=1}^kp_{\inv a_j,a_{j+1}}\bigl(1+O(k^2/n)\bigr)\cdot\prod_{j=1}^k\frac1{|Q_j|}\bigl(1+O(\delta_n)\bigr)\tag{1}\\
&=\bigl(1+O(\delta_n+k^2/n)\bigr)\prod_{j=1}^k\frac{p_{\inv a_j,a_{j+1}}}{p_{a_j}}\tag{2}\\
&=(1+o(1))\prod_{j=1}^k\frac{p_{\inv a_j,a_{j+1}}}{p_{\inv a_j}}=(1+o(1))\prod_{j=1}^k w(a_j,a_{j+1}).\tag{3}
\end{align*}
Line~(1) multiplies the number of traversals by the probability that the $k$ prescriptions of one of them hold, which is $\prod_j|Q_j|^{-1}\,(1+O(\delta_n))$ by Proposition~\ref{prop:relative}. Line~(2) cancels $n_i^k$ against $\prod_j|Q_j|=n_i^k\prod_jp_{a_j}\,(1+O(k/n))$. Line~(3) uses $p_{a_j}=p_{\inv a_j}$, by~(H1), the definition $w(a,b)=p_{\inv a,b}/p_{\inv a}$, and $\delta_n\to0$ and $k^2/n\to0$. Each traversal of a feasible word has $w(a_j,a_{j+1})\ge w_0$ for every~$j$. In the bipartite case, the alternation between the halves is possible since $k$ is even.

Every possible $k$-cycle has exactly $2k$ roots and orientations, counted with multiplicity, so labels that are proper powers need no correction; in the bipartite case we keep the $k$ roots in $V^{(i)+}$ and the denominator $2k$, as in Definition~\ref{def:XA}. Summing over the feasible words accepted by $\mathcal A$, and dividing by $2k$, Lemma~\ref{lem:words} gives
\[
\mathbb EX_{\mathcal A}\ge(1-o(1))\frac{ut^{k-2}w_0^k}{2k},
\]
which is~\eqref{eq:mean-accepted}; it tends to $\infty$ since $u>0$ and $tw_0>1$, by~\eqref{eq:Fcond}, and $k\ge L\ge c\log n-C_0$.
\end{proof}

\subsection*{Generic property (FA)}

\begin{proposition}[Generic property (FA)]\label{prop:genericFA}
Consider the labeled configuration model with several parts of Section~\ref{sec:several}, and assume \textup{(1)} or \textup{(2)} of Theorem~\ref{thm:menger}. Then w.o.p.\ $G_\Phi$ has property~\textup{(FA)}. Under~\textup{(1)}, w.o.p.\ $G_\Phi$ also has property~\textup{(T)}.
\end{proposition}

\begin{proof}
\textbf{Case: condition~(E) holds.} By Theorem~\ref{thm:main} for one part, and by Theorem~\ref{thm:several} for several parts, w.o.p.\ $G_\Phi$ has property~(T), and hence property~(FA)~\cite{Wat82}.

\textbf{Case: there exists $i$ such that $\pi_i$ satisfies condition~\hyperref[par:F]{(F)}.} Use the notation of the preceding subsection, and let $\mathcal A$ be a $\frac13$-large basic automaton. For vertex-disjoint $H,H'\in\mathcal C_k$, Proposition~\ref{prop:relative}, applied to $H$, to $H'$ and to $H\cup H'$, gives $\nu^c_n(H\cap H')=(1+O(\delta_n))\nu^c_n(H)\nu^c_n(H')$, uniformly. In
\[
\operatorname{Var}(X_{\mathcal A})=\sum_{H,H'\in\mathcal C_k}\alpha_{\mathcal A}(H)\alpha_{\mathcal A}(H')\bigl(\nu^c_n(H\cap H')-\nu^c_n(H)\nu^c_n(H')\bigr),
\]
the terms with $H=H'$ add up to at most $\mathbb EX_{\mathcal A}$, since $\alpha_{\mathcal A}(H)^2\le\alpha_{\mathcal A}(H)$; the terms with $H\ne H'$ and $V(H)\cap V(H')\ne\emptyset$ add up to at most $C_1k^2r^{2k}/n$, by~\eqref{eq:overlap} and $\alpha_{\mathcal A}\le1$; and the terms with $V(H)\cap V(H')=\emptyset$ add up to at most $C_1\delta_n(\mathbb EX_{\mathcal A})^2$. So Chebyshev's inequality gives
\[
\nu^c_n(X_{\mathcal A}=0)\le\frac{\operatorname{Var}(X_{\mathcal A})}{(\mathbb EX_{\mathcal A})^2}\le\frac1{\mathbb EX_{\mathcal A}}+C_1\delta_n+\frac{C_1k^2r^{2k}}{n(\mathbb EX_{\mathcal A})^2},
\]
which tends to $0$ by Lemma~\ref{lem:mean-accepted}. There are at most $2^{|T|(|T|+1)}$ basic automata, so
\begin{align*}
\nu^c_n\bigl(X_{\mathcal A}=0\text{ for some $\tfrac13$-large basic automaton }\mathcal A\bigr)&\le\sum_{\mathcal A}\nu^c_n(X_{\mathcal A}=0)\\
&\le2^{|T|(|T|+1)}\max_{\mathcal A}\nu^c_n(X_{\mathcal A}=0),
\end{align*}
the sum and the maximum running over the $\frac13$-large basic automata, which tends to~$0$. So w.o.p.\ $X_{\mathcal A}>0$ for every $\frac13$-large basic automaton $\mathcal A$; that is, the label of some cycle of $\Gamma_\Phi$, read from a suitable root, is a word accepted by~$\mathcal A$. These labels are relators of $G_\Phi$. Choose one of them for each $\frac13$-large basic automaton. By Proposition~\ref{prop:DGP}, the group presented on $S$ by these finitely many relators has property~(FA). It maps onto $G_\Phi$, and an action of $G_\Phi$ on a tree pulls back to an action of this group with the same fixed vertices; so w.o.p.\ $G_\Phi$ has property~(FA).
\end{proof}

\subsection*{From property (FA) to Menger curves}

\begin{proposition}[Menger curve boundaries]\label{prop:FA-Menger}
Let $G$ be a torsion-free non-elementary hyperbolic group with a finite two-dimensional $K(G,1)$. If $G$ has property~(FA), then $G$ is one-ended and $\partial G$ is homeomorphic to~$\Menger$.
\end{proposition}

\begin{proof}
A nontrivial splitting of $G$ as an amalgamated product or an HNN extension gives an action of $G$ on its Bass--Serre tree without a fixed vertex~\cite[\S I.4]{Ser80}, so property~(FA) excludes such splittings; in particular, $G$ is one-ended by Stallings's theorem on ends. So $\partial G$ is connected, and it has more than one point since $G$ is non-elementary; hence $\dim\partial G\ge1$. Also $\dim\partial G=\operatorname{cd}G-1\le1$ by~\cite[Corollary~1.4(d)]{BM91}. An epimorphism $G\to\mathbb Z$ would give an action of $G$ by translations on a simplicial line without a fixed vertex, so $H_1(G;\mathbb Q)=0$, and the finite two-dimensional $K(G,1)$ gives $\chi(G)=1+\dim_{\mathbb Q}H_2(G;\mathbb Q)>0$. By the first paragraph of~\cite[Section~6]{KK00}, a torsion-free hyperbolic group with one-dimensional boundary that does not split over a trivial or cyclic subgroup and has $\chi(G)\ge0$ has boundary homeomorphic to~$\Menger$.
\end{proof}

\subsection*{Proof of Theorem~\ref{thm:menger}}

\begin{mengerrestated}
Consider the model $\Mod(\bpi,c)$ with several parts of Section~\ref{sec:several}, where $\bpi=(\pi_i,\chi_i)_{1\le i\le N}$, and assume that either
\begin{enumerate}[(1)]
\item condition~\textup{\hyperref[def:Dseveral]{(E)}} of Definition~\ref{def:Dseveral} holds; or
\item there exists $i$ such that $\pi_i$ satisfies condition~\textup{\hyperref[par:F]{(F)}} of Definition~\ref{def:W}.
\end{enumerate}
Then w.o.p.\ $G_\Phi$ has property~\textup{(FA)}, so it has no nontrivial splitting as an amalgamated product or an HNN extension; it is one-ended; and $\partial G_\Phi$ is homeomorphic to the Menger curve~$\Menger$. Under~\textup{(1)}, w.o.p.\ $G_\Phi$ also has property~\textup{(T)}.
\end{mengerrestated}

\begin{proof}
By Proposition~\ref{prop:genericFA}, w.o.p.\ $G_\Phi$ has property~(FA), and under~(1) also property~(T). Moreover, w.o.p.\ $G_\Phi$ is torsion-free and non-elementary hyperbolic, and $X_\Phi$ is a finite two-dimensional $K(G_\Phi,1)$~\cite[Theorem~A(3) and Proposition~9.11]{LM}. On the intersection of these events, whose probability tends to~$1$, Proposition~\ref{prop:FA-Menger} and its proof give the conclusions.
\end{proof}

\subsection*{Non-sofic hyperbolic groups with property (FA) in every characteristic}
Recall the link distribution $\pi_{\mathrm{DF}}$ of~\cite[Example~9.14]{LM}, for $q=128$, and, for an odd prime $p$ and $q=p^e\ge100p^4$, the link distribution $\pi_{\mathrm{DF}_{\mathrm{odd}}}$ of~\cite[Example~9.15]{LM}, described in Section~\ref{sec:several} before Lemma~\ref{lem:kappaodd}.

\begin{lemma}[Condition (F) for the direct-finiteness families]\label{lem:Wfamilies}
\begin{enumerate}[(a)]
\item For $q=128$, the link distribution $\pi_{\mathrm{DF}}$ satisfies condition~\hyperref[par:F]{(F)} with $w_0=1/129$ and $z=0$.
\item For every odd prime $p$, the link distribution $\pi_{\mathrm{DF}_{\mathrm{odd}}}$ satisfies condition~\hyperref[par:F]{(F)} with $w_0=1/(2q)$ and $z=q+p$.
\end{enumerate}
\end{lemma}

\begin{proof}
(a) Put $v\coloneqq q^2+q+1=16513$ and $f\coloneqq(q+1)/v$. The alphabet $T$ consists of the $v$ points of the projective plane over $\mathbb F_q$ and seven extra letters, so $|T|=16520$. By~\cite[Example~9.14]{LM}, for $b\ne\inv a$ the turn probability $w(a,b)$ is $1/(q+1)=1/129$ if $\inv a$ and $b$ are both ordinary points, $f$ if exactly one of them is an extra letter, and $\frac12$ if both are extra letters. Since $f=129/16513>1/129$, every entry $w(a,b)$ with $b\ne\inv a$ is at least $w_0=1/129$, so $z=0$ will do. Then $\lceil|T|/3\rceil=5507>130=\max\{2(z+1),\ z+1+129\}$.

(b) Let the line $\ell_\infty$, the points $o_1,o_2\in\ell_\infty$ and the weights $\omega_P\in\{\frac{p+3}{2p+4},\frac{p+3}{p+2},1\}$, for $P\in\ell_\infty$, be as in~\cite[Example~9.15]{LM}; so $\omega_P>\frac12$. Let $E$ be the set of the $p$ extra letters, so that $|T|=q^2+q+1+p$. The link of a line $\ell\ne\ell_\infty$ is $\ell\cup E$ if $\ell$ passes through $o_1$ or $o_2$, and $\ell$ otherwise, and, with $P\coloneqq\ell\cap\ell_\infty$, it has probability $\omega_P/q^2$. An affine point lies in a proportion $1/q$ of the links, a point $P\in\ell_\infty$ in a proportion $\omega_P/q$, and an extra letter in a proportion $(\omega_{o_1}+\omega_{o_2})/q$~\cite[Example~9.15]{LM}.

\emph{The positive entries.} For distinct letters $a,b$, the conditional probability $p_{a,b}/p_a$ that a link containing $a$ contains $b$, when positive, is at least $1/(2q)$:
\begin{itemize}
\item for two distinct affine points, or an affine point followed by a point $P\in\ell_\infty$, it is $\omega_P/q>1/(2q)$, with $P$ the direction of the line through the two points in the first case;
\item from a point at infinity to an affine point it is $1/q$;
\item from an affine point to an extra letter it is $(\omega_{o_1}+\omega_{o_2})/q>1/q$, and in the reverse direction it is $1/q$;
\item from $o_1$ or $o_2$ to an extra letter it is $1$, and in the reverse direction it is $\frac12$;
\item between distinct extra letters it is~$1$.
\end{itemize}
\emph{The zero entries.} The probability $p_{a,b}$ vanishes for distinct letters $a,b$ only if both are points at infinity, or one is an extra letter and the other a point at infinity other than $o_1$ and $o_2$. So each letter $a$ has at most $q+p$ letters $b\ne a$ with $p_{a,b}=0$, the maximum being attained at the points at infinity other than $o_1$ and $o_2$.

For $b\ne\inv a$, the entry $w(a,b)=p_{\inv a,b}/p_{\inv a}$ is the conditional probability above for the letters $\inv a$ and~$b$. So every such entry is $0$ or at least $w_0=1/(2q)$. The row of $a$ has at most $q+p$ zero entries $w(a,b)$ with $b\ne\inv a$, by the count for the letter $\inv a$; and the column of $b$ has at most $q+p$ zero entries $w(a,b)$ with $a\ne\inv b$, by the count for $b$, since $p_{\inv a,b}=p_{b,\inv a}$. So $z=q+p$ will do. Since $p\le q$, $|T|\ge q^2$ and $q\ge100p^4\ge8100$, we have $z\le2q$ and $1/w_0=2q$, so
\[
\lceil|T|/3\rceil\ge\frac{q^2}3>4q+2\ge\max\Bigl\{2(z+1),\ z+1+\frac1{w_0}\Bigr\}.\qedhere
\]
\end{proof}

\subsection*{Proof of Corollary~\ref{thm:everyprime}}

\begin{primerestated}
For every prime $p$, there exist $\bpi=(\pi_i,\chi_i)_{1\le i\le2}$ and $c>0$ such that, for a suitable bounded perturbation, w.o.p.\ the random group $G_\Phi$ of $\Mod(\bpi,c)$ has the following properties: the group algebra of $G_\Phi$ over every field of characteristic $p$ is not directly finite, $G_\Phi$ has property~\textup{(FA)}, $G_\Phi$ is torsion-free and non-elementary hyperbolic but neither sofic nor residually finite, $X_\Phi$ is a finite two-dimensional $K(G_\Phi,1)$, and $\partial G_\Phi$ is homeomorphic to~$\Menger$.
\end{primerestated}

\begin{proof}
Take the link distributions and configurations of~\cite[Example~9.14]{LM} if $p=2$, and of~\cite[Example~9.15]{LM} if $p$ is odd. By~\cite[Examples~9.14 and~9.15]{LM}, they are a bounded perturbation as in Section~\ref{sec:several}, with two parts, with $\pi_1=\pi_2=\pi_{\mathrm{DF}}$ if $p=2$ and $\pi_1=\pi_2=\pi_{\mathrm{DF}_{\mathrm{odd}}}$ if $p$ is odd, and with thresholds $L_n$ satisfying $c\log n-C_0\le L_n\le c\log n$ for some $c<c_*$ and a constant~$C_0$. By~\cite[Corollary~9.13]{LM}, w.o.p.\ $G_\Phi$ is torsion-free and non-elementary hyperbolic, $X_\Phi$ is a finite two-dimensional $K(G_\Phi,1)$, the group algebra of $G_\Phi$ over every field of characteristic $p$ is not directly finite, and $G_\Phi$ is neither sofic nor residually finite. By Lemma~\ref{lem:Wfamilies}, $\pi_2$ satisfies condition~\hyperref[par:F]{(F)}, so Theorem~\ref{thm:menger} shows that w.o.p.\ $G_\Phi$ has property~(FA) and $\partial G_\Phi$ is homeomorphic to~$\Menger$.
\end{proof}

\section{Free products without property (T) or (FA)}\label{sec:free}

We prove Theorem~\ref{thm:decomp}, and then apply it to the link distributions and configurations of Corollary~\ref{thm:everyprime} augmented by an independent alphabet, which gives Corollary~\ref{cor:freeproduct}.

\subsection*{Decomposable models}

We recall the definition of decomposable models. Let $S=S'\sqcup S''$ with $S'$ and $S''$ nonempty, and put $T'\coloneqq S'\sqcup S'^{-1}$ and $T''\coloneqq S''\sqcup S''^{-1}$. The model $\Mod(\bpi,c)$ is \emph{decomposable along $(S',S'')$} if every link in the support of every $\pi_i$, and every link $\tau_n(x)$, is a subset of $T'$ or a subset of~$T''$. If $\Mod(\bpi,c)$ is decomposable along $(S',S'')$, put $V'\coloneqq\{x\in V_n:\tau_n(x)\subseteq T'\}$ and $V''\coloneqq\{x\in V_n:\tau_n(x)\subseteq T''\}$. Every link is contained in $T'$ or in $T''$, and has at least three letters by~\ref{cond:P3p}, so $V_n=V'\sqcup V''$. For $s\in S'$, the sets $V_s$ and $V_{s^{-1}}$, and hence their blocks, lie in $V'$, and for $s\in S''$ they lie in~$V''$. A family of bijections respects the blocks if and only if its members indexed by $S'$ and by $S''$ do. So a configuration $\Phi$ is a pair $(\Phi',\Phi'')$ of families $\Phi'=(\phi_s)_{s\in S'}$ and $\Phi''=(\phi_s)_{s\in S''}$ of bijections that respect the blocks, of vertices of $V'$ and of $V''$, respectively. Let $\Gamma_{\Phi'}$ and $\Gamma_{\Phi''}$ be the subgraphs of $\Gamma_\Phi$ spanned by $V'$ and $V''$, and put $G_{\Phi'}\coloneqq\langle S'\mid\ell(\gamma):\gamma\text{ a closed path in }\Gamma_{\Phi'}\rangle$ and $G_{\Phi''}\coloneqq\langle S''\mid\ell(\gamma):\gamma\text{ a closed path in }\Gamma_{\Phi''}\rangle$.

\begin{lemma}[Decomposable models]\label{lem:decomp}
Suppose that $\Mod(\bpi,c)$ is decomposable along $(S',S'')$. Then, for every configuration $\Phi=(\Phi',\Phi'')$, the graph $\Gamma_\Phi$ is the disjoint union of $\Gamma_{\Phi'}$ and $\Gamma_{\Phi''}$, and
\[
G_\Phi=G_{\Phi'}*G_{\Phi''}.
\]
Moreover, $\nu^c_n$ is the product of the uniform probability measures on the families $\Phi'$ with $\girth(\Gamma_{\Phi'})\ge L_n$ and on the families $\Phi''$ with $\girth(\Gamma_{\Phi''})\ge L_n$.
\end{lemma}

\begin{proof}
An edge of $\Gamma_\Phi$ with a label in $T'$ joins two vertices of $V'$, and one with a label in $T''$ two vertices of $V''$; so $\Gamma_\Phi=\Gamma_{\Phi'}\sqcup\Gamma_{\Phi''}$. The label of a closed path of $\Gamma_\Phi$ is a word over $T'$ if the path lies in $\Gamma_{\Phi'}$, and over $T''$ if it lies in $\Gamma_{\Phi''}$. So the presentation of $G_\Phi$ is the disjoint union of those of $G_{\Phi'}$ and $G_{\Phi''}$, which gives $G_\Phi=G_{\Phi'}*G_{\Phi''}$. Finally, $\girth(\Gamma_\Phi)=\min\{\girth(\Gamma_{\Phi'}),\girth(\Gamma_{\Phi''})\}$, so the configurations with $\girth(\Gamma_\Phi)\ge L_n$ are the pairs $(\Phi',\Phi'')$ with $\girth(\Gamma_{\Phi'})\ge L_n$ and $\girth(\Gamma_{\Phi''})\ge L_n$, and the uniform measure $\nu^c_n$ on this product set is the product of the uniform measures on its factors.
\end{proof}

\subsection*{Proof of Theorem~\ref{thm:decomp}}

\begin{decomprestated}
Suppose that the labeled configuration model $\Mod(\bpi,c)$ of several parts defined in Section~\ref{sec:several} is decomposable along $(S',S'')$. Then w.o.p.\ $G_\Phi$ is torsion-free and non-elementary hyperbolic, and it is a free product of two infinite groups. So w.o.p.\ $G_\Phi$ has neither property~\textup{(FA)} nor property~\textup{(T)}, it has infinitely many ends, and $\partial G_\Phi$ is disconnected.
\end{decomprestated}

\begin{proof}
By~\cite[Proposition~9.11]{LM}, w.o.p.\ $G_\Phi$ is torsion-free and non-elementary hyperbolic, and no letter of $T$ is trivial in $G_\Phi$, since for large $n$ no cyclically reduced word of length~$1$ is~\cite[Theorem~A(2)]{LM}. On these events, $G_\Phi=G_{\Phi'}*G_{\Phi''}$ by Lemma~\ref{lem:decomp}, a letter of $S'$ is nontrivial in $G_\Phi$, hence in the free factor $G_{\Phi'}$, and likewise a letter of $S''$ in~$G_{\Phi''}$; both factors are infinite, since $G_\Phi$ is torsion-free. So $G_\Phi$ acts on its Bass--Serre tree without a fixed vertex~\cite[\S I.4]{Ser80}, and hence does not have property~(FA). Since property~(T) implies property~(FA)~\cite{Wat82}, it does not have property~(T) either. A free product of two infinite groups has infinitely many ends, and the boundary of a hyperbolic group with infinitely many ends is disconnected.
\end{proof}

\subsection*{Adding an independent alphabet}

\begin{definition}[Decomposable link distributions leading to non-directly-finite group algebras]\label{def:augment}
Consider the model $\Mod(\bpi,c)$ of~\cite[Example~9.14]{LM} if $p=2$, and of~\cite[Example~9.15]{LM} if $p$ is odd, with $\bpi=(\pi_i,\chi_i)_{1\le i\le2}$ and $c$ as below: link distributions $\pi_1,\pi_2$ with proportions $\chi_1,\chi_2$, a bounded perturbation with parts $A=V^{(1)}$, bipartite with halves $A^\pm$ if $p$ is odd, and $B=V^{(2)}$, and roots $x_A\in A$ and $x_B\in B$. Let $S_0$ be a finite set disjoint from $S$, put $T_0\coloneqq S_0\sqcup S_0^{-1}$, and let $\pi_0$ be a link distribution on the subsets of $T_0$ that satisfies (H1)--(H3) for the alphabet~$S_0$; for instance, $|S_0|=3$ and $\pi_0$ uniform on the $3$-element subsets of~$T_0$~\cite[\S1.2]{LM}. Fix a rational number $0<\theta<1$ and an integer $m_0\ge1$ such that $m_0\pi_0(\tau)$ is an integer for every~$\tau$. We define the model $\Mod(\hat\bpi,c)$, where $\hat\bpi\coloneqq(\hat\pi_i,\chi_i)_{1\le i\le2}$, as follows.
\begin{itemize}
\item The alphabet is $\hat S\coloneqq S\sqcup S_0$, so $\hat T=T\sqcup T_0$, and the link distributions are $\hat\pi_i\coloneqq(1-\theta)\pi_i+\theta\pi_0$, for $i=1,2$, on the subsets of $\hat T$, with the proportions $\chi_1,\chi_2$.
\item Let $Z\in\{A,B\}$ if $A$ is ordinary, and $Z\in\{A^+,A^-,B\}$ if $A$ is bipartite, and let $n_Z$ be the model size of $Z$, namely $\chi_1n$, $\chi_1n/2$ or $\chi_2n$ for $Z=A$, $Z=A^\pm$ or $Z=B$, respectively. To each such $Z$ we add a set $Z^0$ of $m_0\lceil\theta n_Z/((1-\theta)m_0)\rceil$ new vertices, of which exactly $|Z^0|\pi_0(\tau)$ are given the link $\tau$, for each $\tau\subseteq T_0$. The old vertices keep their links.
\item The parts are $\hat A\coloneqq A\sqcup A^0$, with halves $A^\pm\sqcup(A^\pm)^0$ if $A$ is bipartite, and $\hat B\coloneqq B\sqcup B^0$; the roots are still $x_A$ and $x_B$. We write $\hat n$ for the number of vertices, and $\hat\Phi$ for a configuration of $\Mod(\hat\bpi,c)$.
\end{itemize}
Let $c>0$ be smaller than the constants $c_*$ of~\cite[Proposition~9.11]{LM} for $\Mod(\bpi,c)$ and for $\Mod(\hat\bpi,c)$, put $L_n\coloneqq\lfloor c\log n\rfloor$, and let $\hat\nu^c_n$ be the uniform probability measure on the configurations $\hat\Phi$ with $\girth(\Gamma_{\hat\Phi})\ge L_n$.
\end{definition}

\begin{lemma}[The model $\Mod(\hat\bpi,c)$]\label{lem:augment}
\begin{enumerate}[(a)]
\item The link distributions $\hat\pi_1$ and $\hat\pi_2$ satisfy (H1)--(H3) for the alphabet~$\hat S$.
\item The link assignments of $\Mod(\hat\bpi,c)$ form a bounded perturbation of $(\hat\pi_i,\chi_i)_{1\le i\le2}$ on $\hat n$ vertices, and $\hat n-n/(1-\theta)$ is bounded independently of~$n$.
\item The model $\Mod(\hat\bpi,c)$ is decomposable along $(S,S_0)$, with $V'$ the set of old vertices and $V''$ the set of new ones. For $s\in S$, the blocks of $\hat V_s$ and $\hat V_{s^{-1}}$ are those of $V_s$ and $V_{s^{-1}}$ for $\Mod(\bpi,c)$. So, in the notation before Lemma~\ref{lem:decomp}, a configuration $\hat\Phi$ is a pair $(\Phi,\Phi_0)$ of a configuration $\Phi$ of $\Mod(\bpi,c)$ and a family $\Phi_0$ of bijections between new vertices, and, by Lemma~\ref{lem:decomp}, $G_{\hat\Phi}=G_\Phi*G_{\Phi_0}$, where $G_\Phi$ is the group of $\Mod(\bpi,c)$.
\end{enumerate}
\end{lemma}

\begin{proof}
(a) No link in the support of $\hat\pi_i$ contains both a letter of $T$ and a letter of~$T_0$. So $p_a(\hat\pi_i)=(1-\theta)p_a(\pi_i)$ for $a\in T$ and $p_a(\hat\pi_i)=\theta p_a(\pi_0)$ for $a\in T_0$; hence $\hat\pi_i$ satisfies (H1) and~(H2). For $a\in T$, the turn probability $w_{\hat\pi_i}(a,b)$ equals $w_{\pi_i}(a,b)$ if $b\in T$ and $0$ if $b\in T_0$, and likewise for $a\in T_0$, with $\pi_0$ in place of $\pi_i$. So the collision matrix of $\hat\pi_i$ is block diagonal, with the collision matrices of $\pi_i$ and $\pi_0$ as blocks, and its spectral radius is the larger of theirs, which is less than~$1$; this is~(H3).

(c) A new vertex has no letter of $T$ in its link, and an old vertex no letter of~$T_0$; the same holds for the links in the supports of $\hat\pi_1$ and $\hat\pi_2$. So the model $\Mod(\hat\bpi,c)$ is decomposable along $(S,S_0)$, with $V'$ the set of old vertices. For $s\in S$, the sets $\hat V_s$ and $\hat V_{s^{-1}}$ and their blocks are those of $\Mod(\bpi,c)$, so the families $(\phi_s)_{s\in S}$ that respect the blocks are the configurations $\Phi$ of $\Mod(\bpi,c)$, with the graph $\Gamma_\Phi$ and the group $G_\Phi$. The rest follows from the discussion before Lemma~\ref{lem:decomp} and from that lemma.

(b) For $s\in S$, paired blocks are those of $\Mod(\bpi,c)$, so they have the same size. For $s\in S_0$, the block of $\hat V_s$ in $Z^0$ has $|Z^0|p_s(\pi_0)$ vertices; the block paired with it lies in $Z^0$, or in $(A^\mp)^0$ if $Z=A^\pm$, and has $|Z^0|p_{s^{-1}}(\pi_0)$ vertices, since $|(A^+)^0|=|(A^-)^0|$. These numbers agree, since $\pi_0$ satisfies~(H1). Every link has at least three letters, by~\ref{cond:P3p} for the old vertices and by~(H2) for $\pi_0$ for the new ones. By~\ref{cond:P2p} for $\Mod(\bpi,c)$, summed over the links, $|Z|$ differs from $n_Z$ by at most $2^{|T|}C$; and $|Z^0|$ differs from $\theta n_Z/(1-\theta)$ by less than~$m_0$. Since the model sizes $n_Z$ add up to $n$, the number $\hat n-n/(1-\theta)$ is bounded independently of $n$, and so is the difference between the model size $\hat n_Z$ of $Z\sqcup Z^0$ in $\Mod(\hat\bpi,c)$ and $n_Z/(1-\theta)$. Let $\tau\subseteq\hat T$. If $\tau\subseteq T$, the number of vertices of $Z\sqcup Z^0$ with link $\tau$ differs from $n_Z\pi_i(\tau)$, and hence from $\hat n_Z(1-\theta)\pi_i(\tau)$, by an amount bounded independently of~$n$. If $\tau\subseteq T_0$, this number is $|Z^0|\pi_0(\tau)$, which likewise differs from $\hat n_Z\theta\pi_0(\tau)$ by a bounded amount. Otherwise it is~$0$. In each case it differs from $\hat n_Z\hat\pi_i(\tau)$ by an amount bounded independently of~$n$, which is~\ref{cond:P2p} for $\Mod(\hat\bpi,c)$.
\end{proof}

\subsection*{Proof of Corollary~\ref{cor:freeproduct}}

\begin{freerestated}
For every prime $p$, there exist $\bpi=(\pi_i,\chi_i)_{1\le i\le2}$ and $c>0$ such that, for a suitable bounded perturbation, w.o.p.\ the random group $G_\Phi$ of $\Mod(\bpi,c)$ has the following properties: the group algebra of $G_\Phi$ over every field of characteristic $p$ is not directly finite, $G_\Phi$ is torsion-free and non-elementary hyperbolic but neither sofic nor residually finite, $X_\Phi$ is a finite two-dimensional $K(G_\Phi,1)$, and $G_\Phi$ is a free product of two infinite groups; so $G_\Phi$ has neither property~\textup{(FA)} nor property~\textup{(T)}, it has infinitely many ends, and $\partial G_\Phi$ is disconnected.
\end{freerestated}

\begin{proof}
Take the model $\Mod(\hat\bpi,c)$ of Definition~\ref{def:augment}, with $\hat\bpi=(\hat\pi_i,\chi_i)_{1\le i\le2}$ and the constant $c$ there; we show that its random group $G_{\hat\Phi}$ has the stated properties.

\emph{The measure.} By Lemma~\ref{lem:augment}(b), $\hat n-n/(1-\theta)$ is bounded, so for large $n$ we have $c\log\hat n-C_0\le L_n\le c\log\hat n$ with $C_0\coloneqq c\log\frac1{1-\theta}+2$. By Lemma~\ref{lem:augment}(a) and~(b), the model $\Mod(\hat\bpi,c)$, with the thresholds $L_n$ and the measure $\hat\nu^c_n$, is therefore a labeled configuration model of several parts as in Section~\ref{sec:several}, to which~\cite[Proposition~9.11]{LM} applies with the root~$x_B$. By Lemma~\ref{lem:augment}(c) and Lemma~\ref{lem:decomp}, $\hat\nu^c_n$ is the product of the uniform measures on the configurations $\Phi$ and the families $\Phi_0$ with girth at least $L_n$; in particular, under $\hat\nu^c_n$, the configuration $\Phi$ is uniform among the configurations of $\Mod(\bpi,c)$ with girth at least~$L_n$.

\emph{Hyperbolicity.} By~\cite[Proposition~9.11]{LM}, w.o.p.\ $G_{\hat\Phi}$ is torsion-free and non-elementary hyperbolic, and $X_{\hat\Phi}$ is a finite two-dimensional $K(G_{\hat\Phi},1)$.

\emph{Direct finiteness.} Under $\hat\nu^c_n$, the configuration $\Phi$ has the law $\nu^c_n$ of $\Mod(\bpi,c)$ with the thresholds $L_n$; so by~\cite[Corollary~9.13]{LM}, which applies to $\Mod(\bpi,c)$ with these thresholds, w.o.p.\ the group algebra $K[G_\Phi]$ over every field $K$ of characteristic $p$ is not directly finite. Since $G_\Phi$ is a subgroup of $G_{\hat\Phi}=G_\Phi*G_{\Phi_0}$, the algebra $K[G_\Phi]$ is a unital subalgebra of $K[G_{\hat\Phi}]$, so elements $a,b$ of $K[G_\Phi]$ with $ab=1\ne ba$ show that $K[G_{\hat\Phi}]$ is not directly finite either. Hence $G_{\hat\Phi}$ is not sofic~\cite[Corollary~4.7]{ES04}, and so not residually finite~\cite[\S4.G]{Gro99}.

\emph{The free product.} By Lemma~\ref{lem:augment}(c), the model $\Mod(\hat\bpi,c)$ is decomposable along $(S,S_0)$, so Theorem~\ref{thm:decomp} shows that w.o.p.\ $G_{\hat\Phi}=G_\Phi*G_{\Phi_0}$ is a free product of two infinite groups, has neither property~(FA) nor property~(T), has infinitely many ends, and has disconnected boundary.
\end{proof}

\section*{Use of AI tools}

Anthropic's Claude models (Opus~5.5 and Fable) and OpenAI's GPT\nobreakdash-6 models were used for mathematical exploration. The Claude models were also used for checking calculations and arguments, for literature searches, for drafting and revising the manuscript, and for writing the TikZ code of the figures. The authors have verified all statements and proofs and are responsible for them, for the citations and for the final presentation. The AI-assisted checks are not a formal verification of the results.

\end{document}